\documentclass[11pt,a4paper]{article}
\usepackage[T1]{fontenc}
\usepackage[utf8]{inputenc}
\usepackage{lmodern}
\usepackage[margin=26mm]{geometry}
\usepackage{amsmath}
\usepackage{amssymb,amsthm,mathtools,abstract}
\usepackage{microtype}
\usepackage[colorlinks=true,linkcolor=blue,citecolor=blue,urlcolor=blue]{hyperref}
\allowdisplaybreaks
\numberwithin{equation}{section}
\newtheorem{theorem}{Theorem}[section]
\newtheorem{proposition}[theorem]{Proposition}
\newtheorem{lemma}[theorem]{Lemma}
\newtheorem{corollary}[theorem]{Corollary}
\newtheorem{conjecture}[theorem]{Conjecture}

\hypersetup{pdfauthor={Kefeng Liu, Kaige Wei, Hao Xu},pdftitle={Two conjectures on Lorentzian polynomial and balancing inequality for Witten r-spin numbers},bookmarksnumbered=true,bookmarksdepth=2}
\title{Two conjectures on Lorentzian polynomial and balancing inequality for Witten r-spin numbers}
\author{Kefeng Liu \qquad Kaige Wei \qquad Hao Xu}
\date{}
\makeatletter
\providecommand{\MT@suspend@tagging}{}
\makeatother
\begin{document}
\maketitle
\begin{abstract}
Inspired by Hashemi's work on tautological intersections, we conjecture
that the exponential generating polynomial of pure descendants of
Witten's \(r\)-spin class is Lorentzian or identically zero. 
The balancing conjecture of Liu, Xu and Vakil asserts
that replacing two descendant degrees \((p,q)\) by \((p+1,q-1)\) for
\(q\ge p+2\) never decreases an \(r\)-spin intersection number, even for
unequal spin labels. We prove both conjectures in several cases.
\end{abstract}

{\footnotesize\tableofcontents}

\section{Main results}\label{sec:main}
\subsection{Lorentzianity for pure descendants}\label{subsec:mixed}

Witten~\cite{Witten} introduced \(r\)-spin intersection numbers in his
study of two-dimensional gravity. He conjectured that their partition
function is a tau-function of the \(r\)th Gelfand--Dikii hierarchy.
Jarvis, Kimura and Vaintrob~\cite{JKV} proved the genus-zero case,
and Faber, Shadrin and Zvonkine~\cite{FSZ} proved the conjecture in
all genera. Witten's conjecture was also proved by Fan, Jarvis and Ruan~\cite{FJR} in their framework of quantum singularity theory, 
where the \(r\)-spin theory corresponds to the singularity \(A_{r-1}\).

We ask how the intersection numbers change when we redistribute
descendant degrees among the markings while keeping the spin labels fixed.

Fix \(r\ge2\), \(n\ge1\), \(2g-2+n>0\) and labels \(0\le a_i\le r-2\).
Use Witten's class \(W=W^r_{g,n}(\mathbf a)\) in the normalization of
Pandharipande--Pixton--Zvonkine~\cite{PPZ}, with unit \(e_0\) and pairing
\(\eta_{ab}=\delta_{a+b,r-2}\). Its complex codimension \(c\) and the remaining degree \(d\) are
\[
 c=\frac{(r-2)(g-1)+\sum_i a_i}{r},\qquad d=3g-3+n-c.
\]
Assume \(c,d\) are nonnegative integers. Otherwise all the numbers in question vanish.
For \(|\mathbf e|=d\), write
\[
 \left\langle\prod_{i=1}^n\tau_{e_i,a_i}\right\rangle_g
 =\int_{\overline{\mathcal M}_{g,n}} W\prod_{i=1}^n\psi_i^{e_i}.
\]
Here \(\overline{\mathcal M}_{g,n}\) is the ordinary moduli stack of stable pointed
curves. Witten~\cite{Witten} originally defined these intersection numbers
by integration over the moduli space of \(r\)-spin curves using the virtual top Chern class \(c_{\mathrm{top}}(\mathcal V)\).
For its algebraic construction see Polishchuk and Vaintrob~\cite{PV}
and the \(K\)-theoretic treatment of Chiodo~\cite{ChK}.
In the convention counting the \(r^{2g}\) isomorphism classes of roots on a smooth
curve, the rigidified forgetful map \(p\) gives \(W=r^{-g}p_*c_{\mathrm{top}}(\mathcal V)\).
On the unrigidified stack the scalar automorphisms \(\mu_r\) reduce the generic
degree to \(r^{2g-1}\), and the corresponding factor is \(r^{1-g}\).
The projection formula identifies the two definitions of the numbers because
the cotangent classes on the spin space are pulled back from \(\overline{\mathcal M}_{g,n}\).

Shadrin and Zvonkine~\cite{SZ} computed descendants via double
ramification cycles and Liu, Vakil and Xu~\cite{LVX} via pseudodifferential
operators. Ding, Li and Meng~\cite{DLM} used the boson--fermion
correspondence to expand the \(r\)-spin partition function in Schur functions
and related it to the generating function of linear Hodge integrals.
Dubrovin, Yang and Zagier~\cite[Theorem~5(iii) and~(vii)]{DYZ}
gave an algebraic generating function for normalized one-point numbers
and proved their leading large-genus asymptotics. Eynard et
al.~\cite[Corollary~5.6 and Remark~5.7]{EGGGL} extended the formula to
fixed \(n\), uniformly in the descendant degrees.

For the morphism \(\pi\colon\overline{\mathcal M}_{g,n+1}\to
\overline{\mathcal M}_{g,n}\) forgetting the last marking and the Hodge bundle
\(\mathbb E\) of rank \(g\), put
\[
 \kappa_k=\pi_*(\psi_{n+1}^{k+1}),\qquad \lambda_j=c_j(\mathbb E).
\]
In particular, \(\kappa_0=2g-2+n\), \(\lambda_0=1\), and \(\lambda_j=0\) for \(j>g\).
Following Hashemi~\cite[Theorem~A]{Hashemi}, we give each marking and each
\(\kappa\)- and \(\lambda\)-factor its own variable. Fix \(s,\ell\ge0\).
For nonnegative multi-indices \(\mathbf e,\mathbf k,\mathbf j\) of lengths
\(n,s,\ell\), respectively, define
\begin{equation}\label{P}
\begin{aligned}
 I(\mathbf e,\mathbf k,\mathbf j)
 &=\int_{\overline{\mathcal M}_{g,n}} W
   \prod_{i=1}^n\psi_i^{e_i}
   \prod_{u=1}^s\kappa_{k_u}
   \prod_{v=1}^{\ell}\lambda_{j_v},\\
 F_{g,\mathbf a;s,\ell}^{(r)}(\mathbf x,\mathbf y,\mathbf z)
 &=\sum_{|\mathbf e|+|\mathbf k|+|\mathbf j|=d}
 I(\mathbf e,\mathbf k,\mathbf j)
 \frac{\mathbf x^{\mathbf e}\mathbf y^{\mathbf k}\mathbf z^{\mathbf j}}
      {\mathbf e!\,\mathbf k!\,\mathbf j!}.
\end{aligned}
\end{equation}
Here \(|\mathbf k|=\sum_u k_u\), \(\mathbf k!=\prod_u k_u!\), and similarly
for the other multi-indices. The exponent of \(y_u\) or \(z_v\) records the
index of a single class. For example, \(y_1^2\) records \(\kappa_2\) when
\(s=1\), and \(y_1y_2\) records \(\kappa_1^2\) when \(s=2\).

Write \(F=F_{g,\mathbf a;s,\ell}^{(r)}\), \(M=n+s+\ell\), and
\(\alpha=(\mathbf e,\mathbf k,\mathbf j)\), with \(I(\alpha)\) denoting
the integral in~\eqref{P}. Let \(\varepsilon_i\) be the \(i\)-th coordinate
vector in \(\mathbb R^M\). For \(d\ge2\) and \(|\beta|=d-2\) the factorials give
\[
 \operatorname{Hess}(\partial^\beta F)
 =\bigl(I(\beta+\varepsilon_i+\varepsilon_j)\bigr)_{1\le i,j\le M}.
\]
Indeed, differentiating a divided power \(t^a/a!\) once gives
\(t^{a-1}/(a-1)!\) for \(a\ge1\). Each entry therefore records the
intersection number obtained by distributing the two remaining units
of degree between the indicated factors. Section~\ref{subsec:lorentzian}
recalls how these Hessians and the support of \(F\) determine Lorentzianity.

Differentiating~\eqref{P} by
\(\partial_{\mathbf y}^{\mathbf k}\partial_{\mathbf z}^{\mathbf j}\)
and setting \(\mathbf y=\mathbf z=0\) fixes the indicated tautological
insertions. The coefficient of \(\mathbf x^{\mathbf e}/\mathbf e!\)
in the resulting polynomial is \(I(\mathbf e,\mathbf k,\mathbf j)\).
For \(s=\ell=0\) we obtain the \emph{pure descendant polynomial}
\[
 F_{g,\mathbf a}^{(r)}(\mathbf x)
 :=F_{g,\mathbf a;0,0}^{(r)}(\mathbf x)
 =\frac1{d!}\int_{\overline{\mathcal M}_{g,n}}W
       \left(\sum_{i=1}^n x_i\psi_i\right)^d .
\]

\paragraph*{Remark.}
The mixed polynomial \(F_{g,\mathbf a;s,\ell}^{(r)}\) in~\eqref{P}
need not be Lorentzian. For \(r=6\), \(g=0\) and
\(\mathbf a=(2,2,2,2,2,2,4)\), Proposition~\ref{prop:six} shows
that its Hessian has two positive eigenvalues for every \(s\ge595\)
and every \(\ell\ge0\). For the same labels the pure descendant
polynomial is strictly Lorentzian.

\begin{conjecture}[Lorentzianity for pure descendants]\label{conj:lor}
For every \(r,g,n\) and every choice of spin labels \(\mathbf a\) as
above, the polynomial \(F_{g,\mathbf a}^{(r)}\) is Lorentzian or
identically zero.
\end{conjecture}

Strict Lorentzianity can fail even when all coefficients are positive.
In the genus-one example on page~\pageref{example}, the Hessian of
\(F_{1,(1,1,1)}^{(3)}\) has two zero eigenvalues.

For \(r=2\) the Witten class is \(1\), and the conjecture follows from
Hashemi's theorem~\cite[Theorem~A]{Hashemi}, which also applies to the
mixed polynomial in this case.

\paragraph{Results on Conjecture~\ref{conj:lor}.}
A \emph{unit marking} has label zero and may carry any descendant degree.
When we append unit markings to a stable list of length \(n_0\), we write
\(d_0=3g-3+n_0-c\) for the degree before appending them. Each new marking
raises the degree by one. We prove Conjecture~\ref{conj:lor} in each of
the following cases. In fact, the mixed polynomial~\eqref{P} is
Lorentzian or identically zero for every \(s,\ell\ge0\) in these cases.
\begin{itemize}
\setlength{\itemsep}{2pt}
\item \emph{Every genus.} The Witten class has codimension \(c\le1\)
(Proposition~\ref{div}).
\item \emph{Genera zero and one.} For \(2\le r\le5\) there is no
restriction on the labels or the number of markings
(Theorem~\ref{thm:append}(3)).
\item \emph{Genus zero, arbitrary \(r\).} At most three labels lie outside
\(\{0,r-2\}\), or the list is obtained by appending any number of unit
markings to one with \(d_0\le1\) (Theorem~\ref{thm:append}(1)--(2)).
\item \emph{Genus one, arbitrary \(r\).} The list is obtained by appending
any number of unit markings, possibly none, to one with \(d_0\le2\)
(Proposition~\ref{quad} and Theorem~\ref{thm:append}(1)).
\end{itemize}
For fixed \(r,n,s\) and \(\ell=0\), we prove \emph{strict} Lorentzianity
in all sufficiently large admissible genera, uniformly in the labels
(Theorem~\ref{thm:large}(1)). In genus one with \(d=2\) and \(\ell=0\),
Proposition~\ref{prop:strict} classifies strictness for every \(s\).
Corollary~\ref{cor:all-degrees} gives examples with positive coefficients
and a singular quadratic derivative in every degree \(d\ge2\).

For pure descendants in genus zero, every nonzero two-variable slice
is positive and strictly log-concave for every \(r\)
(Theorem~\ref{thm:zero-transfer}). This verifies the inequalities from
all two-by-two principal minors of the quadratic Hessians.
Section~\ref{sec:checks} verifies Conjecture~\ref{conj:lor} by exact
arithmetic for \(0\le g\le4\), \(1\le n\le6\) and \(2\le r\le10\),
including \(641\,793\) Hessian tests.

\subsection{Individual transfers for unequal labels}\label{subsec:transfers}

For pure descendants, take \(s=\ell=0\).
Fix \(n\ge2\), two labels \(a=a_1\), \(b=a_2\), and the remaining insertions
\(P=\prod_{i=3}^n\tau_{e_i,a_i}\), with the empty product allowed. Put
\(m=d-\sum_{i=3}^n e_i\ge0\). We transfer one unit of descendant degree at a time
between the first two markings, keeping the spin labels in place. Write
\begin{equation}\label{eq:slice}
 A_k=\langle\tau_{k,a}\tau_{m-k,b}P\rangle_g,\qquad 0\le k\le m.
\end{equation}

For \(a\ne b\), interchanging the exponents can change the value.
For \(r=3\), the dilaton and string equations applied to
\(\langle\tau_{0,1}^4\rangle_0=1/3\)~\cite[Section~2]{LVX} give
\[
 \langle\tau_{0,1}\tau_{1,0}\tau_{0,1}^3\rangle_0=\frac23,\qquad
 \langle\tau_{1,1}\tau_{0,0}\tau_{0,1}^3\rangle_0=\frac13.
\]
With labels \((a,b)=(1,0)\), the transfer \((0,1)\mapsto(1,0)\) thus
decreases the intersection number from \(2/3\) to \(1/3\). This explains
the gap of at least two in the next statement.

Liu, Xu and Vakil formulated the following conjecture
during their collaboration on~\cite{LVX}.

\begin{conjecture}[Balancing individual intersection numbers]\label{conj:balance}
For any two spin labels \(a,b\) and any integers \(p,q\ge0\) with \(p+q=m\) and
\(q\ge p+2\),
\begin{equation}\label{eq:individual}
 \langle\tau_{p,a}\tau_{q,b}P\rangle_g
 \le \langle\tau_{p+1,a}\tau_{q-1,b}P\rangle_g .
\end{equation}
\end{conjecture}

For \(r=2\), both labels are zero and~\eqref{eq:individual} reduces to the
balancing inequality for cotangent classes of Liu and Xu~\cite{LX}.
Applying~\eqref{eq:individual} in both orders would place a maximum of
\((A_k)_{k=0}^m\) at \(m/2\) for even \(m\) and at one of the two middle indices
for odd \(m\). For unequal labels, Lorentzianity alone cannot give this conclusion.
For example, the Lorentzian polynomial \((x+2y)^2/2\) has
\((A_0,A_1,A_2)=(4,2,1)\) in the factorial convention above.
It satisfies \(A_0A_2=A_1^2\) but \(A_0>A_1\).

\paragraph{Results on Conjecture~\ref{conj:balance}.}
The label \(a\) receives one unit of degree and \(b\) gives it up.
For equal labels, Corollary~\ref{cor:equal} proves the inequality
whenever the pure descendant polynomial is Lorentzian or zero.
For arbitrary labels we obtain the following results.

\begin{itemize}
\setlength{\itemsep}{3pt}
\item \emph{Genus zero.} We prove all transfers for \(2\le r\le5\).
For every \(r\), it suffices that \(q-p\ge3\), that \(a-b\le3\),
or that \(c\le1\) (Theorems~\ref{thm:zero-transfer} and~\ref{thm:three}
and Proposition~\ref{prop:fbal}). If at most three labels in \(P\)
lie outside \(\{0,r-2\}\), we prove the stronger inequality
\(A_p\le A_j\) for every \(p<j<q\), with no restriction on \(a,b\)
(Theorems~\ref{thm:extremes} and~\ref{thm:further}).
\item \emph{Genus one.} We prove all transfers for \(2\le r\le4\)
(Theorem~\ref{thm:ell-small}). For every \(r\), we prove \(A_p\le A_j\)
for every \(p<j<q\) when the list is obtained by appending any number
of unit markings to one with \(d_0=1\) or \(2\)
(Corollary~\ref{cor:quad-balance} and Theorem~\ref{thm:ell-balance}).
For arbitrary lists, Theorem~\ref{thm:ell-transfer} proves the conjecture
when \(q-p\ge3\) or \(a\le b\). When \(q=p+2\), the same theorem gives
the additional cases below, where \(t\) counts the positive descendant
exponents in \(P\).
\begin{center}
\begin{tabular}{@{}cll@{}}
\hline
\(t\) & Receiving degree & Allowed labels\\
\hline
\(0\) & \(p=0\) & all \(a,b\)\\
\(0\) or \(1\) & \(p\ge1\) & \(a-b\le2\)\\
\(2\) & \(p\ge1\) & \(a-b\le1\)\\
\hline
\end{tabular}
\end{center}
\item \emph{Large genus.} For fixed \(r,n\), every admissible transfer
is strict in all sufficiently large genera. This remains true with a
product of \(s\) \(\kappa\)-classes on both sides, where \(s\) is fixed
and the indices may vary with \(g\) (Theorem~\ref{thm:large}(2)).
\end{itemize}
Section~\ref{sec:checks} reports exact checks of \(8\,514\,227\) transfers
for \(g\le4,\ 2\le n\le6,\ r\le10\), together with \(1\,481\) further
three-point tests with unequal labels and \(q=p+2\).

\subsection{Lorentzian polynomials}\label{subsec:lorentzian}

On a smooth projective surface the Hodge index theorem gives the intersection
form one positive direction. A divisor is \emph{nef} if it has nonnegative
intersection with every irreducible curve. For nef divisors \(A,B\), the
inequality \((A\cdot B)^2\ge A^2B^2\) says that the Hessian of the volume
polynomial
\[
 \frac12(xA+yB)^2=\frac{A^2}{2}x^2+(A\cdot B)xy+\frac{B^2}{2}y^2
\]
has nonpositive determinant. In higher dimensions, fixing all but two
divisors in an intersection product gives a quadratic form. Differentiating
the volume polynomial has the same effect.

Br\"and\'en and Huh introduced Lorentzian polynomials in 2019. Their
theory includes volume polynomials of nef divisors and identifies
Lorentzianity with \emph{complete log-concavity} for homogeneous
polynomials with nonnegative coefficients~\cite[Theorems~2.30 and~4.6]{BH}.
Here complete log-concavity means that the polynomial and all its
iterated directional derivatives in nonnegative directions are either
zero or have concave logarithms where all variables are positive.

We owe much to Baran Hashemi's remarkable work~\cite[Theorem~A and
Corollary~D]{Hashemi}. His elegant construction assigns a separate copy
of the universal curve to each \(\kappa\)-factor and, in positive genus,
a separate projective bundle to each Hodge factor. The indices can then
vary independently in a single volume polynomial. In this way Hashemi
proves log-concavity for mixed intersections and settles the balancing
conjecture of Liu and Xu. His construction inspired
Conjecture~\ref{conj:lor} and is central to our proof of Proposition~\ref{div}.

\paragraph{Exponent vectors and support.}
Write a polynomial with nonnegative coefficients as
\[
 f(\mathbf t)=\sum_{\alpha}c_\alpha\mathbf t^\alpha,\qquad
 \mathbf t^\alpha=t_1^{\alpha_1}\cdots t_m^{\alpha_m}.
\]
The \emph{exponent vector} (or \emph{multi-index})
\(\alpha=(\alpha_1,\ldots,\alpha_m)\) lists the powers of the variables
in order, putting zero for each absent variable. The monomial has
\emph{total degree} \(|\alpha|=\sum_i\alpha_i\). The \emph{support}
\(S=\{\alpha:c_\alpha>0\}\) lists exactly the exponent vectors that occur.
We call \(f\) \emph{homogeneous of degree \(d\)} if every vector in \(S\)
has total degree \(d\). In~\eqref{P} the vector
\(\alpha=(\mathbf e,\mathbf k,\mathbf j)\) records how the degree \(d\)
is distributed among the markings and the \(\kappa\)- and Hodge factors.

For example, take \(r=2\), \(g=2\), \(n=1\), \(s=0\) and \(\ell=1\).
Here \(W=1\) and \(d=4\). Hashemi~\cite[Examples~1.1 and~7.1]{Hashemi}
computes \(5760\int_{\overline{\mathcal M}_{2,1}}\psi_1^{4-j}\lambda_j\)
for \(j=0,\ldots,4\), obtaining \(5,12,7,0,0\). Thus
\[
 f(x,z)=5760F_{2,(0);0,1}^{(2)}(x,z)
 =5\frac{x^4}{4!}+12\frac{x^3z}{3!}+7\frac{x^2z^2}{2!\,2!},
 \qquad S=\{(4,0),(3,1),(2,2)\}.
\]
For instance, \((3,1)\) represents the insertion \(\psi_1^3\lambda_1\).

\paragraph{The exchange rule.}
Let \(\varepsilon_i\) have a one in position \(i\) and zeros elsewhere.
A set \(S\) of exponent vectors of the same total degree is
\emph{\(M\)-convex} if, for every \(\alpha,\gamma\in S\) and every \(i\)
with \(\alpha_i>\gamma_i\), there is a \(j\) with \(\alpha_j<\gamma_j\)
such that
\[
 \alpha-\varepsilon_i+\varepsilon_j\in S
 \qquad\text{and}\qquad
 \gamma+\varepsilon_i-\varepsilon_j\in S.
\]
In other words, we move one unit from \(i\) to \(j\) in the first
vector and make the reverse move in the second. Both new monomials
must occur. In two variables this means precisely that the exponents
of the first variable form an interval of integers. In our example
the exchange between \((4,0)\) and \((2,2)\) gives \((3,1)\) on both
sides. Omitting \(x^3z\) would leave a gap, whereas the absence of
\(xz^3\) and \(z^4\) causes no gap.

\paragraph{The Hessian criterion.}
For \(|\beta|=d-2\), write
\(\partial^\beta=\partial_{t_1}^{\beta_1}\cdots\partial_{t_m}^{\beta_m}\).
This differentiates \(f\) exactly \(\beta_i\) times in each \(t_i\),
leaving a quadratic polynomial \(Q=\partial^\beta f\) or zero.
Its \emph{Hessian} is the constant symmetric matrix
\(H_Q=(\partial_{t_i}\partial_{t_j}Q)_{i,j=1}^m\), so that
\(Q(\mathbf t)=\tfrac12\mathbf t^{\mathsf T}H_Q\mathbf t\).
For \(d\ge2\), the polynomial \(f\) is \emph{Lorentzian} if and only if
its support is \(M\)-convex and every such Hessian has at most one
positive eigenvalue~\cite[Definition~2.1 and Theorem~2.25]{BH}.

For the quartic above, the factorials in~\eqref{P} cancel on
differentiation. The Hessians of \(\partial_x^2 f\),
\(\partial_x\partial_z f\) and \(\partial_z^2 f\) are respectively
\[
 \begin{pmatrix}5&12\\12&7\end{pmatrix},\qquad
 \begin{pmatrix}12&7\\7&0\end{pmatrix},\qquad
 \begin{pmatrix}7&0\\0&0\end{pmatrix}.
\]
The determinants \(-109,-49,0\) rule out two positive eigenvalues in
each case. Thus \(f\) is Lorentzian. The first determinant gives the
log-concavity inequality \(12^2\ge5\cdot7\).

\paragraph{Strictness.}
For \(d\ge2\), \(f\) is \emph{strictly Lorentzian} if every monomial of
degree \(d\) has positive coefficient and each Hessian above has one
positive and \(m-1\) negative eigenvalues. Our quartic fails both tests.
The monomial \(z^4\) is absent and the last Hessian has a zero eigenvalue.
Lorentzian polynomials are precisely the coefficientwise limits of strictly
Lorentzian polynomials of the same degree in the same variables.
In degrees zero and one, Lorentzianity requires nonnegative coefficients
and strict Lorentzianity requires positive coefficients.

\subsection{Why strictness can fail}

For super intersection numbers, Huang, Liu, Xu and Zhi~\cite[Theorem~1.1
and Corollary~3.2]{HLXZ} proved that the mixed polynomial with Norbury's
class \(\Theta_{g,n}\) is strictly Lorentzian and deduced balancing
inequalities for each of the three families of indices. For normalized
generalized Br\'ezin--Gross--Witten correlators, Yang and
Zhang~\cite[Theorems~1.1 and~1.2]{YZ} proved strict concavity under
unit transfers and strict Schur-concavity on partitions with positive parts.

For ordinary BGW numbers, Guo, Norbury, Yang and
Zagier~\cite[(6), Theorem~1 and Conjecture~2]{GNYZ} proved the uniform
estimate \(C(\mathbf d)=1/\pi+O(g^{-1})\) for their normalized numbers
and conjectured a strict ordering at fixed genus. For \(g\ge2\) list the partitions
\(\mathbf d_1,\ldots,\mathbf d_m\) of \(g-1\) first by increasing length
and then lexicographically, writing the positive parts in weakly increasing
order. Yang and Zhang~\cite{YZ} proved Guo-Norbury-Yang-Zagier's conjecture that
\(C(\mathbf d_1)<\cdots<C(\mathbf d_m)\). Huang, Liu, Xu and
Zhi~\cite{HLXZQ} proved that the quadratic
with Hessian \(H_{ij}=C(\mathbf d_{\max(i,j)})\) is strictly Lorentzian which gives
a second proof of Guo-Norbury-Yang-Zagier's conjecture.

The polynomial for super intersection numbers has degree \(g-1\).
For Witten's class the degree can exceed the rank of the Hodge bundle,
and the Hessians can be singular even in the absence of Hodge factors.

\paragraph{A missing coefficient.}
If \(d\ge2\) and \(\ell\ge1\), then \eqref{P} is never strictly Lorentzian
in the stated variables. Indeed, \(d>g\) is immediate for \(g=0,1\).
For \(g\ge2\) the bound \(a_i\le r-2\) gives
\[
 d=2g-2+\frac{2g-2+\sum_i(r-a_i)}r>2g-2\ge g.
\]
Since \(\mathbb E\) has rank \(g\), we have \(\lambda_d=0\), and hence
\[
 [z_1^d]F=\frac{(2g-2+n)^s}{d!}
 \int_{\overline{\mathcal M}_{g,n}}W\lambda_d=0.
\]
This rules out strictness in the sense of Br\"and\'en and Huh. The same
obstruction applies when \(g=0\), \(d=1\) and \(\ell\ge1\).

\paragraph{A singular Hessian.}
Even when all coefficients are positive, a singular Hessian of a quadratic
derivative rules out strict Lorentzianity. For example, if rows \(i\)
and \(j\) of the Hessian coincide for \(i\ne j\), then by symmetry
\(\varepsilon_i-\varepsilon_j\) lies in its kernel. This occurs in the
genus-one example on page~\pageref{example}.

\paragraph{A strictly Lorentzian example.}
Strictness does hold for some choices of the data. Take \(r=2\), \(g=0\),
\(n=5\) and \(s=\ell=0\). The genus-zero string equation gives
\(\int\psi_i^2=1\) and \(\int\psi_i\psi_j=2\) for \(i\ne j\).
Thus every coefficient is positive and the Hessian of \(F\) has
eigenvalue \(9\) on the all-ones vector and \(-1\) on its orthogonal
complement.

\paragraph{Organization.}
Section~\ref{sec:balance} derives balancing inequalities from Lorentzianity,
including a product inequality for arbitrary labels.
Sections~\ref{sec:divisors}--\ref{sec:large} prove the results summarized
in Sections~\ref{subsec:mixed} and~\ref{subsec:transfers}. Section~\ref{sec:labels}
discusses an obstruction to the nef bundle argument and a related
polynomial in which the primary labels vary. Section~\ref{sec:checks}
describes the numerical checks of both conjectures.

\

\noindent\textbf{Acknowledgements.}
In the first version of this paper, we stated Conjecture~\ref{conj:lor}
for the mixed polynomial \(F_{g,\mathbf a;s,\ell}^{(r)}\).
We are grateful to Richard Hall for pointing out that the seven-point
example in Section~\ref{sec:orders} contradicts this formulation
for \(s\ge595\). His observation led us to prove Proposition~\ref{prop:six}
and to restrict the conjecture to pure descendants.

\

\noindent{\bf Disclosure of AI assistance.}
GPT was used as an assistive tool for literature search
and proof development.
The authors take full responsibility for all content of this paper.

\section{Balancing descendant degrees}\label{sec:balance}
We return to the sequence~\eqref{eq:slice} of pure descendants.
Following Hashemi~\cite[Corollary~D]{Hashemi}, we use log-concavity and
symmetry to derive balancing inequalities.

\begin{proposition}[Log-concavity]\label{prop:log}
Suppose Conjecture~\ref{conj:lor} holds for the given \(r,g,\mathbf a\).
The numbers \(A_k\) are nonnegative, the set \(\{k:A_k>0\}\) is an interval
of integers or the empty set, and
\begin{equation}\label{eq:log}
 A_k^2\ge A_{k-1}A_{k+1}\qquad(1\le k<m).
\end{equation}
In particular, the sequence is unimodal.
\end{proposition}
\begin{proof}
Differentiate \(F_{g,\mathbf a}^{(r)}\) \(e_i\) times in \(x_i\) for every \(i\ge3\), then
set these variables to zero. Both operations preserve Lorentzianity, allowing
the zero polynomial~\cite{BH}. The resulting polynomial is
\[
 G(x,y)=\sum_{k=0}^m A_k\frac{x^ky^{m-k}}{k!(m-k)!}.
\]
The bivariate criterion~\cite[Example 2.26]{BH} gives nonnegativity and the
interval assertion. To see the normalization in~\eqref{eq:log} directly, observe that
\[
 \operatorname{Hess}\!\left(\partial_x^{k-1}\partial_y^{m-k-1}G\right)
 =\begin{pmatrix}A_{k+1}&A_k\\ A_k&A_{k-1}\end{pmatrix}.
\]
The factorials cancel on differentiation. The matrix has nonnegative diagonal
entries and at most one positive eigenvalue, so its determinant is nonpositive.
This proves~\eqref{eq:log}. On the positive interval the successive ratios
\(A_{k+1}/A_k\) are nonincreasing, proving unimodality.
\end{proof}

\begin{corollary}[Product balancing]\label{cor:product}
Under the hypothesis of Proposition~\ref{prop:log}, for arbitrary labels \(a,b\)
and integers \(0\le p<q\) with \(p+q=m\), one has
\begin{equation}\label{eq:product}
\begin{aligned}
 &\langle\tau_{p,a}\tau_{q,b}P\rangle_g
  \langle\tau_{q,a}\tau_{p,b}P\rangle_g\\
 &\qquad\le
  \langle\tau_{p+1,a}\tau_{q-1,b}P\rangle_g
  \langle\tau_{q-1,a}\tau_{p+1,b}P\rangle_g .
\end{aligned}
\end{equation}
\end{corollary}
\begin{proof}
This is \(A_pA_q\le A_{p+1}A_{q-1}\). If \(A_pA_q=0\), the claim follows
from nonnegativity. Otherwise all entries from \(p\) to \(q\) are positive,
so \(A_{p+1}/A_p\ge A_q/A_{q-1}\) by~\eqref{eq:log}.
\end{proof}

\begin{corollary}[Equal labels and majorization]\label{cor:equal}
Under the same hypothesis, if \(a=b\) and \(0\le p<q\), \(p+q=m\), then
\begin{equation}\label{eq:equal}
 \langle\tau_{p,a}\tau_{q,a}P\rangle_g
 \le \langle\tau_{p+1,a}\tau_{q-1,a}P\rangle_g .
\end{equation}
More generally, the intersection number is Schur-concave in the integer
descendant degrees within each group of markings with a common label.
If \(I\) is such a group, all other insertions are fixed, and
\(\mathbf u=(u_i)_{i\in I}\) majorizes \(\mathbf v=(v_i)_{i\in I}\), then
\[
 \left\langle\prod_{i\in I}\tau_{u_i,a}
                 \prod_{j\notin I}\tau_{e_j,a_j}\right\rangle_g
 \le
 \left\langle\prod_{i\in I}\tau_{v_i,a}
                 \prod_{j\notin I}\tau_{e_j,a_j}\right\rangle_g .
\]
Thus, at fixed total degree in each group, a maximum is attained when the
degrees in each group differ by at most one.
\end{corollary}
\begin{proof}
Permuting markings with equal labels gives \(A_k=A_{m-k}\). Taking nonnegative
square roots in~\eqref{eq:product} proves~\eqref{eq:equal}.

To check the majorization assertion, sort both vectors in decreasing order.
Majorization means that every partial sum of \(\mathbf u\) is at least the
corresponding partial sum of \(\mathbf v\), and the totals agree. If the vectors
differ, take the first index \(i\) with \(u_i\ne v_i\) and the first subsequent
index \(j\) with \(u_j<v_j\). Then \(u_i\ge v_i+1\ge v_j+1\ge u_j+2\).
Transferring one unit from \(i\) to \(j\) preserves the partial sum inequalities,
since the surplus is at least one from \(i\) through \(j-1\). Sorting again
can only increase the partial sums. Each transfer decreases the sum of squares
and by~\eqref{eq:equal} weakly increases the intersection number. The procedure
therefore terminates at \(\mathbf v\). For the maximum assertion, repeatedly
transfer one unit from a largest degree to a smallest one in the same group
whenever their difference is at least two. The same sum of squares decreases
until every group is balanced.
\end{proof}

\paragraph{Mixed insertions.}
For general \(s,\ell\), the same argument applies to any two coordinates
of \eqref{P} with all other indices fixed. Whenever \(F\) is Lorentzian
or zero, the resulting sequence of mixed intersection numbers is log-concave with
interval support and satisfies the product inequality~\eqref{eq:product}.
Two \(\kappa\)-indices or two Hodge indices are interchangeable because the
factors commute. Thus the individual balancing and majorization conclusions
of Corollary~\ref{cor:equal} apply within each of these families as well as
within each group of markings with the same spin label. These consequences
hold unconditionally in the cases proved in Sections~\ref{sec:divisors},
\ref{sec:quadratic}, \ref{sec:units}, \ref{sec:orders} and~\ref{sec:large}.

\section{Witten classes of codimension zero or one}\label{sec:divisors}
\begin{proposition}\label{div}
If \(c\le1\), then \eqref{P} is Lorentzian or zero for all \(s,\ell\ge0\).
\end{proposition}
\begin{proof}
For \(c=0\), the class \(W\) is a nonnegative constant. Indeed, its value on a
maximally nodal curve is a sum of products of three-point values, each zero
or one. Thus the assertion follows from Hashemi's theorem~\cite[Theorem~A]{Hashemi}.

Suppose \(c=1\). The algebraic construction of \(W\) gives a rational
divisor class, so nefness can be checked numerically on the coarse moduli
space. In genus zero we have \(\sum_i a_i=2r-2\). For a four-block
partition, let \(s_j\) be the label sum in block \(j\). On the associated
\(F\)-curve only degree-zero classes on the fixed tails contribute.
If the label on the spine is \(b\), the dual label on the tail is
\(r-2-b\), so degree zero forces \(s_j+r-2-b=r-2\). Thus \(b=s_j\).
When \(s_j\le r-2\) the three-point rule gives multiplicity one by
successively combining the labels on a trivalent tree. A singleton
block already has label \(s_j\). If any \(s_j>r-2\), the contribution
vanishes. The four-point formula~\cite[Theorem~2]{PPZ} therefore gives
\[
 W\cdot F=\frac1r\max\{0,\min\{\min_j s_j,\ r-1-\max_j s_j\}\}.
\]
The weights have sum \(2(r-2)+2\), so Fakhruddin's critical-level
formula~\cite[(4.3)]{Fak} identifies this degree with \(1/r\) times
that of the \(\mathfrak{sl}_2\) conformal blocks determinant of level
\(r-2\) and weights \(\mathbf a\). Zero labels can be forgotten by
the unit axiom and propagation of vacua. The determinant is globally
generated~\cite[Lemma~2.5]{Fak}. Since \(F\)-curves span the numerical
curve space, \(W\) is nef.

For \(g>0\) let \(q\colon\overline{\mathcal M}_{0,n+2g}\to\overline{\mathcal M}_{g,n}\)
glue \(g\) disjoint pairs. The pullback \(q^*W\) is the sum over \(0\le b_j\le r-2\) of
\(W^r_{0,n+2g}(\mathbf a,b_1,r-2-b_1,\ldots,b_g,r-2-b_g)\).
Each summand has label sum \(2r-2\), hence is nef. The map \(q\) is
finite onto the locus of curves with all components rational, so \(W\)
is nef there. On a moving elliptic tail a nonzero degree would require
a codimension-one term \(W^r_{1,1}(a)\), which is impossible since
\(a/r<1\). These are the two tests for nefness in the criterion of
Gibney--Keel--Morrison~\cite[Corollary~0.5]{GKM}.

We use Hashemi's construction~\cite[Lemmas~3.1--3.3 and the proof of Theorem~A]{Hashemi}
with one additional fixed nef divisor, the pullback of \(W\). Take a smooth
projective alteration of the \(s\)-fold fiber product of the universal curve over
\(\overline{\mathcal M}_{g,n}\). For \(g\ge1\), form over it the fiber product
of \(\ell\) copies of the projective bundle of one-dimensional quotients of the
pulled-back Hodge bundle. Denote the resulting variety by \(Y\) and the alteration
degree by \(D>0\). Let \(\widetilde\psi_u\) be the cotangent class at the extra
point on the \(u\)-th curve copy and \(\zeta_v\) the tautological quotient class
on the \(v\)-th projective bundle. These classes and the original \(\psi_i\)
are nef. We use the same notation for all pullbacks.

The pushforward of \(\widetilde\psi_u^{k+1}\) along its curve copy gives
\(\kappa_k\). The projective bundle formula and \(c(\mathbb E)c(\mathbb E^\vee)=1\)
give \(\lambda_j\) from \(\zeta_v^{g-1+j}\). Using separate copies for the
factors, flat base change and the projection formula give
\[
 D F_{g,\mathbf a;s,\ell}^{(r)}
 =\frac1{d!}\int_Y W
  \prod_u\widetilde\psi_u\prod_v\zeta_v^{\,g-1}
  \left(\sum_i x_i\psi_i+\sum_u y_u\widetilde\psi_u+
                         \sum_v z_v\zeta_v\right)^d .
\]
In genus zero we omit the projective bundles and all \(\zeta_v\)-terms,
since only \(\mathbf j=0\) contributes. Give each fixed nef divisor a separate
variable in the volume polynomial, differentiate once in each such variable
and set those variables to zero. The volume theorem and the closure properties
of Lorentzian polynomials~\cite[Theorems~2.25 and~4.6]{BH} prove the claim.
\end{proof}

\paragraph{A genus-zero family of arbitrary codimension.}
Start with \(t\ge3\) labels of codimension \(t-3\) and append any number of labels
zero. The unit axiom and~\cite[Theorem~2]{PPZ} give \(W=u f^*[\mathrm{pt}]\),
\(u\ge0\), where \(f\) forgets the appended markings. Choose a smooth pointed
curve \(p\) in \(\overline{\mathcal M}_{0,t}\). The fiber \(f^{-1}(p)\) and
the \(s\)-fold fiber power of the universal curve over it are integral.
Indeed, each successive projection is flat over an integral base with
geometrically integral generic fiber, since the general extra markings lie
at distinct smooth points. By flat base change we may now integrate on this
fiber power, with \(W\) replaced by the scalar \(u\). Applying the preceding
volume argument on a resolution proves that~\eqref{P} is Lorentzian
or zero for every \(s,\ell\ge0\), hence proves Conjecture~\ref{conj:lor}
for this family.

\section{Quadratic polynomials in genus one}\label{sec:quadratic}
\begin{proposition}\label{quad}
For \(g=1\) and \(d=2\), equivalently \(\sum_i a_i=(n-2)r\), the polynomial
\eqref{P} is Lorentzian or zero for every \(s,\ell\ge0\).
\end{proposition}
\begin{proof}
Write \(N=\{1,\ldots,n\}\), so \(n\ge2\), and abbreviate
\(\int_{\overline{\mathcal M}_{1,n}} W\,A\) to \(\int W A\).
We first express all entries of the Hessian in terms of the same nonnegative
weights. The genus-one divisor identities are
\begin{equation}\label{TRR}
 \lambda_1=\frac1{24}\xi_*1,\qquad
 \psi_i=\lambda_1+
 \sum_{\substack{i\in S\subseteq N\\ |S|\ge2}}\delta_{0:S}.
\end{equation}
Here \(\xi\) glues the last two markings of \(\overline{\mathcal M}_{0,n+2}\),
and \(\delta_{0:S}\) denotes a rational tail carrying \(S\). The factor
\(1/24\) includes the two orderings of the branches. The second identity
follows by pulling back \(\psi_1=\lambda_1\) from \(\overline{\mathcal M}_{1,1}\)
and adding the terms from contracting rational tails.

For a list \(\mathbf b\) write \(C(\mathbf b)=\langle\prod_i\tau_{0,b_i}\rangle_0\).
For \(B\subseteq N\) with \(S=N\setminus B\) and \(|S|\ge2\), put
\[
 w_B=\frac1{24}\sum_{\mu,\nu=0}^{r-2}
 C(\mathbf a_S,\mu)\,
 C(\mathbf a_B,r-2-\mu,\nu,r-2-\nu),\qquad
 h_B=\frac{|B|+1}{n}.
\]
Here \(\mathbf a_S\) denotes the labels indexed by \(S\). We sum over \(B\)
with \(|S|\ge2\), allowing \(B=\varnothing\).
By~\cite[Theorem~2]{PPZ}, \(w_B\ge0\), and \(0<h_B<1\).

\paragraph{The cotangent and Hodge entries.}
On the normalization in \eqref{TRR}, express \(\psi_i\) by the genus-zero
recursion separating \(i\) from the two branches of the node. The component
containing \(i\) carries precisely the markings in \(S\), together with the
new node. Factorization gives
\[
 \int W\lambda_1\psi_i=\sum_{B:\,i\notin B} w_B.
\]
A genus-one primary integral with \(m\ge1\) markings vanishes, since its
label sum would be \(mr\). Thus a genus-one integral with a single
\(\psi\)-class equals the one with \(\lambda_1\) in its place by \eqref{TRR}.
Expanding \(\psi_i\) in \(\int W\psi_i\psi_j\), a tail contributes only
if \(j\in B\), in which case its contribution is \(w_B\). Consequently
\[
 \int W\psi_i\psi_j
 =\sum_B w_B\bigl(1-\mathbf1_{i\in B}\mathbf1_{j\in B}\bigr),
 \qquad \int W\lambda_1^2=\int W\lambda_2=0.
\]
The last two vanishings follow by pullback from \(\overline{\mathcal M}_{1,1}\)
and by rank, respectively.

\paragraph{The \(\kappa\)-entries.}
Let \(*\) be an extra marking with label zero. By the unit axiom and
the projection formula, \(\int W\lambda_1\kappa_1=\int\pi^*W\,\lambda_1\psi_*^2\).
Normalize the nonseparating node as above and apply the genus-zero recursion
to one power of \(\psi_*\), separating \(*\) from the two branches. On the
component carrying \(*\) the remaining power gives the dilaton factor
\(|S|-1\). The term with \(|S|=1\) vanishes on \(\overline{\mathcal M}_{0,3}\).
Hence
\[
 \int W\lambda_1\kappa_1=\sum_B (|S|-1)w_B.
\]
In \(\int W\kappa_2=\int\pi^*W\,\psi_*^3\), applying \eqref{TRR} at \(*\)
leaves only the Hodge term, because every separating term has a genus-one
primary factor. Thus \(\int W\kappa_2=\int W\lambda_1\kappa_1\).

On a genus-one component with \(m\ge1\) markings and Witten class \(W'\),
the same argument followed by \(\pi_*\psi_*=m\) gives
\(\int W'\kappa_1=m\int W'\lambda_1\).
The logarithmic \(\kappa_1\) restricts to the sum of the two \(\kappa_1\)'s
on a separating boundary, with the node counted on each component.
This follows by restricting the log dualizing sheaf to the normalization
and pushing forward its squared first Chern class.
In the expansion of \(\int W\psi_i\kappa_1\) by \eqref{TRR}, only the
\(\kappa_1\) on the genus-one component can contribute to a separating term.
That component has \(|B|+1\) markings. We get
\[
 \int W\psi_i\kappa_1
 =\int W\lambda_1\kappa_1+\sum_{B:\,i\notin B}(|B|+1)w_B.
\]
Finally, expand one \(\psi_*\) in
\(\int W\kappa_1^2=\int\pi^*(W\kappa_1)\psi_*^2\).
The Hodge term gives \(n\int W\lambda_1\kappa_1\).
For a separating term the tail with \(*\) and \(S\) gives the dilaton
factor \(|S|-1\), and the genus-one component gives the factor \(|B|+1\).
Indeed, for \(|S|\ge2\) forgetting \(*\) preserves the tail, so the
preceding restriction rule applies to \(\pi^*\kappa_1\). For \(|S|=1\)
the remaining \(\psi_*\) vanishes. This proves
\[
 \int W\kappa_1^2
 =\sum_B (|S|-1)(n+|B|+1)w_B
 =n^2\sum_B(1-h_B^2)w_B .
\]

\paragraph{The signature.}
Divide \eqref{P} by \(n^s\) to account for the factors \(\kappa_0=n\).
This positive scalar does not affect Lorentzianity.
Let \(H\) be the resulting Hessian, and let \(\mathbf1\) be the all-ones
vector in \(\mathbb R^{n+s+\ell}\). Write \(D_y\) for the diagonal matrix
with ones in the \(y\)-coordinates and zeros elsewhere. Define
\[
 v_B=\bigl((\mathbf1_{i\in B})_{i=1}^n,\,
             h_B\mathbf1_s,\,\mathbf1_\ell\bigr).
\]
The preceding formulas and the factorials in \eqref{P} give
\[
 H=\sum_B w_B\left(\mathbf1\mathbf1^{\mathsf T}
       -v_Bv_B^{\mathsf T}-h_B(1-h_B)D_y\right).
\]
In particular, the entry for two distinct \(\kappa\)-factors uses
\(\int W\kappa_1^2/n^2\), whereas a diagonal entry uses
\(\int W\kappa_2/n\). This accounts for the last term.
All entries are nonnegative. On \(\mathbf1^\perp\) the quadratic form
is nonpositive. For \(\epsilon>0\) the matrix
\(H+\epsilon(2\mathbf1\mathbf1^{\mathsf T}-I)\) has positive entries,
is negative definite on \(\mathbf1^\perp\), and is positive on the
all-ones vector. It therefore defines a strictly Lorentzian quadratic.
Letting \(\epsilon\) tend to zero proves the assertion, including when
\(H\) is singular.
\end{proof}

\pagebreak[3]
\begin{corollary}\label{cor:quad-balance}
Conjecture~\ref{conj:balance} holds for \(g=1\) and \(d=2\), including unequal labels.
\end{corollary}
\begin{proof}
For \(s=\ell=0\), the only transfer with a gap of at least two is
\((0,2)\mapsto(1,1)\), up to interchanging the markings.
The formula for \(H\) above gives
\[
 H_{ij}-H_{ii}=\sum_{\substack{i\in B\\j\notin B}} w_B\ge0,\qquad
 H_{ij}-H_{jj}=\sum_{\substack{j\in B\\i\notin B}} w_B\ge0 .
\]
Thus the mixed intersection number dominates both pure ones.
\end{proof}

\begin{proposition}[Strictness in genus one]\label{prop:strict}
Suppose \(g=1\), \(d=2\) and \(\ell=0\). For every \(s\ge0\), all coefficients
of \eqref{P} are positive. The polynomial is strictly Lorentzian unless,
up to permutation,
\[
 \mathbf a=(n-2,n-2,\underbrace{r-2,\ldots,r-2}_{n-2}).
\]
In this exceptional case the Hessian has nullity \(1\) if \(r>n\) and
\(n-1\) if \(r=n\).
\end{proposition}

\begin{proof}
Write \(b_i=r-2-a_i\) and \(k=r-n\). Since \(\sum_i b_i=2k\), we have
\(k\ge0\). We first determine which weights \(w_B\) in the proof of
Proposition~\ref{quad} are positive.

For a genus-zero primary integral with \(m\ge3\) labels satisfying the
dimension constraint, let the complementary labels be \(r-2\) minus the
given labels. They sum to \(2(r+1-m)\). By~\cite[Theorem~2]{PPZ}, the
integral is positive precisely when no complementary label exceeds
\(r+1-m\). Indeed, by self-duality an \(SL_2\)-invariant requires the largest
symmetric power to occur in the tensor product of the others, whose highest
weight is the sum of their weights. Conversely, place the \(2(r+1-m)\) positions in
consecutive blocks of the given sizes around a circle. If no block exceeds
half the total, opposite positions belong to different blocks. Taking one
determinant of the two corresponding vectors in \(\mathbb C^2\) for each
opposite pair gives a nonzero invariant polynomial of the required
multidegree. For total weight zero use the constant \(1\).

Set \(t=|B|\le n-2\) and \(b_B=\sum_{i\in B}b_i\). We claim that
\begin{equation}\label{eq:positive-cuts}
 w_B>0\quad\Longleftrightarrow\quad
 b_B+t\le k\quad\text{and}\quad b_i\le k+t\ \text{for every }i\notin B .
\end{equation}
In the first primary factor the dimension constraint forces
\(r-2-\mu=b_B+2t\). The bound on each complementary label is \(k+t\),
giving the two necessary inequalities. Conversely, these inequalities
give \(b_B+2t\le k+t\le r-2\), so the forced label is allowed and the first
factor is positive. In the second factor choose \(\nu=t\). Its complementary
labels are
\[
 (b_i)_{i\in B},\quad r-2-b_B-2t,\quad r-2-t,\quad t.
\]
They sum to \(2(r-2-t)\) and each lies between \(0\) and \(r-2-t\),
since \(b_B\le k-t\) and \(2t\le k+n-2=r-2\).
This proves~\eqref{eq:positive-cuts}.

Relabel so that \(b_1\) is largest. If \(b_1\le k\), then \(w_\varnothing>0\).
If \(b_1=k+u>k\), then \(1\le u\le n-2\) and
\(\sum_{i\ne1}b_i=k-u\). Thus every \(u\)-element subset of
\(N\setminus\{1\}\) has positive weight. In either case, for each \(i\)
some \(B\) with \(w_B>0\) omits \(i\). The formula for \(H\) now shows
that all its entries are positive.

Let \(v=(\xi,\eta)\in\mathbf1^\perp\), with \(\xi\) in the \(x\)-coordinates
and \(\eta\) in the \(y\)-coordinates. The sum of squares in the formula
for \(H\) shows that \(v^{\mathsf T}Hv=0\) precisely when
\[
 \eta=0,\qquad \sum_i\xi_i=0,\qquad
 \sum_{i\in B}\xi_i=0\quad\text{whenever }w_B>0 .
\]
Each such vector lies in \(\ker H\). On a complementary subspace within
\(\mathbf1^\perp\) the form is negative definite, and the all-ones vector
gives a positive direction. Thus the displayed equations describe the
entire kernel.

If \(b_1>k\), comparing two \(u\)-element subsets that differ by a single
exchange shows that \(\xi_2,\ldots,\xi_n\) are equal. Their sums over
these subsets vanish, so they all vanish, as does \(\xi_1\).
If \(b_1\le k\), any \(i\) with \(b_i<k\) has \(w_{\{i\}}>0\)
by~\eqref{eq:positive-cuts}. Such an \(i\) can occur only for \(n\ge3\),
since \(\sum_i b_i=2k\). No \(B\) with \(w_B>0\) contains an index
with \(b_i=k\). The kernel therefore consists of the vectors of
sum zero supported on the indices with \(b_i=k\). For \(k>0\), two such
indices force all remaining \(b_i\) to be zero. For \(k=0\) all \(b_i\)
vanish. Translating back to the spin labels gives the stated exception
and nullities.
\end{proof}

\paragraph{Equality with all labels nonzero.}\label{example}
Take \(r=3\), \(g=1\), \(\mathbf a=(1,1,1)\) and \(s=\ell=0\).
A two-mark tail has two labels equal to \(1\), violating the three-point rule.
Thus only \(B=\varnothing\) contributes. Then \(\mu=1\) and the four-point
factor is \(1/3\) by~\cite[Section~2]{LVX}. Both choices of \(\nu\) give
three-point value \(1\), so \(w_\varnothing=2/(24\cdot3)\). Consequently
\[
 H_{ij}=\frac1{36}\quad\text{for every }i,j,\qquad
 F_{1,(1,1,1)}^{(3)}(\mathbf x)=\frac{(x_1+x_2+x_3)^2}{72}.
\]
The Hessian is \(\mathbf1\mathbf1^{\mathsf T}/36\) with eigenvalues
\(\tfrac1{12},0,0\). It annihilates every vector whose coordinates sum to
zero. Thus redistributing degree between any two markings gives
\(A_0=A_1=A_2=1/36\), and equality holds in~\eqref{eq:log}.

\begin{corollary}[Singular Hessians in every degree]\label{cor:all-degrees}
Let \(g=1\), \(\ell=0\), \(s,t\ge0\) and \(2\le n_0\le r\). Append \(t\)
zero labels to the exceptional list of Proposition~\ref{prop:strict}, so that
\[
 \mathbf a=(n_0-2,n_0-2,\underbrace{r-2,\ldots,r-2}_{n_0-2},
                              \underbrace{0,\ldots,0}_{t}).
\]
Then \(d=t+2\), all coefficients of \eqref{P} are positive, and the Hessian
of \(\partial_{x_{n_0+1}}\cdots\partial_{x_{n_0+t}}F\) is singular.
Thus for every \(2\le n_0\le r\) we obtain Lorentzian polynomials in
every degree \(d\ge2\) for which strictness fails.
\end{corollary}

\begin{proof}
Here \(c=n_0-2\), so \(d=t+2\). Write \(n=n_0+t\).
Let \(H\) be the Hessian in the statement and \(H^0\) the Hessian for
the original list with \(s=0\). For \(i,j\le n_0\) the dilaton equation
at the appended markings gives
\[
 H_{ij}=n^s\left(\prod_{u=0}^{t-1}(n_0+u)\right)H^0_{ij}.
\]
Indeed, the \(\kappa_0\)-factors give \(n^s\) before any marking is
forgotten. The first two rows of \(H^0\) agree by Proposition~\ref{prop:strict}
and its proof. In every other column of \(H\) the first two entries agree
by symmetry of the first two markings. Thus
\(H(\varepsilon_1-\varepsilon_2)=0\).

For positivity, induct on \(t\) simultaneously for all \(s\), starting
with Proposition~\ref{prop:strict}. Forget the last appended marking
\(*\) by \(\pi\). The unit axiom pulls back Witten's class. Remove the
positive scalar factors \(\kappa_0=n\) and expand each remaining factor
using \(\kappa_k=\pi^*\kappa_k+\psi_*^k\) for \(k>0\).
In a term containing \(\psi_*^h\) with \(h>0\), each old \(\psi_i\)
may be replaced by \(\pi^*\psi_i\) since their difference is supported
on a three-point tail where \(\psi_*\) vanishes. Pushing forward then
inserts \(\kappa_{h-1}\), giving a positive integral by induction.
If \(h=0\), all \(\kappa\)-factors are pulled back, and the string
equation gives a sum of positive integrals, one for each positive old
cotangent exponent, possibly an empty sum. Some term has \(h>0\) or
a positive old exponent since the total degree is \(t+2\).
For \(n_0=2,3\) Lorentzianity follows from Proposition~\ref{div}.
For all \(n_0\) it follows from Theorem~\ref{thm:append}(1) below,
whose proof uses Proposition~\ref{quad} independently of this corollary.
\end{proof}

\section{Individual balancing in genus zero}\label{sec:rational}

In genus zero we can compare the two sides of a transfer without assuming
Conjecture~\ref{conj:lor}. The two labels at a separating node determine the
size of the comparison.

\begin{theorem}\label{thm:zero-transfer}
For \(g=0\) every sequence~\eqref{eq:slice} is either identically zero or
positive and strictly log-concave. For \(0\le k<m\) it satisfies
\begin{equation}\label{eq:rat-bound}
 \frac{r(m-k-1)+b+2}{r(k+1)+a}\,A_k
 \ \le\ A_{k+1}\ \le\
 \frac{r(m-k)+b}{rk+a+2}\,A_k .
\end{equation}
In particular, Conjecture~\ref{conj:balance} holds if \(q\ge p+3\) or if
\(q=p+2\) and \(a\le b+2\). This proves it for every genus-zero label
list when \(2\le r\le4\).
\end{theorem}

\begin{proof}
The genus-zero primary numbers are nonnegative by~\cite[Theorem~2]{PPZ}.
Topological recursion~\cite[Section~5]{JKV} expresses a descendant with
a positive exponent as a sum of products with smaller total exponent.
Thus all genus-zero descendants are nonnegative.

Fix \(k<m\), put \(\gamma=(k,m-k-1,e_3,\ldots,e_n)\), and write
\[
 X=W\prod_i\psi_i^{\gamma_i},\qquad
 h_i=r-a_i-r\gamma_i,\qquad h_S=\sum_{i\in S}h_i.
\]
The class \(X\) has dimension one, and the dimension constraint gives
\(\sum_i h_i=3r+2\). For a stable split \(S\mid S^c\) with \(1\in S\)
and \(2\notin S\), set \(w_S=\int X\delta_S\), where \(\delta_S\) denotes
the corresponding boundary divisor. Factorization gives \(w_S\ge0\).
If \(w_S>0\), the dimension constraint on the component carrying \(S\)
forces its node label \(\mu\) to satisfy
\[
 |S|-2=\frac{2-r+\sum_{i\in S}a_i+\mu}{r}
               +\sum_{i\in S}\gamma_i,\qquad h_S=r+2+\mu .
\]
Consequently \(L_S=2r-h_S=r-2-\mu\) is the label on the opposite
branch and \(0\le L_S\le r-2\).

For each \(j\ge3\) express \(\psi_2\) by the boundary divisors separating
\(2\) from \(1,j\), and \(\psi_1\) by those separating \(1\) from \(2,j\).
This gives
\[
 \sum_{S:\,j\in S}w_S=A_k,\qquad
 \sum_{S:\,j\notin S}w_S=A_{k+1},\qquad
 \sum_S w_S=A_k+A_{k+1}.
\]
These identities apply since \(m>0\) implies \(n\ge4\).
Multiplying the first by \(h_j\) and summing over \(j\ge3\) gives
\(\sum_S h_S w_S=(3r+2-h_2)A_k+h_1 A_{k+1}\).
Subtracting this from \(2r\sum_S w_S\) yields
\begin{equation}\label{eq:node-transfer}
 \bigl(r(k+1)+a\bigr)A_{k+1}
 -\bigl(r(m-k-1)+b+2\bigr)A_k
 =\sum_{S:\,w_S>0} L_S w_S .
\end{equation}
The two bounds on \(L_S\) give~\eqref{eq:rat-bound}.

All the factors in~\eqref{eq:rat-bound} are positive, so a zero propagates
through the entire sequence. Otherwise, for \(0<k<m\),
\[
 \frac{A_{k+1}}{A_k}\le\frac{r(m-k)+b}{rk+a+2}
 <\frac{r(m-k)+b+2}{rk+a}\le\frac{A_k}{A_{k-1}} .
\]
The first factor in~\eqref{eq:rat-bound} at \(k=p\) is at least one
precisely when \(r(q-p-2)+b+2-a\ge0\). This proves the assertions.
\end{proof}

In particular, each nonzero two-variable polynomial \(G\) in the proof
of Proposition~\ref{prop:log} is strictly Lorentzian in genus zero.
This controls the two-by-two principal submatrices of each Hessian.
Conjecture~\ref{conj:lor} requires the signature of the whole Hessian.

\begin{theorem}\label{thm:extremes}
Suppose \(g=0\) and every label in \(P\) belongs to \(\{0,r-2\}\).
The two distinguished labels \(a,b\) and all descendant exponents are
arbitrary. Then for \(p+q=m,\ q\ge p+2\) and \(p<j<q\) one has
\begin{equation}\label{eq:strong-transfer}
 A_p\le A_j .
\end{equation}
In particular Conjecture~\ref{conj:balance} holds, even when \(q=p+2\)
and \(a>b+2\).
\end{theorem}

\begin{proof}
Write \(\bar u=r-2-u\). We first record a selection rule for primary
insertions of label \(r-2\). A nonzero genus-zero correlator
\[
 \left\langle\tau_{h,u}\tau_{0,v}\tau_{0,r-2}^{\,t}\right\rangle_0
\]
has \(v=u\) for even \(h\) and \(v=\bar u\) for odd \(h\).
For \(h=0\) the invariant in~\cite[Theorem~2]{PPZ} has only two possibly
nontrivial factors, of highest weights \(\bar u,\bar v\).
Its nonvanishing forces \(u=v\). For \(h>0\), apply recursion at the
first marking, separating it from the second and a third marking.
The primary component forces its node label to be \(v\), and the other
component has labels \(u,\bar v\) and exponent \(h-1\) at the first marking.
This proves the rule by induction.

Suppose first that \(P\) consists entirely of \(\tau_{0,r-2}\).
We may assume the sequence is positive by Theorem~\ref{thm:zero-transfer}.
The rule at \(k=m\) forces \(b=a\) for even \(m\) and \(b=\bar a\) for odd
\(m\). For even \(m\), symmetry and log-concavity give~\eqref{eq:strong-transfer}.
For odd \(m\), the same rule on the component carrying \(S\) in
\eqref{eq:node-transfer} shows that every contributing \(L_S\) equals
\(L_k=\bar a\) for even \(k\) and \(L_k=a\) for odd \(k\). Thus
\[
 \frac{A_{k+1}}{A_k}
 =\frac{r(m-k-1)+b+2+L_k}{r(k+1)+a-L_k}.
\]
Since \(q-p\) is odd and at least three, \(A_{p+1}\ge A_p\).
In the product of these ratios for \(p\le k\le q-2\), pair the numerator
at \(k\) with the denominator at \(m-2-k\). These indices have opposite
parity and \(L_k+L_{m-2-k}=r-2\). The numerator exceeds its paired
denominator by \(r+b-a>0\). Hence \(A_{q-1}\ge A_p\), and log-concavity
gives the result at all intermediate indices.

Now allow primary units \(\tau_{0,0}\) in \(P\). Deleting one by the
string equation gives \(A_j=B_{j-1}+B_j\), where \(B\) is the shorter
sequence of total degree \(m-1\) in the two markings and \(B_{-1}=B_m=0\).
Induct on the number of primary units. For \(p<j<q\) we have
\(B_{p-1}\le B_j\) and \(B_p\le B_{j-1}\). The first comparison uses the
endpoints \(p-1,q\) when \(p>0\), and the second uses \(p,q-1\), allowing
equality when \(j-1=p\). This proves~\eqref{eq:strong-transfer}.

Finally, a genus-zero correlator with exactly one label outside
\(\{0,r-2\}\) vanishes. For three primaries this follows from the
three-point rule. With more primaries a unit gives zero, and without
a unit the invariant has exactly one nontrivial factor. Recursion
preserves the vanishing, since a node with an interior label has an
interior label on both branches, and otherwise the original exceptional
label is the only one on its component.
For a positive exponent in \(P\), apply recursion there, separating its
marking from the two distinguished ones. The component away from the pair
therefore forces the new node to have label \(0\) or \(r-2\). Its contribution
is nonnegative and independent of \(j\). The remaining component has lower
total descendant degree outside the pair. Induction on that degree completes
the proof.
\end{proof}

\begin{proposition}\label{prop:fbal}
In genus zero Conjecture~\ref{conj:balance} holds for \(c\le1\) with
arbitrary labels. In fact let \(D\) be any divisor on
\(\overline{\mathcal M}_{0,n}\) nonnegative on every \(F\)-curve and put
\[
 A_k(D)=\int D\,\psi_1^k\psi_2^{m-k}\prod_{i\ge3}\psi_i^{e_i},
 \qquad m=n-4-\sum_{i\ge3}e_i\ge0 .
\]
Then \(B_j=A_{j-1}(D)/\binom{m+2}{j}\) for \(1\le j\le m+1\),
with \(B_0=B_{m+2}=0\), is a concave sequence.
\end{proposition}

\begin{proof}
Put \(N=m+2\). First suppose \(e_i=0\) for \(i\ge3\), so \(N=n-2\).
Let \(R=\{3,\ldots,n\}\). Express the divisor as \(D=\sum d_S\delta_S\), counting each split once
with \(d_S=d_{S^c}\) and putting \(d_S=0\) for singletons and their complements.
Such an expression exists since \(\mathcal M_{0,n}\) is an open subset
of affine space obtained by fixing three points at \(0,1,\infty\), so
its Picard group is zero.

The genus-zero cotangent formula gives, for \(0\le j\le N\),
\[
 B_j=\frac{1}{\binom Nj}\sum_{\substack{S\subseteq R\\ |S|=j}}
             d_{\{1\}\cup S}
       +\frac{j(N-j)}{N(N-1)}\sum_{\{u,v\}\subseteq R}d_{\{u,v\}} .
\]
Indeed a split separating \(1,2\) contributes one if the side containing
\(1\) carries \(j\) other points, and zero otherwise. A split keeping them
together must have exactly two points on the other side and contributes
\(\binom{N-2}{j-1}\) before normalization.

Choose uniformly a \(j\)-subset \(S\) of \(R\) and then two distinct
elements \(u,v\) of \(R\setminus S\). Put \(T=\{1\}\cup S\).
For \(0\le j\le N-2\), \(2B_{j+1}-B_j-B_{j+2}\) is the mean of
\[
 d_{T\cup\{u\}}+d_{T\cup\{v\}}+d_{\{u,v\}}-d_T-d_{T\cup\{u,v\}} .
\]
This is the degree of \(D\) on the \(F\)-curve whose four blocks are
\(T,\{u\},\{v\}\) and the remaining markings. The three positive terms
come from the three degenerations of the moving four-pointed component,
and the negative terms from the normal bundles of the fixed tails.
This proves concavity.

If some \(e_i>0\) for \(i\ge3\), expand one \(\psi_i\) by recursion
separating \(i\) from \(1,2\). On each product of moduli spaces the
restriction of \(D\) is a sum of pullbacks from the factors, as follows
by restricting its boundary expression, including the normal bundle
term. Group the terms on each factor before testing nonnegativity.
The resulting divisor on either factor is nonnegative on its \(F\)-curves,
since we can fix a maximally degenerate curve on the other factor. If \(D\) is on
the factor carrying \(1,2\), apply induction on the other exponents.
If \(D\) is on the opposite factor, its intersection with the remaining
cotangent powers is nonnegative by recursion down to \(F\)-curves.
The ordinary cotangent integral on the factor carrying \(1,2\) is a
nonnegative multiple of \(\binom mk\), giving a multiple of \(j(N-j)\)
after normalization, with \(N=m+2\). This proves the induction.

Concavity and the two zero endpoints imply \(B_j\ge0\) and
\(B_{j+1}\ge (N-j-1)B_j/(N-j)\). Thus
\[
 A_{p+1}(D)\ge\frac{q}{p+2}\,A_p(D),\qquad p+q=m,\quad q>0 .
\]
For \(c=1\) take \(D=W\) by Proposition~\ref{div}. For \(c=0\) the
ordinary genus-zero cotangent formula applies directly.
\end{proof}

\begin{theorem}\label{thm:three}
In genus zero Conjecture~\ref{conj:balance} holds if \(a-b\le3\).
In particular it holds for all label lists and all exponents when
\(2\le r\le5\).
\end{theorem}

It remains to consider \(a-b=3,\ q=p+2\). As in the proof of
Theorem~\ref{thm:extremes}, recursion at a positive exponent outside
the pair, separating its marking from the pair, reduces the assertion
to primary insertions outside the pair. The new node may have any
label. We will use the primary generating series to do this comparison.

\paragraph{The two-point recursion.}
Put \(N=r-1\ge4,\ M=r-2,\ \alpha=a+1,\ \beta=b+1\), so
\(\alpha=\beta+3\). Let \(\langle\!\langle Q\rangle\!\rangle\) denote
the series obtained by appending \(m_j\) copies of \(\tau_{0,j}\) to
\(Q\) and summing the genus-zero numbers with weights
\(\prod_{j=0}^M t_j^{m_j}/m_j!\), omitting unstable terms.
Use indices \(1,\ldots,N\) for matrices. Put
\[
 \begin{gathered}
 F_{k,l}=\langle\!\langle\tau_{k,a}\tau_{l,b}\rangle\!\rangle,\qquad
 J_{uv}=\mathbf1_{u+v=r},\qquad S_0=I,\\
 (S_h)_{uv}=\langle\!\langle\tau_{h-1,u-1}\tau_{0,N-v}
                    \rangle\!\rangle\quad(h\ge1),\\
 C_j=\partial_{t_j}S_1,\qquad E=\sum_{j=0}^M(r-j)t_j\partial_{t_j},
 \qquad K=ES_1 .
 \end{gathered}
\]
These matrices are coefficientwise nonnegative. Recursion and the
dimension constraint give
\begin{align}
 \partial_{t_j}S_h&=S_{h-1}C_j,\qquad
 (S_{h-1}K)_{uv}=(rh+u-v)(S_h)_{uv},\label{eq:Srec}\\
 \partial_{t_j} F_{k,l}&=(S_k C_j J S_l^{\mathsf T})_{\alpha,\beta}.
 \label{eq:Frec}
\end{align}
Indeed, separate the first descendant from the other insertion and the
marking added by \(\partial_{t_j}\). Its component supplies \(S_{h-1}\)
in~\eqref{eq:Srec}. In~\eqref{eq:Frec} do this at both positive
exponents, leaving the primary three-point series in the middle.
A zero exponent needs no recursion. Commuting two derivatives of \(S_2\)
shows that the \(C_j\) commute, so they commute with \(K\).
Also \(JK^{\mathsf T}J=K\) and \(JC_j^{\mathsf T}J=C_j\) by symmetry.

Write \(\Delta=F_{p+1,p+1}-F_{p,p+2}\) and \(T=r(p+1)+\beta+1\).
Expanding one \(S\)-factor in each term gives
\begin{equation}\label{eq:middle}
 \partial_{t_j}\Delta=(S_p H J S_{p+1}^{\mathsf T})_{\alpha,\beta},
 \quad H_{uv}=\sum_{i=1}^N
 \left(\frac{K_{ui}(C_j)_{iv}}{T+2-i}
       -\frac{(C_j)_{ui}K_{iv}}{T-1+i}\right).
\end{equation}
All inequalities of series below are coefficientwise. Since \(K C_j=C_j K\),
subtract \(1/(T+1)\) from both reciprocals. This gives
\begin{equation}\label{eq:middle-low}
 T(T+1)H_{uv}\ge
 \sum_{i=2}^N(i-1)K_{ui}(C_j)_{iv}-(C_j)_{u1}K_{1v}.
\end{equation}
The first row of \(C_j\) is supported at \(v=j+1\) by the unit axiom,
so for \(v\ne j+1\) the right hand side is nonnegative by commutation.

\begin{lemma}\label{lem:interior-transfer}
If \(2\le j\le M-1\), then \(H\ge0\).
\end{lemma}

\begin{proof}
We need only column \(j+1\). We first give an elementary bound for
\(SL_2\) multiplicities. For nonnegative weights of sum \(2h\) let
\(m_0\) be the invariant dimension in the tensor product of the
corresponding symmetric powers. Let \(m_b\) denote the new dimension
when one specified weight \(b<h\) is raised by two. Then
\begin{equation}\label{eq:break}
 (b+1)m_b\ge m_0 .
\end{equation}
Indeed, \(m_0\) counts noncrossing perfect matchings of consecutive
blocks of these sizes, with no edge internal to a block. This follows
from Clebsch--Gordan. Reading the blocks from left to right, a block of
size \(s\) closes \(j'\) of the last \(l\) open ends, then opens
\(s-j'\) new ones. The possible new counts \(l+s-2j'\) are exactly the
summands of \(\operatorname{Sym}^l\otimes\operatorname{Sym}^s\), each
with multiplicity one. Place the specified block first. There is at
least one arc not incident to it. Take the first outermost such arc
in a gap between consecutive partners of the block, including the
two extreme gaps. Number the gaps from left to right starting at zero.
For the gap numbered \(j\), insert two adjacent positions just after
the first \(b-j\) positions of the block. For \(b=0\) there is
just one gap. Break the chosen arc and join its ends to the new positions
in the unique noncrossing order. Each image has at most \(b+1\)
preimages, by choosing the two consecutive new positions and rejoining
their partners. This proves~\eqref{eq:break}.

Consider a nonzero term of \((C_j)_{u1}K_{1,j+1}\), where
\(K_{1,j+1}=(r-j)t_j\). Distinguish the occurrences in its monomial
by taking derivatives at the origin. Let \(B\) be the list of the
\(m+1\) resulting labels, \(k\) the number equal to \(j\), and put
\[
 b_l=M-l\quad(l\in B),\qquad J_0=M-j,\qquad L=N-u,\qquad h=M-m.
\]
Sums over \(B\) count occurrences. We have \(m\ge1\) by the three-point
rule and every \(l\ge1\) by the unit axiom. The primary factor has
complementary weights \(L,0,(b_l)_{l\in B}\), of sum \(2h\).
Write \(m_0>0\) for its invariant dimension. In particular
\(L,b_l\le h\). By~\cite[Theorem~2]{PPZ}, the negative contribution
in absolute value is \(k(J_0+2)m!\,m_0/r^m\).

In the positive sum of~\eqref{eq:middle-low} keep just the terms with
one extra label \(l\) on the \(C_j\) side. For \(b_l<h\) we have
\(i=b_l+3\le N\). The four-point factor with labels
\(i-1,M-j,j,l\) equals \(d_l/r\), where
\(d_l=\min(j,J_0,l-1,b_l+1)\). On the \(K\) side the complementary
weight \(b_l\) is replaced by \(b_l+2\), and the Euler factor is
\(r+u-i=2M-L-b_l=2m+\sum_{l'\ne l} b_{l'}\). The other factorial is
\((m-1)!\). Thus, by~\eqref{eq:break}, it suffices to prove
\begin{equation}\label{eq:finiteweights}
 \sum_{l:\, b_l<h}\frac{b_l+2}{b_l+1}\,d_l
       \left(2m+\sum_{l'\ne l}b_{l'}\right)
 \ge m k (J_0+2).
\end{equation}

For \(b_l<h\) we have \(l\ge m+1\), so \(d_l\ge1\).
If \(m=1,\ k=1\), the label other than \(j\) contributes at least
\(2+J_0\) whenever its weight is less than \(h\). Otherwise \(j\)
contributes at least \(2+h>2+J_0\), since \(J_0\le M-2<h\).
If \(m=1,\ k=2\), each occurrence contributes at least \(2+J_0\).
This proves~\eqref{eq:finiteweights} for \(m=1\).

Let \(m\ge2\). If two weights in \(B\) equal \(h\), they are the only
positive ones, \(J_0=h,\ k=2,\ L=0\). The left side is \(4M(m-1)\),
at least \(2m(h+2)\) since \(M=m+h\). Otherwise at least \(m\) terms
contribute. If \(k=1\), use the \(m\) terms other than \(j\) whenever
possible. Each has last factor at least \(2m+J_0\). If one is missing,
the term for \(j\) itself has last factor at least \(2m+h\).

Suppose \(k\ge2\). Every last factor is at least \(2m+(k-1)J_0\).
If \(J_0\ge2\), the product of the first two factors is at least two,
since \(l\ge m+1\ge3\) and \(j\ge2\). Now
\(2(2m+(k-1)J_0)\ge k(J_0+2)\) by \(k\le m+1\).
If \(J_0=1\), the last factor alone suffices when \(k<m\).
For \(k\ge m\), the \(k\) occurrences of \(j\) all have \(b_l=1<h\)
(the excluded two-weight case covers \(h=1\)).
They contribute at least \(\tfrac32 k(2m+k-1)\ge 3mk\).
This proves the lemma.
\end{proof}

\begin{proof}[Proof of Theorem~\ref{thm:three}]
Lemma~\ref{lem:interior-transfer} and~\eqref{eq:middle} treat every
monomial containing some \(t_j,\ 2\le j\le M-1\). We may set those
variables to zero. Write
\((t_0,t_1,t_M)=r(w,x,z)\), \(K'=K/r\). If \(x\) does not occur,
Theorem~\ref{thm:extremes} applies. We therefore take \(j=1\) in
\eqref{eq:middle} and put \(G=T(T+1)H/r\).

\paragraph{The three remaining variables.}
By the primary formula the following are all contributions to row
\(i\) of \(K'\). Entries in the same position are added.
\begin{equation}\label{eq:threeK}
\begin{array}{c|c|c}
 \text{column}&\text{entry}&\text{condition}\\ \hline
 i&rw&\text{all }i\\
 i+1&Nx&i<N\\
 1&Nx^2&i=N\\
 i-1&(N+2)xz&i>1\\
 r-i&2z^i&\text{all }i
\end{array}
\end{equation}
Indeed a unit supplies the diagonal. For a term \(x^s z^t\) in
column \(v\), the two end weights in the invariant are \(N-i,v-1\)
and the other nonzero weights are \(s\) copies of \(M-1\).
The weight equation is \(Ns+2t=r+i-v\le2N\).
For \(s=0\) the end weights must agree. For \(s=1\), the bound on
the largest complementary weight gives \(t\le1\). For \(s=2\) one
must have \(t=0,\ i=N,\ v=1\). In all cases the multiplicity is one.
Thus \(C_1\) has entries \(1\) at \(i,i+1\), \(x\) at \(N,1\),
and \(z\) at \(i,i-1\), with indices in range, as follows by dividing
each entry of~\eqref{eq:threeK} by \(r+i-v\) and differentiating in \(x\).

There is only one possible negative coefficient in \(G\).
The bounds needed below are
\begin{equation}\label{eq:threeG}
\begin{array}{ll}
 [x^2]G_{N,2}=-N,& [xw]G_{N,1}\ge (N-2)r,\\
 {}[xz]G_{2,2}\ge2N,& [xz]G_{N,N}\ge(2N-5)N,\\
 {}[x]G_{i,i+2}\ge(2i-1)N\quad(1\le i\le N-2),&
 [x^2]G_{N-1,1}\ge(2N-3)N .
\end{array}
\end{equation}
To check this,~\eqref{eq:middle-low} leaves possible negative terms
only in column two, in rows \(2,N\). In~\eqref{eq:middle} the two
successive forward steps through index \(i+1\) give
\[
 N\,T(T+1)\frac{2i-1}{(T+1-i)(T+i)}
\]
for \(1\le i<N\), including the step \(N\to1\) at the end.
Through index one the step \(N\to1\to2\) gives \(-N\).
The unit term at \(N,1\) gives
\(r(N-2)(T+1)/(T+2-N)\). At \(2,2\) the indicated coefficient is
\(N(T+1)/(T-1)+(N+2)T/(T+2)\ge2N\).
At \(N,N\) it is
\[
 T(T+1)\left\{N\left(\frac1{T+3-N}-\frac1{T+N-2}\right)
              +2\left(\frac1{T+3-N}-\frac1T\right)\right\}
 \ge (2N-5)N .
\]

\paragraph{Absorbing the negative entry.}
Put
\[
 D=pr+\beta+2,\qquad L_i=D+i-2,\qquad R_i=D+1-i,\qquad
 V_{iv}=K'_{iv}/L_i.
\]
Then \(J S_{p+1}^{\mathsf T}=rV J S_p^{\mathsf T}\) in the column
indexed by \(\beta\), by~\eqref{eq:Srec}. For \(p=0\) only
\((GV)_{\alpha,r-\beta}\) matters. A negative term would require
\(\alpha=N\), hence \(r-\beta=4\). Row two of \(V\) can then contribute
only through \(N-1=4\), and the negative term is dominated by the
\(N,N\) entry of \(G\) since
\((2N-5)(N+2)/L_N\ge 2/L_2\) for \(N=5\).

Let \(p\ge1\), so \(D\ge N+4\), and set \(U_{ui}=K'_{ui}/R_i\).
For the next calculation put \(C_w=C_0=I\) and \(C_z=C_M\).
For \(y\in\{w,z\}\), after the
substitution \(t_0=rw,\ t_1=rx,\ t_M=rz\), we have
\(\partial_y S_h=rS_{h-1}C_y\) for \(h\ge1\). In row \(\alpha\),
\(S_p=rS_{p-1}U\) since \(pr+\alpha-i=R_i\). Using also the
column identity for \(V\), differentiation of~\eqref{eq:middle} gives
\begin{equation}\label{eq:absorb}
 \partial_y\partial_{t_1}\Delta
 =\frac{r^3}{T(T+1)}
 \left[S_{p-1}\bigl(C_yGV+UGC_y+U(\partial_yG)V\bigr)
                JS_p^{\mathsf T}\right]_{\alpha,\beta}.
\end{equation}
Here \(\partial_{t_1}\) is taken before the substitution. The outer
matrices are nonnegative, so it suffices to check the matrix in
parentheses. For \(y=z\) we may set \(w=0\), since \(\partial_w\)
treats every term involving \(w\).

We detail the comparison so that all bounds are uniform in \(p,r\).
The third term of~\eqref{eq:absorb} is nonnegative since differentiation
in \(w\) or \(z\) kills the sole negative monomial. For \(y=w\),
the first two terms are \(GV+UG\). In the table each row lists the
position, monomial and a lower bound for its coefficient in the
middle matrix of~\eqref{eq:absorb} divided by \(N\), retaining only the contributions
needed from~\eqref{eq:threeG}. These are all positions and monomials
reached from the negative entry.
\[
\begin{array}{c|c|l}
 (N,1)&x^3z&(2N-5)N/L_N-(N+2)/L_2\\
 (N,3)&x^3&N/R_1-N/L_2\\
 (N,N-1)&x^2z^2&(2N-5)(N+2)/L_N-2/L_2\\
 (N,2)&wx^2&(N-2)r(1+r/R_N)/L_1-r/L_2-r/R_N\\
 (1,2)&x^2z&2N/R_2-2/R_N\\
 (N-1,2)&x^3&(2N-3)N/L_1-N/R_N
\end{array}
\]
For instance in the fourth row use \(G_{N,1}\) with \(V_{1,2}\),
and also \(U_{N,N}(\partial_wG_{N,1})V_{1,2}\).
For \(y=z\), column \(N\) of \(C_M\) is the first basis vector, and
row two has \(x\) in column one and \(z\) in column \(N-1\).
Consequently the corresponding bounds are
\[
\begin{array}{c|c|l}
 (1,1)&x^3z&(2N-5)N/L_N-(N+2)/L_2+2N/R_2-2/R_N\\
 (1,3)&x^3&3N/R_2-N/L_2\\
 (1,N-1)&x^2z^2&(2N-5)(N+2)/L_N-2/L_2+2N/R_2-2/R_N\\
 (N-1,1)&x^4&(2N-5)N/L_N-N/R_N\\
 (N-1,N-1)&x^3z&(2N-5)(N+2)/L_N-N/R_N .
\end{array}
\]
Here the last two positive terms use \((C_M)_{N-1,N-2}=x\)
and \(G_{N-2,N}\). For all the comparisons use
\[
 R_1=L_2,\qquad R_2=L_1,\qquad
 \frac{L_N}{L_2}<2,\qquad
 \frac{L_N}{R_N}\le\frac{2N+2}{5}\le2N-5,\qquad
 \frac{R_2}{R_N}\le\frac{N+3}{5}\le N .
\]
For the fourth row of the first table use \(R_N+r\ge L_1\) and
\(N\ge4\). Thus every displayed lower bound is nonnegative.

\paragraph{Only label one outside the pair.}
It remains to set \(w=z=0\). In~\eqref{eq:threeK} every step now
increases the index by one modulo \(N\). The same holds for \(C_1\).
Hence a negative term in~\eqref{eq:middle} would have to go from
\(\alpha\) to \(N\) in \(p\) steps, then from \(N\) to \(2\), then
from \(2\) to \(r-\beta\) in \(p+1\) steps. This requires
\(\alpha+p\equiv0\) and \(p+3\equiv1-\beta\pmod N\), contradicting
\(\alpha=\beta+3\). All monomials have now been treated.
\end{proof}

\subsection*{Three further interior labels}

\begin{theorem}\label{thm:further}
In genus zero suppose at most three of the labels in \(P\) lie
outside \(\{0,r-2\}\). There is no condition on \(a,b\) or on any
descendant degree. Then~\eqref{eq:strong-transfer} holds.
\end{theorem}

\begin{proof}
For \(r=2\) the assertion follows from Theorem~\ref{thm:extremes}.
Assume \(r\ge3\) and put \(M=r-2,\ \bar u=M-u\). We call the labels
strictly between \(0\) and \(M\) interior. As in Theorem~\ref{thm:extremes}, recursion
at any other positive exponent separates its marking from the pair.
If the new node is interior, at least one of the old interior
markings was on the component away from the pair, since a single
interior label gives zero. The number of other interior markings
therefore does not increase. With only primary insertions outside
the pair, the string equation handles primary units by the same
induction as in Theorem~\ref{thm:extremes}. It suffices to consider
three further primaries \(c_1,c_2,c_3\) and any number of copies of
\(\tau_{0,M}\). Indeed \(p+q\ge2\) requires at least five markings,
so that we may include maximal labels among the three.

\paragraph{A primary specialization.}
In the series of~\eqref{eq:Srec} set \(t_M=r\) and the other primary
variables to zero after differentiation. Each extra maximal marking
has weight \(r-M=2\) in the dimension constraint. For fixed insertions
there is at most one possible number \(t\) of such markings, the same
in the two terms being compared. The specialization is therefore finite
and multiplies both numbers by the same positive factor \(r^t/t!\)
when \(t\) exists.

Use the elementary \(SL_2\) fusion rule at level \(M\), written
\[
 u*v=\{|u-v|,|u-v|+2,\ldots,\min(u+v,2M-u-v)\}.
\]
Products of several labels count paths, with multiplicity. One way to
see associativity here is to use the ordinary Clebsch--Gordan rule
modulo the character of \(\operatorname{Sym}^{M+1}\mathbb C^2\).
The recurrence for multiplication by the standard character reflects
index \(M+1+j\) to \(M+1-j\) with a minus sign, giving the displayed
truncation. The first \(M+1\) characters form a basis by their degrees.
Multiplying by \(M\) complements a label. Denote the multiplicity of
zero in a product by \(\nu(\cdot)\).

Consider \(s\ge3\) fixed primaries with complementary weights
\(d_1,\ldots,d_s\). If their product contains zero, put
\(l=M-\tfrac12\sum_i d_i\). Their specialized value is
\begin{equation}\label{eq:fusion-primary}
 \frac{\nu(d_1,\ldots,d_s)}{r^{s-3}}
 \begin{cases}
  l!/(l-s+3)!,& l\ge s-3,\\
  0,& l<s-3 .
 \end{cases}
\end{equation}
If the product does not contain zero, the value is zero.
Indeed the required number of extra maximal labels is \(l-s+3\).
When this is nonnegative the total weight is at most \(2M\), so
ordinary and truncated invariant multiplicities agree. In a trivalent
tree computing an ordinary invariant, each weight at a vertex is
bounded by the sum of the exterior weights in its direction, hence
the three weights sum to at most \(2M\). Now apply the factorial
in~\cite[Theorem~2]{PPZ} and include the series coefficient.

For a label \(u\), let \(u^{[j]}\) be \(u\) for even \(j\) and
\(\bar u\) for odd \(j\), and set
\[
 g_j(u)=r\lfloor j/2\rfloor+(u+1)\mathbf1_{j\ {\rm odd}},\qquad
 f_p(u)=\prod_{j=1}^p g_j(u).
\]
In particular \(g_0=0,\ g_{j+2}=g_j+r\), and
\(g_{j+1}(u)>g_j(v)\) for every \(u,v\). We index matrix rows and
columns by their labels in this proof, subtracting one from the
indices in~\eqref{eq:Srec}. Row \(u\) of the specialized \(S_p\) has
just one nonzero entry, \(r^p/f_p(u)\) in column \(u^{[p]}\).
In fact the specialized \(K\) sends \(u\) to \(\bar u\) with entry
\(2r\), by the primary formula with two fixed markings, and the
denominator in~\eqref{eq:Srec} is \(2g_p(u)\).

\paragraph{The five specified markings.}
Let
\[
 A=a^{[p]},\quad B=b^{[q]},\quad d_i=\bar c_i,\quad T=d_1+d_2+d_3,
 \qquad \nu=\nu(A,B,d_1,d_2,d_3).
\]
Complementing both \(A,B\) preserves \(\nu\). We may take \(\nu>0\),
since otherwise every term in the expansion below vanishes.
Put \(h_0=(A+B-T)/2,\ h=(h_0)_+\), where \(z_+=\max(z,0)\).
For each \(i\), average over the \(\nu\) fusion paths grouping
\(A,d_i\) first. If their output is \(u\), put
\[
 u_i=\operatorname{avg}\left[\left(\frac{u+B-T+d_i}{2}\right)_+\right].
\]
Thus an output \(u\in A*d_i\) has weight
\(\nu(u,B,d_j,d_k)/\nu\), with \(\{i,j,k\}=\{1,2,3\}\).
Let \(v_i\) be the same average with \(A,B\) exchanged, writing
\(v\in B*d_i\) for the output. A bar on an average or a function
of \(A,B\) means that both labels are complemented. In particular,
\(\bar u_i\) averages \(((2M-u-B-T+d_i)/2)_+\) over the same
outputs as \(u_i\), since the first output is then complemented.
Choose \(s\in\{1,2,3\}\) and put
\[
 H=\sum_{i\ne s}u_i+\bar v_s,\qquad
 L=\sum_{i\ne s}v_i+\bar u_s .
\]

Write \(P_0=g_p(a),\ Q_0=g_q(b)\). We claim that the specialized
five-marking series is
\begin{equation}\label{eq:five-values}
 \frac{r^{p+q-2}\nu}{f_p(a) f_q(b)}\,Z(p,q),\qquad
 \begin{aligned}
 Z(p,q)={}&P_0 g_{p-1}(a)+Q_0 g_{q-1}(b)+2P_0 Q_0\\
          &+P_0 H+Q_0 L+h(h-1).
 \end{aligned}
\end{equation}
A term involving a negative subscript is omitted.
To check this, fix \(c_s\) in~\eqref{eq:Frec} and differentiate
in the two remaining labels. Each derivative of an outer factor
uses \(\partial_{t_c} S_p=S_{p-1}C_c\). When both derivatives lower
outer indices, their three possible distributions give the first
line of \(Z\). All new three-point factors are fusion coefficients
by~\eqref{eq:fusion-primary}, so the sum over intermediate outputs
is \(\nu\). Indeed the complementary labels on the two sides of
a node differ by multiplication by \(M\), as do the two possible
parities of an outer label. These factors cancel in pairs.

If just the left outer index is lowered, the divisor \(g_p(a)\)
removed from \(f_p(a)\) gives \(P_0\) in the numerator.
When the other derivative acts on the middle three-point factor,
its four complementary weights are \(\bar u,\bar B,d_j,d_s\)
with \(u\in A*d_i\). Formula~\eqref{eq:fusion-primary} gives \(u_i\)
after averaging and extracting \(1/r\). When the other derivative
acts on the new \(C\)-factor, the four weights are \(A,v,d_i,d_j\)
with \(v\in B*d_s\), giving \(\bar v_s\). The right side gives
\(Q_0 L\) in the same way. Finally, both derivatives in the middle
give \(h(h-1)\) by~\eqref{eq:fusion-primary}. This proves the claim.

Both \(H,L\) are independent of the choice of \(s\). Indeed, apply
\eqref{eq:five-values} with the prescribed \(A,B,d_i\), taking one
exponent zero and the other positive and even. Symmetry in the
three further markings gives the assertion separately for \(H,L\).
Consequently \(c=u_i-\bar v_i\) and \(e=v_i-\bar u_i\) are independent
of \(i\), and
\begin{equation}\label{eq:flipHL}
 \bar H=L-e,\qquad \bar L=H-c.
\end{equation}

\paragraph{Bounds for the averages.}
Write \(m_0=\min(A,B)\). We will use
\begin{equation}\label{eq:HL-bounds}
 \begin{gathered}
 h,c,e\le m_0,\qquad e\le h+M-B,\qquad H-c\ge h,\\
 H-c\ge B-2(A-h)\quad\text{if }h>0,\qquad
 L-H\le2\min(A,M-B).
 \end{gathered}
\end{equation}
The path from \(A\) to \(B\) gives \(|A-B|\le T\), so \(h\le m_0\).
For any outputs \(u,v\) in the two averages,
\[
 A-d_i\le u\le\min(A+d_i,2M-A-d_i),\quad
 B-d_i\le v\le\min(B+d_i,2M-B-d_i).
\]
Also \(|u-B|,|v-A|\le T-d_i\). This gives
\(h\le u_i\le B,\ h\le v_i\le A\), and
\(v_i\le h+M-B\). Since \(A+u\le2M-d_i\) and \(v\le B+d_i\),
the expression averaged in \(v_i\) exceeds that in \(\bar u_i\)
by at most \(B\), even after taking positive parts.
Thus \(e\le m_0\), and similarly \(c\le m_0\). We have
\(H-c=u_s+\sum_{i\ne s}\bar v_i\ge h\).
For \(h>0\), use \(u\ge B-T+d_s\) at \(s\) and
\(v\le2M-B-d_i\) elsewhere to obtain
\[
 u_s\ge h+d_s-(A-h),\qquad \bar v_i\ge d_i-(A-h).
\]
Their sum gives \(h+T-3(A-h)=B-2(A-h)\).

For the last bound in~\eqref{eq:HL-bounds}, group the other two
weights \(d_j,d_k\) first, with output \(w\). The possible \(u\)
are the interval of step two \((A*d_i)\cap(B*w)\), and the possible
\(v\) are \((B*d_i)\cap(A*w)\). These intervals have equal size by
associativity. Their lower endpoints differ by at most \(|A-B|\),
since the first is \(\max(|A-d_i|,|B-w|)\) and the second interchanges
\(A,B\). Matching them in order gives \(|u-v|\le |A-B|\).
It follows that
\[
 v_i-u_i,\ \bar u_i-\bar v_i\ \le \min(d_i,(A-B)_+).
\]
Indeed the difference before taking positive parts is
\((A-B+v-u)/2\) in each case, and \(v-u\le B-A+2d_i\).

Take \(A>B\) and put \(k=\max_i d_i\). Choose \(s\) with \(d_s=k\).
If \(k<B\), the two differences \(v_i-u_i\) for \(i\ne s\)
sum to at most \(2\min(B,A-B)\le A\).
If \(k\ge B\), each \(v_i\le(h_0+d_i)_+\).
If both arguments are positive their sum is at most \(A+B-k\le A\),
and otherwise use \(v_i\le A\) for the only possible nonzero term.
Adding \(\bar u_s-\bar v_s\) gives \(L-H\le2A\).
Next choose \(s\) with \(d_s\) smallest. Put \(U=M-A,\ V=M-B\).
As \(u\ge A-d_s\), we have
\(\bar u_s\le ((U+V-k)/2)_+\). Thus
\[
 L-H\le 2\min(k,V-U)+((U+V-k)/2)_+\le2V,
\]
as is seen by splitting at \(k=V-U\). This proves~\eqref{eq:HL-bounds}.

\paragraph{Comparing the two ends.}
It remains to prove \(A_{q-1}\ge A_p\) for \(q\ge p+2\).
The adjacent comparison \(A_{p+1}\ge A_p\) already
follows from Theorem~\ref{thm:zero-transfer} if \(q\ge p+3\), and
is the very comparison to be proved if \(q=p+2\). Hence
log-concavity suffices to fill the interval once the comparison
with \(A_{q-1}\) is proved.
Set
\[
 X=g_{q-1}(a),\quad Y=g_{p+1}(b),\quad
 D=Y-P_0>0,\qquad
 F=\prod_{j=p+1}^{q-1}\frac{g_{j+1}(b)}{g_j(a)}.
\]
Every factor of \(F\) exceeds one. We need
\(F Z(q-1,p+1)\ge Z(p,q)\).

First suppose \(q-p\) odd. The labels \(A,B\) in the formula for
\(Z\) are unchanged. Use the last two factors of \(F\) to obtain
\(F X g_{q-2}(a)\ge Q_0 g_{q-1}(b)\), and use
\(Yg_p(b)\ge P_0 g_{p-1}(a)\). Since \(FX\ge Q_0\), the remaining
difference is at least
\[
 2Q_0 D+(Q_0-P_0)H-(Q_0-Y)L
 \ge 2Q_0D-(Q_0-Y)(L-H).
\]
Here \(D=M-B+1\) if \(p\) is even and \(D=A+1\) otherwise.
This proves the comparison by~\eqref{eq:HL-bounds}.

Suppose now \(q=p+2+2l\), \(l\ge0\). The two labels are complemented.
Put \(X_0=g_{p+1}(a),\ Q_*=g_{p+2}(b)\), so \(X=X_0+lr,\ Q_0=Q_*+lr\).
Write \(C=Q_*-X_0>0\) and
\(\delta=Q_*Y-X_0P_0=Q_* D+C P_0\).
It suffices to use the first factor \(Q_*/X_0\) of \(F\).
Substitution in~\eqref{eq:five-values} and~\eqref{eq:flipHL} gives
\[
 \begin{aligned}
 Q_* Z(q-1,p+1)-X_0 Z(p,q)
 &=E+lr\bigl(C(L+P_0+Y)+\delta-Q_*e\bigr)+(lr)^2 C,\\
 E&=\delta(Q_*+X_0-r+H-c)-X_0(Q_*e+P_0 c)\\
 &\hspace{10mm}{}+Q_*\bar h(\bar h-1)-X_0 h(h-1).
 \end{aligned}
\]
Indeed \(g_{q-2}(a)=P_0+lr,\ g_{q-1}(b)=Y+lr\) and
\(g_{p-1}(a)=X_0-r\) when \(p>0\).
Put \(x=A+1,\ y=B+1\). According to the parity of \(p\),
\((D,C)=(y,r-x)\) or \((x,r-y)\).
In particular \(D>m_0\ge e\) and the linear coefficient is positive.
Also \(\delta(H-c)\ge X_0 h(h-1)\) by~\eqref{eq:HL-bounds}.

For even \(p\), \(Q_*=P_0+r\), and
\[
 \delta(Q_*+X_0-r)\ge Q_*y(P_0+X_0)\ge X_0(Q_*+P_0)m_0.
\]
Thus \(E\ge0\). For odd \(p\), \(X_0\ge r,\ P_0=X_0-x\),
\(Q_*=X_0+C\) and \(\delta=X_0(x+C)\).
If \(x\ge y\), then \(x+C\ge r\) and
\[
 (x+C)(Q_*+X_0-r)\ge (Q_*+P_0)m_0 .
\]
Indeed the difference is increasing in \(X_0\), and at \(X_0=r\)
use \((r-y)Q_*\ge(r-x)y\).

Finally let \(p\) be odd and \(x<y\). Dropping the nonnegative
\(\bar h\)-term gives
\[
 \frac{E}{X_0}\ge
 (x+C)(Q_*+X_0-r)-Q_* e-P_0 c+(x+C)(H-c)-h(h-1).
\]
Again the right side is increasing in \(X_0\), so put \(X_0=r\).
For \(h=0\), use \(e\le C-1,\ c\le x-1\) and \(H-c\ge0\).
The resulting lower bound is \(Cx+C+2r+x(x-1)>0\).
For \(h>0\), put \(d=A-h\). Using
\(e\le h+C-1,\ c\le x-1,\ H-c\ge B-2d\)
gives the lower bound
\[
 C(r-C-x)+C+d(r-C-d-3)+3r+x-2>0
\]
Indeed \(0\le d\le x-1\) and \(x<r-C=y\), so
\(d(r-C-d-3)\ge-d\) and \(C(r-C-x)>0\).
This finishes the comparison for all parities.
\end{proof}

\section{A boundary argument for mixed Lorentzianity}\label{sec:units}

A unit marking has label zero, regardless of its descendant degree.
Call a label \emph{interior} if \(0<a_i<r-2\). Given a stable original
list of \(n_0\) labels, put \(d_0=3g-3+n_0-c\). Appending \(t\) unit
markings raises the remaining degree to \(d_0+t\).

\pagebreak[3]
\begin{theorem}\label{thm:append}
In each of the following cases the mixed polynomial~\eqref{P} is
Lorentzian or identically zero for every \(s,\ell\ge0\), with no
bound on \(n\). In particular, Conjecture~\ref{conj:lor} holds in
all three cases.
\begin{enumerate}
\item In genus zero, \(d_0\le1\), and in genus one, \(d_0\le2\),
after appending any number of unit markings.
\item In genus zero, at most three labels are interior, for any \(r\).
\item In genera zero and one, \(2\le r\le5\), for every list of labels.
\end{enumerate}
\end{theorem}

In particular, all the polynomials in Corollary~\ref{cor:all-degrees}
are Lorentzian. The proof of part~(1) occupies this section. We give the
additional arguments for parts~(2) and~(3) in Section~\ref{sec:orders}.
The proof of part~(3) includes two finite checks by integer arithmetic.

\paragraph{Three types of intersection problems.}
We use the following classes \(Z\) and divisor generators \(E_i\).
In each case \(D\) denotes the dimension left after inserting \(Z\).
\begin{enumerate}
\item On \(\overline{\mathcal M}_{0,n}\) take \(Z=W\) and all boundary
divisors, counting each split once.
\item On \(\overline{\mathcal M}_{0,n+2}\) distinguish the last two
markings \(+,-\) and put
\begin{equation}\label{eq:paired}
 Z=R(\mathbf a)=\sum_{b=0}^{r-2}
 W^r_{0,n+2}(\mathbf a,b,r-2-b).
\end{equation}
Use only splits keeping \(+,-\) together. We call this the paired case
and denote the side away from the pair by \(S\).
\item On \(\overline{\mathcal M}_{1,n}\) take \(Z=W\) and use
\(\lambda_1\) and all rational tails \(\delta_{0:S}\).
\end{enumerate}
We also allow products, with the sum of the remaining dimensions and
the union of the sets of generators pulled back from the factors.
A class of inadmissible degree is taken to be zero. In the paired case
the remaining dimension is one less than for the genus-one problem
with the same \(n\) ordinary markings.

On each space let \(\mathcal C\) be the cone generated by the
\(\psi\)-classes at ordinary markings, \(\kappa_1\), and, in genus one,
\(\lambda_1\), together with their pullbacks by stable forgetful maps.
In the paired case both distinguished points must be retained.
For products use sums of pullbacks. Write \(A\) for \(\kappa_1\), summed
over the factors. Every class in \(\mathcal C\) has a nonnegative
expansion in the generators \(E_i\), and \(A\) has an expansion with
all coefficients positive. Indeed, for cotangent classes use genus-zero
recursion, separating the marking from \(+,-\) in the paired case,
or~\eqref{TRR}. For the logarithmic class we have
\begin{equation}\label{eq:three-kappa}
 \kappa_1=
 \begin{cases}
 \displaystyle\sum_{S\mid S^c}
 \frac{(|S|-1)(|S^c|-1)}{n-1}\,\delta_S
       &\text{in genus zero},\\[4pt]
 \displaystyle\sum_{S}(|S|-1)\delta_S&\text{in the paired case},\\[3pt]
 \displaystyle n\lambda_1+\sum_S(|S|-1)\delta_{0:S}&\text{in genus one}.
 \end{cases}
\end{equation}
For the middle formula, apply recursion to one power in
\(\pi_*(\psi_*^2)\) using the two distinguished points, then push
forward by the dilaton equation on the tail. Averaging over the two
reference points gives the first formula. Using~\eqref{TRR} at \(*\)
gives the last. Pulling back a separating divisor under a forgetful
map distributes the forgotten markings over the two sides.

\paragraph{Restriction.}
Intersecting with \(E_i\) gives a problem of dimension \(D-1\) on its
normalization. A separating divisor gives a product. The label on either
branch is unique if it exists, since integrality fixes its residue
modulo \(r\) and the labels range from \(0\) to \(r-2\).
In the paired case the distinguished points stay on the same factor
and the sum in~\eqref{eq:paired} stays on that factor.
The generator \(\lambda_1\) gives \(R(\mathbf a)/24\) by~\eqref{TRR}.

The restriction of a different generator is zero or a nonnegative sum
of generators. For a separating divisor its own restriction is the
negative sum of the two node cotangent classes. On the nonseparating
normalization \(\lambda_1\) restricts to zero and each rational tail
restricts to the split with both branches off the tail. Thus the
entire divisor span restricts into the corresponding spans. The cone
\(\mathcal C\) restricts into the new cone and \(A\) restricts to its
counterpart. For \(\kappa_1\) this follows by normalizing the logarithmic
dualizing sheaf, counting both branches as markings. For a forgetful
pullback one first stabilizes each side. If a side contracts, the remaining
map on the other side forgets the node or relabels it as the sole
surviving marking on the contracted side.

Write \(\deg_Z(L_1\cdots L_D)=\int ZL_1\cdots L_D\).
By induction on \(D\) all products of \(D\) classes in \(\mathcal C\)
have nonnegative degree. Expand the first class and restrict the others.
In dimension zero this uses the primary formula of~\cite[Theorem~2]{PPZ}
and genus-one primary vanishing. Moreover, if \(\deg_Z(A^D)=0\),
all products of \(D\) classes in the divisor span have degree zero.
Indeed, every restriction has zero degree against \(A^{D-1}\) by the
positive expansion of \(A\), so induction applies even to self-intersections.
Call a problem \emph{active} if \(\deg_Z(A^D)>0\). A product is active
exactly when all factors are active.

\paragraph{The signature criterion.}
For \(D\ge2\) our stronger assertion is that
\begin{equation}\label{eq:boundary-index}
 H_{ij}=\deg_Z(E_i E_j L_1\cdots L_{D-2}),\qquad L_j\in\mathcal C,
\end{equation}
has at most one positive eigenvalue. We use a finite-dimensional
form of the argument of Shenfeld and van Handel~\cite{SvH}.
No linear independence of the \(E_i\) is needed.

\begin{lemma}\label{lem:propagate}
Let \(D\ge3\). Suppose~\eqref{eq:boundary-index} has the asserted
signature on each restriction of dimension \(D-1\). Form the graph whose
vertices have \(\deg_Z(E_i A^{D-1})>0\), joining \(i\ne j\) when
\(\deg_Z(E_iE_j A^{D-2})>0\). If this graph is connected or empty,
the signature assertion holds in dimension \(D\).
\end{lemma}

\begin{proof}
Omitted generators have zero rows by the vanishing statement above.
We may assume that the graph is nonempty. Add \(\epsilon A\) to each
\(L_j\), with \(\epsilon>0\). Off the diagonal the entries of \(H\) are
nonnegative by restriction and positive on the edges. Expand the last
perturbed class as \(L=\sum_i l_iE_i\), with all \(l_i>0\).
For an active \(i\) write \(Q_i\) for the form on the restriction to
\(E_i\) with the first \(D-3\) perturbed classes fixed, including any
positive gluing factor. In coefficient coordinates,
\[
 Q_i(l,l)=(Hl)_i>0,\qquad Q_i(x,l)=(Hx)_i,\qquad
 x^{\mathsf T}Hx=\sum_i l_i Q_i(x,x).
\]
The strict inequality follows by retaining the term with all directions
equal to \(\epsilon A\). Inactive indices do not affect these identities.
The signature on the restriction gives
\(Q_i(x,x)\le (Hx)_i^2/(Hl)_i\) by subtracting the projection onto \(l\).
Thus on the active coordinates, with \(B_{ii}=(Hl)_i/l_i\) and \(B\)
diagonal, we get
\[
 H\preceq HB^{-1}H,\qquad
 M=B^{-1/2}HB^{-1/2}\preceq M^2 .
\]
No eigenvalue of \(M\) lies in \((0,1)\). The positive vector
\(B^{1/2}l\) has eigenvalue one. Adding a sufficiently large scalar
matrix and using Perron--Frobenius and connectedness shows that one is
simple and largest for \(M\). Congruence and then
\(\epsilon\downarrow0\) give the result.
\end{proof}

For a product with two or more active positive-dimensional factors the
graph is connected, since every pair of vertices from distinct factors
is joined. In dimension two the only such product has two one-dimensional
factors, with zero diagonal blocks and off-diagonal block an outer product.
This gives the required signature. Zero-dimensional factors simply
multiply the forms by nonnegative scalars.

\paragraph{Passage to the mixed polynomial.}
Suppose the signature assertion holds for the ordinary problem in genus
zero or one and remains true after adding any number of unit markings.
On the space with \(s\) further units, let \(f\) forget them all. Write
\(P_u\) for the pullback of the cotangent class at the \(u\)-th new point
under the map retaining that point and forgetting the other new points.
Then
\begin{equation}\label{eq:all-units}
 F=\frac1{d!}\int f^*W\left(\prod_{u=1}^s P_u\right)
 \left(\sum_i x_i f^*\psi_i+\sum_u y_u P_u+
                    \sum_v z_v f^*\lambda_1\right)^d ,
\end{equation}
where the Hodge sum is omitted in genus zero.
Indeed, the map to the \(s\)-fold fiber product of the universal curve
over the original space is proper and birational. Over a smooth curve
with distinct extra points it is an isomorphism, and the target is
integral by flatness and geometric integrality of the generic fiber.
Thus the independent pushforwards give \(\kappa_{k_u}\) as in
Section~\ref{sec:divisors}. In genus one \(\lambda_1^2=0\) and the higher
Hodge classes vanish, which gives exactly the indicated Hodge terms.

All fixed and variable divisor classes on the right belong to
\(\mathcal C\). If the problem upstairs is inactive the polynomial is
zero. Otherwise add \(\epsilon A\) to every divisor direction, including
each fixed factor and any zero direction. All coefficients become
positive, and every quadratic derivative has a Hessian obtained by
restricting~\eqref{eq:boundary-index} to the variable directions.
The full support is \(M\)-convex. Taking the limit proves Lorentzianity
by~\cite{BH}, also in degrees zero and one.

\paragraph{Quadratics with a unit.}
In genus zero, including the paired case, let \(Z_0\) have remaining
dimension one before a unit \(*\) is added. We may work on the full
ordinary boundary span even for a sum as in~\eqref{eq:paired}.
Put \(V_i=\int Z_0\psi_i\) and
\(w_S=\int Z_0\delta_S\ge0\) for the original splits. Thus
\[
 V_i+V_j=\sum_{S\text{ separating }i,j}w_S .
\]
Upstairs use the sections \(D_i=\delta_{\{i,*\}}\) and the two divisors
\(E_S^+,E_S^-\) over each original split, orienting \(+\) toward the
chosen side \(S\). For the pairing with the pulled-back class,
\[
 D_i^2=-V_i,\quad D_iD_j=0\ (i\ne j),\quad
 D_iE_S^+=\mathbf1_{i\in S}w_S,\quad
 (E_S^\pm)^2=-w_S,\quad E_S^+E_S^-=w_S.
\]
Indeed, the sections have normal class \(-\psi_i\). The two components
over a boundary meet at its node, with multiplicity one, and their sum
is the pullback of the boundary. Products over distinct original splits
give zero, since they project into codimension two on the base.

Write \(x_i\) for the section coefficients and \(z_S\) for the coefficient
of \(E_S^+\) minus that of \(E_S^-\). On \(\sum_i x_i=0\), put
\(x_S=\sum_{i\in S}x_i\). Then
\[
 \sum_i V_i x_i^2=-\sum_{i<j}(V_i+V_j)x_i x_j=\sum_S w_S x_S^2.
\]
The whole form on this hyperplane is
\(-\sum_S w_S(x_S-z_S)^2\le0\). This proves the signature assertion.
In genus one with \(D=2\), the same assertion holds on the full span
of the stated generators. Indeed,
\[
 \int W\delta_{0:S}^2=-w_{S^c},\qquad
 \int W\delta_{0:S}\delta_{0:T}=0\quad(S\ne T)
\]
with the notation of Proposition~\ref{quad}. For the first equality
the normal class contributes only on the elliptic side, where the
single node cotangent class can be replaced by \(\lambda_1\).
For the second, any nonempty intersection has a primary elliptic factor.
Thus the form is nonpositive on the span of the rational tails alone.

\paragraph{Connectivity in the presence of units.}
In ordinary genus zero and in the paired case, appending one unit
preserves activity in both directions. In the paired case we keep
at least one ordinary marking, even if all ordinary labels are zero.
A section over an ordinary marking restricts to the original problem,
so activity downstairs implies activity upstairs by the positive
expansion of \(A\). Conversely, if the original problem is inactive,
each old split is inactive. Each new split other than a section lies
over an old split, with the added point on one of its two factors.
Induction on the original remaining dimension therefore gives inactivity
upstairs. For dimension zero the only possible active splits upstairs
are sections, and a class of negative remaining dimension is already
zero. Iteration gives the assertion for \(t>0\) added units.

Suppose the enlarged problem is active and \(D\ge3\). A cut whose tail
has at most one original marking, with the pair kept off that tail when
applicable, is active. Its tail is an ordinary space with class one and
its other side retains the original problem with fewer units, possibly
relabeling one point. Two nested cuts of this kind are joined, by the
same description with two nodes. For \(t\ge2\), every such tail contains
a pair of new markings or a pair consisting of one new and one old
ordinary marking. All these pairs are connected via triples consisting
of three new or two new and one old marking. Indeed, pairs of new
markings sharing a point belong to a common triple, and every mixed pair
can be joined this way to a pair of new markings. All the indicated
triples are stable since the ambient genus-zero space has at least six
markings.

Each remaining active split lies over an original split. It is joined
to a pair of the preceding kind on one of its sides. In ordinary genus
zero either side carrying a new point has an old one. In the paired
case the side away from the two branches has at least two old markings,
and if all new points are on the branch side we can take two of them.
Collapsing the chosen pair preserves activity by the unit axiom.

If \(t=1\) in ordinary genus zero, the sections are connected through
lifts of old splits. For any two old labels \(i,j\), some active old
split keeps them together. Indeed, if an active split separates them,
choose \(k,l\) on their respective sides distinct from them. Intersect
the four-point relation for \(ik\mid jl\) and \(ij\mid kl\) with
\(Z_0 A^{D-2}\) on the original space. The first sum is positive and all
summands are nonnegative, proving the assertion. The lift placing the
new point with \(i,j\) joins both sections. Every other active lift is
also joined to a section on its side.

\begin{proof}[Proof of Theorem~\ref{thm:append}(1)]
For ordinary genus zero and the paired case take original remaining
dimension at most one. For genus one take original remaining dimension
at most two. It suffices to check closure under active restrictions,
since inactive factors give zero forms. First forget the appended
points. A tail with at most one original marking contributes an ordinary
genus-zero factor with class one, which can be viewed as three original
markings with units appended. If the split persists, its original
dimensions sum to the original remaining dimension minus one.
No original factor of negative remaining dimension can contribute,
even after adding units, by pullback. An active elliptic factor must
start in dimension at least one by primary vanishing. Thus all factors
satisfy the same bounds, with the appended
units distributed among them. Normalizing the nonseparating node
decreases the original dimension by one and gives the paired case.

It remains to check connectedness for genus one. For original
dimension one all separating degrees vanish, so activity is equivalent
to \(\int W\lambda_1>0\). For original dimension two,
\(\int W\lambda_1\psi_i>0\) by Proposition~\ref{prop:strict} and the
weight formula of Proposition~\ref{quad}. Thus the paired restriction
is active in every active original case. Appending units preserves its
activity. Conversely, if the original elliptic problem is inactive,
so are its paired restriction and all its separating restrictions.
After one unit is added the paired restriction remains inactive, sections
recover the original problem, and each other separating restriction is
obtained by adding a unit to a factor of an old one. As in genus zero,
induction therefore preserves inactivity. It follows that on each active
rational tail the elliptic factor has active paired restriction, so that
the tail is adjacent to \(\lambda_1\).

For \(D\ge3\) in the paired case there are at least two appended units.
The connectivity argument therefore applies in all three cases.
The dimension-two calculations start the induction in
Lemma~\ref{lem:propagate}. Formula~\eqref{eq:all-units} proves part~(1).
\end{proof}

\section{Small spin orders and lists with few interior labels}\label{sec:orders}

We first consider ordinary genus zero with \(r\ge3\). Write \(a^*=r-2-a\)
and \(M=r-2\) in this section. By the unit argument in
Section~\ref{sec:units} we may remove all zero labels while stability
is preserved. If the remaining list has at most three markings the
claim follows from the three-point rule and the unit axiom. An original
class of negative remaining dimension is zero and stays zero.
We may therefore analyze the quadratic forms and graphs for lists with
no units.

\paragraph{Trees and their ends.}
A genus-zero problem of remaining dimension \(D\) is active precisely
when it has a stable tree with \(D\) edges and positive primary value
at every vertex, with opposite node labels summing to \(M\).
This follows by expanding \(A\) and restricting at every step.
An active split is an edge of such a tree. Two distinct splits are
adjacent in the graph of Lemma~\ref{lem:propagate} precisely when they
occur together on such a tree. Activity is also equivalent to some
nonzero pure descendant integral. Indeed, \(\sum_i\psi_i\) has a
strictly positive boundary expansion by averaging the recursion
formulas. Its top power and that of \(A\) are positive simultaneously,
since each expansion dominates a positive multiple of the other.
In replacing one factor at a time, the difference has nonnegative
degree against the other factors by restriction to the boundary.
Moreover, by~\eqref{eq:rat-bound}, positivity of one pure descendant
integral implies positivity of every such integral of the same total
degree, by successive transfers.

A terminal vertex cuts off a subset \(S\), called an end. If its
opposite label is \(v\), then
\begin{equation}\label{eq:end}
 v=2r-\sum_{i\in S}(r-a_i),\qquad
 C(\mathbf a_S,M-v)>0 .
\end{equation}
In particular \(2\le |S|\le r\). A possible end occurs if the list
obtained by replacing \(S\) by \(v\) is active. Two disjoint ends occur
together if the list with both replacements is stable and active.

For \(D\ge3\) it suffices to connect the \emph{types} of ends, where a
type records just the multiset of labels. Indeed, all edges of a positive
tree lie in one connected component. Any transposition of equal labels
preserves this component if some edge keeps the two markings together.
Otherwise choose an edge separating them and merge its two incident
vertices. Among the flags at the merged vertex, take the two directions
toward the markings and one other flag from each side. The four-point
relation puts the two distinguished directions on the same side of a
new edge in some positive refinement. In fact the old positive term
occurs on one side of the relation and all terms are nonnegative.
The new tree shares the other edges with the old one. The transposition
now fixes the new edge and hence preserves the component. This proves
the reduction to types, since every tree has an end and permutations of
equal labels act transitively on ends of the same type.

\paragraph{At most three interior labels.}
It suffices to consider active restrictions. With exactly one interior
label, all pure descendant integrals vanish by the argument in
Theorem~\ref{thm:extremes}. By the activity criterion just proved,
such a factor is inactive. Section~\ref{sec:units} then gives vanishing
of all the divisor products used here, without any assertion about
vanishing of the class itself. Thus an interior node in an active
split requires an original interior marking on each side. Each factor
still has at most three interior labels, including its node.
Specify three labels
\(a_1,a_2,a_3\), including maximal labels if needed. Write \(N\)
for the number of remaining copies of \(M\). We are still assuming
there are no units. The list is active if and only if
\begin{equation}\label{eq:twointerior}
 \nu\bigl((a_1^{[D]})^*,a_2^*,a_3^*\bigr)=1
\end{equation}
in the fusion rule of Theorem~\ref{thm:further}. Indeed, on an
active list we can move all descendant degree to the first marking
by~\eqref{eq:rat-bound}. Conversely, evaluate that number using
\eqref{eq:Frec} at \(t_M=r\) with all other variables zero.
The row of \(S_D\) has one positive entry in column \(a_1^{[D]}\)
in label notation. The three-point factor is precisely
\eqref{eq:twointerior} by~\eqref{eq:fusion-primary}. The dimension
constraint fixes \(N\), and dividing out the positive series
coefficient gives the assertion.

For an active list, put \(l=M-\tfrac12\sum_i a_i^*\). The dimension
constraint gives
\[
 N=\begin{cases}
 Dr/2+l,&D\ \text{even},\\
 (D-1)r/2+1+(a_1+a_2+a_3)/2,&D\ \text{odd}.
 \end{cases}
\]
For even \(D\), \(l\) is a nonnegative integer by the fusion rule.
In particular, when \(D\ge2\), we can remove \(r\) maximal markings
and obtain an active list of dimension \(D-2\). This is equivalent
to cutting off an end of \(r\) maximal markings and then forgetting
the resulting unit.

For \(D\ge3\) this end type connects all the others. To see this,
take any different active end and perform its replacement. For an
interior replacement the remaining list has dimension \(D-1\ge2\),
so the preceding argument applies. If the replacement is \(M\),
the end has at least two interior markings, so the remaining list
must consist entirely of maximal markings. It has at least \(2r+1\)
markings by~\eqref{eq:twointerior}, and the next cut can avoid the
replacement. For a unit replacement the end likewise has at least
two interior markings. After removing the unit, only maximal markings
remain and the dimension \(D-2\) must be even, hence at least two.
Here stability after removal follows already from \(D-1\ge2\)
before removal. Thus in all cases the two types occur disjointly
on a positive tree.

\paragraph{The quadratic with three specified labels.}
Take \(D=2\) and put
\[
 k_i=a_i-l,\quad U_i=a_i+1,\quad V_i=r-U_i,\quad N=r+l.
\]
By~\eqref{eq:twointerior}, \(k_i\ge0,\ \sum_i k_i=M-l\)
and \(a_i^*=k_j+k_k\) for \(\{i,j,k\}=\{1,2,3\}\).
Each active split is oriented by its primary end, since the two
remaining dimensions sum to one. The types below distinguish the
three chosen markings even if some of their labels agree.
The subset indices refer to the \(N\) other markings.
\[
\begin{array}{c|c|c|c|c}
\text{vector}&\text{chosen markings on end}&
 \text{other markings on end}&\text{opposite label}&\text{index size}\\ \hline
 u&\varnothing&r&0&l\ \text{(complement)}\\
 y_i&i&U_i&a_i^*&U_i\\
 z_i&j,k&l&a_i^*&l\\
 w&1,2,3&l-1&0&l-1
\end{array}
\]
Omit \(w\) when \(l=0\).
For \(u,y_i\) the primary rule determines the opposite label.
For \(z_i\) the remaining linear list has two specified labels
and maximal labels, so its opposite label is \(a_i^*\) by the
selection rule in Theorem~\ref{thm:extremes}. For \(w\) the
linear list forces a unit. Formula~\eqref{eq:end} gives the sizes.
Conversely each indicated end has positive primary value and
active complement, by the same rules and~\eqref{eq:twointerior}.

Multiply the intersection matrix by
\(r^{N-2}/((r-2)!\,l!)\). Put \(h_i=(r-1)/V_i\).
The diagonal entries, in the order \(u,y_i,z_i,w\), are
\begin{equation}\label{eq:triple-diag}
 -(l+1),\qquad
 -\frac{(U_i-1)!(N-U_i)!}{V_i(r-2)!\,l!},\qquad
 -h_i,\qquad -(r-1).
\end{equation}
Two distinct active splits contribute together precisely when they
are the two ends of a positive three-vertex tree. These ends are
disjoint. In the table of types, \(u\) cannot be disjoint from another
\(u\) or from a \(y_i\), since \(l<r\) and \(l<U_i\). The chosen
markings exclude all other pairs except the ones below. The nonzero
off-diagonal entries for disjoint ends are
\begin{equation}\label{eq:triple-off}
 \begin{array}{c|c}
  u,w\text{ or }u,z_i&1\\
  y_i,z_i&1/\binom{r-2}{U_i-1}\\
  y_i,y_j\ (i\ne j)&(U_i-1)!(U_j-1)!\,k_k!/((r-2)!\,l!)
 \end{array}
\end{equation}
Indeed each primary number with \(m\) markings used here equals
\((m-3)!/r^{m-3}\), by the multiplicity-one rule with at most
three specified labels. In the first row the middle vertex has
three markings with label sum \(M\). In the second row it has
\(V_i+2\) markings with equal node labels \(a_i^*\). In the last
row the \(k_k+3\) middle markings include \(a_i^*,a_j^*,a_k\),
whose complementary weights are \(a_i,a_j,a_k^*\). These satisfy
the fusion rule by complementing two weights in~\eqref{eq:twointerior}.
Multiplying the three primary values gives~\eqref{eq:triple-off}.
For the diagonal use the negative of the end factor times the
cotangent integral at the opposite node. The unit nodes give the
dilaton factors \(l+1,r-1\). For \(y_i,z_i\) the opposite integral
with \(m\) remaining maximal markings, respectively \(N-U_i,r\),
is \(m!\,r^{1-m}/V_i\). This follows from the specialized row
of \(S_1\) for \(y_i\), and of \(S_2\) for \(z_i\), after dividing
by \(r^m/m!\). The formulas also apply when \(a_i=M\).

\paragraph{Subset operators.}
Use the uniform probability inner product on each set of subsets.
For \(j\)-subsets let \(f\) have sum zero over all extensions of
each \((j-1)\)-subset. For \(j=0\) take all constants.
Lift \(f\) to \(s\)-subsets by
\(f_s(S)=\sum_{J\subseteq S,\,|J|=j}f(J)\).
The resulting spaces for \(0\le j\le\min(s,N-s)\) are mutually
orthogonal and exhaust all functions of \(S\).
For detail, write \(B_s\) for the unnormalized matrix of inclusion
from \((s-1)\)-subsets to \(s\)-subsets. Counting the extensions gives
\[
 B_s f_{s-1}=(s-j) f_s,\qquad
 B_s^{\mathsf T} f_s=(N-s+1-j) f_{s-1}.
\]
For the second identity the sum over added elements outside an
\((s-1)\)-subset equals minus the sum over added elements inside
it for every \((j-1)\)-subset. This gives the correction \(-j\).
The identities prove orthogonality and completeness inductively
up to \(s=N/2\), splitting off \(\ker B_s^{\mathsf T}\) at each step.
Above the middle use complementation, which sends \(f_s\) to
\((-1)^j f_{N-s}\) by inclusion-exclusion, since all sums over
extensions of a smaller subset vanish.

We use two consequences, with \((s)_j=s(s-1)\cdots(s-j+1)\).
On the \(j\)-th space, \(B_l B_l^{\mathsf T}\) acts by
\((l-j)(r+1-j)\). Also, averaging a function of a \(b\)-subset
over all such subsets disjoint from a given \(a\)-subset acts
on the corresponding normalized lifts by
\begin{equation}\label{eq:subset}
 (-1)^j t_a t_b,\qquad t_s=\sqrt{\frac{(s)_j}{(N-s)_j}}
 \qquad (a+b\le N).
\end{equation}
Indeed before normalization the multiplier from \(f_b\) to \(f_a\)
is \((-1)^j(b)_j/(N-a)_j\), by complementation and the probability
of including a specified \(j\)-subset. The two averaging operators
are adjoints, so taking the signed square root of their product
gives~\eqref{eq:subset}. Absent levels contribute no row or column.

\paragraph{One positive direction.}
Complete the square first in \(w\), adding \(B_l B_l^{\mathsf T}/(r-1)\)
to the \(u\)-block (zero if \(l=0\)). Divide the form by \(\binom Nl\)
and use the normalized lifts. Write \(s\) for the subset level
and evaluate each \(t_a\) in~\eqref{eq:subset} at that level.
The negative diagonal magnitudes of
\(y_i,z_i\) are now \(d_i=r(r-1)/(U_i V_i)\) and \(h_i\).
The \(u,z_i\) entry is one. The \(y_i,z_i\) and \(y_i,y_j\)
entries are respectively
\[
 d_i(-1)^s t_{U_i}t_l,\qquad
 \frac{r(r-1)}{U_i U_j}(-1)^s t_{U_i}t_{U_j}.
\]
For example, the total \(z_i,y_i\) weight per \(l\)-subset before
the averaging multiplier is \(\binom r{U_i}/\binom{r-2}{U_i-1}=d_i\).

Complete the squares in all \(z_i\), then rescale the \(u\)
coordinate by \(\sqrt{(r-1)/r}\) and each \(y_i\) coordinate
by \(U_i/\sqrt{r(r-1)}\). In the order \(u,y_1,y_2,y_3\)
the resulting matrix has diagonal
\[
 1-\frac{s(N+1-s)}r,\qquad
 \frac{-U_i+r t_l^2 t_{U_i}^2}{V_i}\quad(1\le i\le3)
\]
and off-diagonal entries those of
\((-1)^s t t^{\mathsf T}\) with
\(t=(t_l,t_{U_1},t_{U_2},t_{U_3})^{\mathsf T}\).
When \(s>l\) set \(t_l=0\) and omit \(u\) and the \(z_i\).
The formula for \(u\) uses \(\sum_i U_i=r+2l+1\).

At level zero the matrix is the all-ones matrix and occurs just once.
At level one the matrix is \(-t t^{\mathsf T}\). For \(s\ge2\)
it suffices to check level two. In fact every product \(t_a t_b\)
appearing above is nonincreasing in the level by \(a+b\le N\),
and \(s(N+1-s)\) increases up to the middle. On replacing a vector
by its coordinatewise absolute value and padding missing indices by
zeros, the level-two form therefore bounds every higher form above.

At level two put \(L=t_l^2=l(l-1)/(r(r-1))\) and
\(T_i=t_{U_i}^2=U_i(U_i-1)/((N-U_i)(N-U_i-1))\).
The matrix is \(tt^{\mathsf T}-D'\) with positive diagonal matrix
\(D'\), since
\[
 \frac{L}{D'_{00}}=\frac{l(l-1)}{(N-2)(N-1)},\qquad
 \frac{T_i}{D'_{ii}}=\frac{(r-1)(U_i-1)}{(N-2)(N-1)}.
\]
These follow by adding \(L,T_i\) to the negatives of the preceding
diagonal entries. Omit the first quotient if \(l<2\). For the others,
\(N-U_i=1+k_j+k_k+l\ge2\) since \(k_j+l=a_j>0\).
The quotients sum to one by \(\sum_i U_i=r+2l+1\).
Cauchy--Schwarz gives \(tt^{\mathsf T}\preceq D'\), as required.
Lemma~\ref{lem:propagate}, the unit argument and~\eqref{eq:all-units}
prove Theorem~\ref{thm:append}(2).

\paragraph{The remaining ordinary lists for \(r\le5\).}
For \(r=2\) use Hashemi's theorem. When \(r=3\) there is no interior
label. For \(r=4,5\), denote by \(c_i\) the number of labels \(i>0\)
after removing the units. For a stable list without units and with
admissible remaining dimension \(D\ge0\), the activity criterion is
\begin{equation}\label{eq:small-active}
 \begin{array}{c|l}
 r&\text{inactive precisely in the following cases}\\ \hline
 4 & c_1=0\text{ and }D\text{ odd}\\
 5 & c_1+c_2=1 .
 \end{array}
\end{equation}
Indeed for at most two interior labels this follows from
\eqref{eq:twointerior} and the dimension constraint
\(\sum_i(r-i)c_i=(D+2)r+2\). For \(r=4\) the number of interior
labels is even. For \(r=5\) the constraint with two interior labels
forces them equal when \(D\) is even and complementary when \(D\) is odd,
and with none it forces \(D\) even.

We prove activity and connectedness for lists with at least three
interior markings by induction. For \(D=0,1\), direct use of the primary
formula and one recursion gives respectively \(2,2\) active lists
for \(r=4\) and \(6,7\) for \(r=5\), counting all lists without units.
The exceptional lists in~\eqref{eq:small-active} account for the rest.
For \(D=2\) the matrices in Table~\ref{tab:finite-index} below give
both activity and the signature. For \(D\ge3\) the possible ends, in
the notation \((\text{labels on the end})\mapsto v\), are
\[
\begin{array}{c|l}
4&11\mapsto2,\quad112\mapsto0,\quad122\mapsto1,\quad2222\mapsto0\\
5&11\mapsto2,\quad12\mapsto3,\quad113\mapsto0,\quad122\mapsto0,\quad
123\mapsto1,\quad133\mapsto2,\\
 &222\mapsto1,\quad223\mapsto2,\quad2233\mapsto0,\quad
2333\mapsto1,\quad33333\mapsto0 .
\end{array}
\]
This is~\eqref{eq:end}, testing multisets of sizes two through \(r\).

Here is a finite test for the graph, including the reduction from
unbounded multiplicities. For one or two types remove their combined
multiplicities from \((c_i)\), rejecting a negative entry. Insert their
opposite labels, discarding zeros. Each replacement lowers \(D\) by
one, and each discarded zero lowers it once more. Keep the result if
the new dimension is nonnegative and~\eqref{eq:small-active} predicts
activity. In that case the remaining positive labels number at least
three by the dimension constraint. This test for one type gives exactly
the vertices, since the new dimension is at least one. For two types
it gives sufficient edges, by induction. We may ignore a possible edge
if removing two units would leave negative dimension.

For \(c_1\ge6\), the type \(11\) is present and joins every other
vertex. For \(r=4\) the two removals leave at least two interior labels.
For \(r=5\), replacing \(11\) reduces their number by one and the other
replacement by at most three. Likewise for \(r=5\) and \(c_2\ge7\)
use \(222\), which reduces the number by two. Finally, for
\(c_M\ge2r\) use the type \(M^r\). It leaves enough maximal labels
for any other vertex. Its replacement followed by forgetting the unit
lowers the dimension by two and leaves all interior counts unchanged.
Hence the test~\eqref{eq:small-active} for any other active vertex
still holds. The dimension constraint and at least three interior
markings give \(D\ge4\), so both opposite labels may be zero.

For clarity, the complete remaining enumeration is as follows.
For \(r=4\) take \(0\le(c_1,c_2)<(6,8)\) coordinatewise, and for
\(r=5\) take \(0\le(c_1,c_2,c_3)<(6,7,10)\). Discard lists with fewer
than three interior labels or with \(D\) nonintegral or less than three.
Form the vertices by the one-type test, start with the first vertex and
repeatedly add all vertices passing the two-type test with a vertex
already reached. The entries count nonempty graphs in which every
vertex is reached, out of the indicated total.
\[
\begin{array}{c|rrrrrr|r}
 D&3&4&5&6&7&8&\text{total}\\ \hline
 r=4&1&1&0&0&0&0&2/2\\
 r=5&13&15&10&8&3&2&51/51
\end{array}
\]
In each case any vertex supplies a positive tree by attaching
its primary end to the active replacement list. Thus nonemptiness
proves activity, and the edges just checked connect all end types.
This proves~\eqref{eq:small-active} and connectedness.
Lemma~\ref{lem:propagate} now gives the ordinary genus-zero assertion.

\paragraph{The paired and elliptic cases.}
In the paired problem with \(r=3\) the two summands induce identical
forms on our generators by exchange of the branches. For \(r=4,5\)
consider the single summand with \(b=1\), so that both branch labels
are interior. It is active for any admissible paired list of nonnegative
dimension. Indeed, remove unit markings among the ordinary points.
If any positive label remains, the new paired dimension is
\(\sum_{i:a_i>0}(r-a_i)/r-1\ge0\) by integrality.
The two branch labels rule out both exceptions
in~\eqref{eq:small-active}. If no positive label remains, keep one
ordinary unit and use the three-point rule. The same reasoning works
for \(r=3\) with \(b=0\). In that case, with \(m>0\) positive ordinary
labels, \(3\mid m\). Removing also the zero branch leaves \(m+1\)
maximal labels of even remaining dimension \(2m/3-2\).

For \(D\ge3\), the graph of the indicated summand on the paired
generators is connected. Indeed, its form~\eqref{eq:boundary-index}
with all \(L_j=A\) has at most one positive eigenvalue by the ordinary
result restricted to these generators. Each connected component would
give a positive direction, by restricting the positive expansion of
\(A\) to that component. This summand detects every active vertex of
the graph for the sum \(R\). On any tail the ordinary factor is
independent of \(b\), and the remaining paired factor is active for
the chosen \(b\) by the preceding paragraph whenever the sum contributes.
Edges of the summand persist by nonnegativity. Thus the graph for \(R\)
is connected.

The paired quadratic with an ordinary unit was treated in
Section~\ref{sec:units}. For \(r=3\) the signature follows from branch
exchange. Table~\ref{tab:finite-index} covers the other paired quadratics.
Paired restrictions have one ordinary and one paired factor.
Hence Lemma~\ref{lem:propagate} gives the paired signature in all degrees.
In genus one each active rational tail is adjacent to \(\lambda_1\),
since normalizing its elliptic factor gives an active paired problem.
The elliptic quadratic was settled in Section~\ref{sec:units}.
A final induction and~\eqref{eq:all-units} prove
Theorem~\ref{thm:append}(3), subject to the finite calculation below.

\paragraph{The finite quadratic calculation.}
For ordinary genus-zero quadratics without units and with at least
three interior labels, enumerate
\(\sum_i(r-i)c_i=4r+2\). For paired quadratics without ordinary units
enumerate \(\sum_i(r-i)c_i=3r\). The respective lists and the
calculation of their forms are given in Table~\ref{tab:finite-index}.
For a list \(\mathbf b\) of length \(m\) put
\[
 C'(\mathbf b)=
 (m-3)!\,[x^{r+1-m}](1-x)
       \prod_i(1+x+\cdots+x^{M-b_i}) .
\]
Use zero for an inadmissible primary list. This is
\(r^{m-3}C(\mathbf b)\) by~\cite[Theorem~2]{PPZ} and subtraction of
successive weight multiplicities.

For an ordinary list \(\mathbf a\) of length \(n\), take all ends
\((S,v)\) from~\eqref{eq:end}, writing
\(p_S=C'(\mathbf a_S,M-v)\). The symmetric integer matrix is
\(r^{n-5}\) times the intersection form. For distinct ends \((S,v),(T,w)\)
its entry is zero if they meet, and otherwise is
\[
 p_S p_T C'(\mathbf a_{(S\cup T)^c},v,w).
\]
For the diagonal choose any two original markings outside \(S\).
The negative diagonal entry in absolute value is the sum of these
off-diagonal entries over the disjoint \(T\)'s containing both chosen
markings. This is exactly the recursion at the node on the opposite
side of \(S\). In the paired calculation use the full ordinary list
with the two branch labels added for each \(b\), compute diagonals
before restriction, keep only splits preserving the pair and identify
each split by its side away from the pair. Add the resulting matrices,
padding missing entries by zero.

\begin{table}[htbp]
\centering\small
\setlength{\tabcolsep}{7pt}
\renewcommand{\arraystretch}{1.10}
\caption{Finite quadratic forms. A string gives the multiplicities
\(c_1,\ldots,c_{r-2}\). The pair \((m,t)\) gives the size after deleting
zero rows and the number of negative eigenvalues. Each form has one
positive eigenvalue.}\label{tab:finite-index}
\smallskip
\begin{tabular}{@{}ccr@{\qquad}ccr@{\qquad}ccr@{}}
\hline
\multicolumn{6}{c}{Ordinary}&\multicolumn{3}{c}{Paired}\\
\(r\)&list&\((m,t)\)&\(r\)&list&\((m,t)\)&\(r\)&list&\((m,t)\)\\ \hline
4&43&\(36,19\)&5&224&\(55,32\)&4&06&\(21,20\)\\
4&60&\(15,5\)&5&241&\(40,24\)&4&23&\(14,12\)\\
5&045&\(135,104\)&5&305&\(34,17\)&4&40&\(7,6\)\\
5&062&\(65,44\)&5&322&\(36,19\)&5&016&\(33,32\)\\
5&126&\(80,52\)&5&403&\(36,19\)&5&033&\(29,27\)\\
5&143&\(69,44\)&5&420&\(18,8\)&5&050&\(16,15\)\\
5&160&\(41,26\)&5&501&\(20,10\)&5&114&\(20,18\)\\
&&&&&&5&131&\(18,17\)\\
&&&&&&5&212&\(15,13\)\\
&&&&&&5&310&\(8,7\)\\ \hline
\end{tabular}
\end{table}

For reproducibility, if \(H\) is the resulting matrix put
\(v=H\mathbf1\), \(z=\mathbf1^{\mathsf T}v\). In each case \(z>0\).
Start with \(G=vv^{\mathsf T}-zH\), and at each step write
\[
 G=\begin{pmatrix}h&u^{\mathsf T}\\u&K\end{pmatrix}.
\]
If \(h=0\), check \(u=0\) and continue with \(K\).
Otherwise check \(h>0\) and continue with \(K-uu^{\mathsf T}/h\).
This proves \(G\succeq0\). To read off the inertia, decompose the
space as \(\mathbb R\mathbf1\oplus v^\perp\), an orthogonal sum for
the form \(H\). The first summand is positive for \(H\), lies in the
kernel of \(G\), and on the second summand \(G=-zH\) as forms.
Thus the number of negative eigenvalues of \(H\) is the rank of \(G\),
exactly the positive pivot count \(t\) in the table.
The accompanying \texttt{verify\_boundary.py} implements these steps
by clearing denominators with exact divisions. It also reproduces
the degree-zero and degree-one counts and the finite graph test.
This completes the proof of Theorem~\ref{thm:append}.

\paragraph{A counterexample to mixed Lorentzianity.}
The signature bound on the full boundary span is stronger than the
one needed for pure descendants. The following example distinguishes
the two and shows how the extra positive direction enters the mixed
Hessian in~\eqref{P}.

\begin{proposition}\label{prop:six}
Let \(r=6,\ g=0\) and \(\mathbf a=(2,2,2,2,2,2,4)\).
For every \(\ell\ge0\), the quadratic \(F_{0,\mathbf a;s,\ell}^{(6)}\)
is Lorentzian if and only if \(0\le s\le594\). For \(s\ge595\)
its Hessian has exactly two positive eigenvalues. The pure descendant
polynomial \(F_{0,\mathbf a}^{(6)}\) is strictly Lorentzian.
\end{proposition}

\begin{proof}
Here \(c=(16-4)/6=2\) and \(d=7-3-c=2\). Write
\(W=W^6_{0,7}(\mathbf a)\) and set
\[
 (D,E)_W=36\int_{\overline{\mathcal M}_{0,7}} WDE .
\]
The factor \(36=6^{7-5}\) clears the denominators of the boundary
pairings. The seventh marking is the unique one with label \(4\).

\paragraph{The boundary form.}
We write \(22\) for a pair of markings both labelled \(2\), and
similarly for other multisets. By~\eqref{eq:end} an end with \(k\) labels \(2\)
and \(j\in\{0,1\}\) labels \(4\) has opposite node label
\(v=12-4k-2j\). The conditions \(k+j\ge2\) and \(0\le v\le4\)
give exactly the types \(22,222,224\). Their opposite labels are \(4,0,2\),
respectively. The end itself carries node label \(4-v\), so its normalized
primary factor is \(C'(2,2,0)=1\) or \(C'(2,2,2,4)=1\).

For a fixed end \(S\), the three numbers \(m_\tau\) below count
disjoint ends \(T\) of type \(\tau\). The entries \(b_\tau\) give
\((\delta_S,\delta_T)_W\) for each such \(T\). The first column of
numbers counts the choices of \(S\). Distinct ends that meet contribute
zero. Indeed, a nonzero product would require a tree with three primary
vertices, whose two terminal sets of markings are disjoint. Each split
here has at most one side that can be terminal.
\[
\begin{array}{c|r|rrr|rrr|r}
 \text{Type of }S&\text{Count}&m_{22}&m_{222}&m_{224}
   &b_{22}&b_{222}&b_{224}&(\delta_S,\delta_S)_W\\ \hline
 22 &15&6&4&6&2&0&1&-3\\
 222&20&3&1&3&0&1&1&-2\\
 224&15&6&4&0&1&1&\text{--}&-3
\end{array}
\]
For example, a fixed \(22\) leaves four labels \(2\) and one label \(4\),
giving \(\binom42,\binom43,\binom42\) choices. For disjoint ends the
entry is the normalized primary value \(C'\) on the middle component.
For \(22\) paired with \(22,222,224\), respectively, these values are
\[
 C'(2,2,4,4,4)=2,\qquad C'(2,4,4,0)=0,\qquad C'(2,2,2,4)=1.
\]
Indeed, the first value is \(2![x^2](1-x)(1+x+x^2)^2=2\).
The second vanishes by the unit axiom and the third follows from
the four-point formula. The remaining values
are \(C'(4,0,0)=C'(2,0,2)=1\). Two ends of type \(224\) share the
seventh marking.

For the diagonal, the normal bundle contributes the negative sum of
the cotangent classes at the two branches of the node. The class on
the primary end gives zero by dimension. For the node on the opposite
component choose two markings of label \(2\) outside \(S\). Recursion
there gives the negative of the sum over disjoint ends containing both
chosen markings. For \(22\) this sum is \(2+2\cdot0+1=3\),
for \(222\) it is \(0+1+1=2\), and for \(224\) it is \(1+2\cdot1=3\).

Let \(\Delta_\tau\) be the sum of the divisors of type \(\tau\).
Summing the table over ordered pairs gives the Gram matrix
\[
 G_\Delta=
 \begin{pmatrix}
  135&0&90\\ 0&-20&60\\ 90&60&-45
 \end{pmatrix}
 \quad\text{on }(\Delta_{22},\Delta_{222},\Delta_{224}).
\]
For instance \(135=15(-3+6\cdot2)\) and \(90=15\cdot6\).
On \(\Delta_{22}\) and \(3\Delta_{222}+\Delta_{224}\) the
\emph{unscaled} form has matrix
\[
 \frac1{36}\begin{pmatrix}135&90\\90&135\end{pmatrix}
 =\frac54\begin{pmatrix}3&2\\2&3\end{pmatrix}.
\]
Its eigenvalues \(25/4\) and \(5/4\) are positive. This proves the
failure of~\eqref{eq:boundary-index} on the full boundary span.

\paragraph{The cotangent and \(\kappa\)-classes.}
Put \(P=\frac16\sum_{i=1}^6\psi_i\) and \(Q=\psi_7\).
To express \(\psi_i\) in boundary divisors, average the genus-zero
recursion over the \(\binom62=15\) choices of two other markings.
The coefficient of a split is \(\binom m2/15\) if the side away from
\(i\) has \(m\) markings. The six remaining splits have type \(24\).
On the three-point side
the labels \(2,4\) already sum to more than \(4\), so every three-point
factor vanishes. Thus these splits pair to zero with every divisor.
Modulo the kernel of the form, averaging and~\eqref{eq:three-kappa} give
\[
 \begin{pmatrix}P\\ Q\\ \kappa_1\end{pmatrix}
 \equiv T\begin{pmatrix}\Delta_{22}\\\Delta_{222}\\\Delta_{224}\end{pmatrix},
 \qquad
 T=\begin{pmatrix}
  4/15&3/10&4/15\\
  1/15&1/5&2/5\\
  2/3&1&1
 \end{pmatrix}.
\]
For example, the coefficient of \(\Delta_{22}\) in \(P\) is
\((2\binom52+4\binom22)/(6\cdot15)=4/15\). The scaled Gram matrix is
\[
 T G_\Delta T^{\mathsf T}
 =\begin{pmatrix}27&18&80\\18&7&50\\80&50&235\end{pmatrix}.
\]

Since \(\det T=-1/90\), these three classes span the same subspace
modulo the kernel as the three boundary sums. In particular, including
\(\kappa_1\) recovers the second positive direction. We still need to
account for \(\kappa_2\) on the diagonal of the mixed Hessian.

For a list of primary labels \(\mathbf b\)
write \(L_h(u;\mathbf b)=
\langle\tau_{h,u}\prod_j\tau_{0,b_j}\rangle_0\), with \(r=6\).
In lists of labels \(2^k\) denotes \(k\) copies of \(2\).
Recursion at the descendant, keeping two fixed labels \(2\) on the
opposite component, gives
\[
 \begin{aligned}
 L_1(2;2^4)&=C(2,2,0)C(2,2,2,4)+2C(2,2,2,4)C(2,2,0)=\tfrac12,\\
 L_2(0;2^5)&=C(2,2,0)L_1(0;2,2,2,4)+3C(2,2,2,4)L_1(0;2,2,0)=\tfrac56 .
 \end{aligned}
\]
Here the primary end consists of the fixed pair or of that pair and
one further \(2\). We used \(C(2,2,0)=1\), \(C(2,2,2,4)=1/6\)
and the dilaton equation, which gives \(1/3\) and \(1\) for the
two \(L_1\)-values in the second line.

Now keep a fixed \(2\) and the \(4\) on the opposite component.
Only an end of type \(224\) can contribute. There are four choices
of the extra \(2\) when the descendant is at \(i\le6\), and five
when it is at a new unit marking. Hence
\[
 \begin{aligned}
 (\psi_i,\psi_i)_W
 &=36\cdot4\cdot\tfrac16 L_1(2;2^4)=12,\\
 36\int_{\overline{\mathcal M}_{0,7}}W\kappa_2
 &=36 L_3(0;2^6,4)=36\cdot5\cdot\tfrac16 L_2(0;2^5)=25.
 \end{aligned}
\]
The second line uses \(\kappa_2=\pi_*(\psi_*^3)\) and the unit axiom.
By symmetry, \((P,P)_W=27\) now gives
\((\psi_i,\psi_j)_W=(6\cdot27-12)/5=30\) for distinct \(i,j\le6\).

\paragraph{The Hessian and the cutoff.}
Each unused \(y\)-variable contributes a factor \(\kappa_0=5\).
We therefore set \(H_s=\frac{36}{5^s}\operatorname{Hess}F_{0,\mathbf a;s,\ell}^{(6)}\).
The Hodge bundle has rank zero, so the \(z\)-rows and columns vanish
and we omit them. The factorials in~\eqref{P} cancel upon differentiation.
The \(x\)-block is \(\big((\psi_i,\psi_j)_W\big)\).
Each \(y\)-column pairs with \(x_i\) for \(i\le6\) by \(80/5=16\)
and with \(x_7\) by \(50/5=10\). Crucially,
\[
 (H_s)_{y_u y_v}=
 \begin{cases}
  (\kappa_1,\kappa_1)_W/5^2=47/5,&u\ne v,\\[2pt]
  36\int W\kappa_2/5=5,&u=v .
 \end{cases}
\]
Two distinct variables use two \(\kappa_1\)'s, whereas differentiating
twice in the same variable gives one \(\kappa_2\). The number \(s\)
of available variables is unrestricted, even though each monomial
uses at most two.

Vectors supported on the first six coordinates with sum zero have
eigenvalue \(12-30=-18\). The analogous subspace for the \(y\)'s has
eigenvalue \(5-47/5=-22/5\) when \(s\ge2\). On the remaining subspace
put \(x_1=\cdots=x_6=X/6,\ x_7=t\) and, for \(s\ge1\), put
\(y_1=\cdots=y_s=Y/s\). The matrix of the restricted form in
\((X,t,Y)\) is
\begin{equation}\label{eq:six-block}
 B_s=\begin{pmatrix}
 27&18&16\\
 18&7&10\\
 16&10&\dfrac{47}{5}-\dfrac{22}{5s}
 \end{pmatrix}.
\end{equation}
Indeed the last entry is
\(\bigl(5s+(47/5)s(s-1)\bigr)/s^2\). For \(s=0\) only the leading
two-by-two block occurs. It has determinant \(-135\), so the pure
descendant Hessian has precisely one positive eigenvalue.

For \(s\ge1\), direct multiplication gives
\[
 w=\left(-\frac{68}{135},-\frac{2}{15},1\right)^{\mathsf T},
 \qquad
 B_s w=\left(0,0,\frac1{135}-\frac{22}{5s}\right)^{\mathsf T}.
\]
Thus \(w\) is orthogonal to the \((X,t)\)-plane for this form. Its square
is \((s-594)/(135s)\), and \(\det B_s=(594-s)/s\).
In terms of the original boundary divisors, the class
\[
 D=\frac{\kappa_1}{5}-\frac{68}{135}P-\frac{2}{15}Q
 \equiv\frac{-4\Delta_{22}+9\Delta_{222}+5\Delta_{224}}{405}
\]
satisfies \((D,P)_W=(D,Q)_W=0\) and \((D,D)_W=1/135\).
Replacing the diagonal \(47/5\) by \(5\) in the \(y\)-block subtracts
\(22/(5s)\) from this square on the averaged direction. At \(s=594\) the form is singular. At \(s=595\) the vectors
\((1,0,0)^{\mathsf T}\) and \(w\) have Gram matrix
\(\operatorname{diag}(27,1/80325)\), which is positive definite.
The second positive direction persists for every larger \(s\).

All degree-two monomials in the \(x\)'s and \(y\)'s
have positive coefficients. Their exponent vectors, extended by zeros
in the Hodge coordinates, form an \(M\)-convex set. The quadratic
criterion now proves the proposition.
\end{proof}

For \(\ell=0\), strict Lorentzianity holds precisely for \(0\le s\le593\).
Thus Conjecture~\ref{conj:lor} holds for this list of labels, even though
its extension to arbitrary \(\kappa\)-factors fails.
Conjecture~\ref{conj:balance} also holds strictly for these labels.
The only transfer is \((0,2)\mapsto(1,1)\) up to order. After scaling by
\(36\), two labels \(2\) give \(30>12\), and labels \(2,4\) give
\(18>\max\{12,7\}\).
The accompanying \texttt{verify\_r6.py} checks the example by boundary
gluing and descendant recursion in exact arithmetic.

\section{Individual balancing in genus one}\label{sec:elliptic}

With all other insertions primary, the transfer from \((0,q)\) to
\((1,q-1)\) holds in genus one for every \(q\ge2\). In fact, expanding
one power at the second marking by~\eqref{TRR} leaves only the Hodge
term, since every separating term has a genus-one primary factor.
Expanding at the first marking after the transfer gives the same Hodge
term and nonnegative separating terms. We next allow descendants at
all the other markings for the elliptic lists in
Theorem~\ref{thm:append}(1).

\begin{theorem}\label{thm:ell-balance}
In genus one, start with any list of labels with \(d_0=1\) or \(2\)
and append any number of unit markings. Conjecture~\ref{conj:balance}
holds for every pair of markings and all descendant exponents.
More precisely, \(A_p\le A_j\) whenever \(p+q=m\) and \(p<j<q\).
\end{theorem}

We need three comparisons on the original quadratic. Use \(n\) for
the number of original markings in this section and write
\[
 H_{ij}=\int W\psi_i\psi_j,\qquad P_i=\int W\psi_i\kappa_1,\qquad
 U=\int W\kappa_2,\qquad Q=\int W\kappa_1^2 .
\]

\begin{lemma}\label{lem:cut-order}
For \(g=1\), \(d_0=2\) and \(i\ne j\) we have
\begin{equation}\label{eq:cut-order}
 U\le nH_{ii},\qquad P_j\le nH_{ij},\qquad Q+U\le(n+1)P_i .
\end{equation}
\end{lemma}

\begin{proof}
Keep the subsets \(B\subseteq N=\{1,\ldots,n\}\) and weights \(w_B\)
from Proposition~\ref{quad}. Put
\[
 b_i=r-2-a_i,\qquad u_i=b_i+1,\qquad k=r-n,\qquad
 t=|B|,\quad s=n-t,\quad H_B=\sum_{j\in B}(u_j+1).
\]
Here \(\sum_i b_i=2k\). With \(E_j(x)=1+x+\cdots+x^{u_j-1}\), define
\[
 R_B=[x^k]\prod_{j\in B}u_jx^{u_j}\prod_{j\notin B}E_j(x),\qquad
 T_B=t!(s-1)!\,R_B\quad(s\ge1).
\]
For \(s\le1\) put \(T_B=w_B=0\). Indeed \(R_B=0\) there, since
\(\sum_i u_i=2k+n\) and \(u_i\le r-1\).

\paragraph{Rewriting the weights.}
We claim that
\begin{equation}\label{eq:telescope}
 24r^{n-2}w_B
 =T_B-\frac1{t+1}\sum_{j\notin B} T_{B\cup\{j\}} .
\end{equation}
For \(s\ge2\) put \(m_B=k-\sum_{j\in B}u_j\). The two primary factors
defining \(w_B\) give
\[
 24r^{n-2}w_B=t!(s-2)!(r-1-H_B)
 \Bigl(\prod_{j\in B}u_j\Bigr)
 [x^{m_B}](1-x)\prod_{j\notin B} E_j(x).
\]
To see this, the first primary factor has complementary node label \(H_B\).
The multiplicity of \(\operatorname{Sym}^{H_B}\mathbb C^2\) in the tensor
product of the representations of highest weights \(b_j\), \(j\notin B\),
is the displayed coefficient, by subtracting consecutive weight
multiplicities. Indeed \(\sum_{j\notin B} b_j-H_B=2m_B\).
If \(m_B<0\), the first factor vanishes, as does the coefficient.
Otherwise \(H_B\le k+t\le r-2\). For the second primary factor the
complementary weights apart from the two branches are \(b_j\), \(j\in B\),
and \(r-2-H_B\). Their sum is \(r-2-2t\).
By the Clebsch--Gordan rule, for each occurring highest weight \(h\),
the sum over the two branch labels pairs \(\operatorname{Sym}^h\)
with multiplicity \(h+1\). In fact the allowed branch weights \(\nu\)
are precisely the integers from \((r-2-h)/2\) through \((r-2+h)/2\).
Thus the sum of invariant dimensions is the dimension of the tensor
product, namely \((r-1-H_B)\prod_{j\in B}u_j\). The factorials and powers
of \(r\) follow from~\cite[Theorem~2]{PPZ}.

Now \(r-1-H_B=m_B+s-1\). Apply \(x\,d/dx+s-1\) before taking the
coefficient, and use
\[
 (1-x)\bigl(xE'_j(x)+E_j(x)\bigr)=E_j(x)-u_jx^{u_j}.
\]
The product rule gives~\eqref{eq:telescope}.

\paragraph{A coefficient comparison.}
For \(i\notin B\) we have \(R_B\ge R_{B\cup\{i\}}\).
Indeed, let \(c_l=[x^l]\prod_{j\notin B\cup\{i\}}E_j(x)\), extended
by zero. These coefficients are symmetric and unimodal about
\(d'=\tfrac12\sum_{j\notin B\cup\{i\}}b_j\), for instance by the
\(SL_2\) weight decomposition. After removing \(\prod_{j\in B}u_j\),
the two quantities to compare are
\[
 \sum_{l=0}^{u_i-1}c_{m_B-l}\qquad\text{and}\qquad
 u_i c_{m_B-u_i}.
\]
Since \(2(m_B-d')=u_i-1-H_B\le u_i-1\), every index on the left
is at least as close to \(d'\) as \(m_B-u_i\). This proves the claim.

\paragraph{Summing the differences.}
For \(i\ne j\), take \(f(B)\) in turn to be
\[
 t+1-n\mathbf1_{i\in B},\quad
 \mathbf1_{j\in B}(t+1-n\mathbf1_{i\in B}),\quad
 (t+1)\bigl(t+2-(n+1)\mathbf1_{i\in B}\bigr).
\]
The formulas of Proposition~\ref{quad} show that \(\sum_B f(B)w_B\)
is respectively \(nH_{ii}-U\), \(nH_{ij}-P_j\) and \((n+1)P_i-Q-U\).
By~\eqref{eq:telescope} the coefficient of \(T_B\) in
\(24r^{n-2}\sum_B f(B)w_B\) is
\[
 f(B)-\frac1t\sum_{a\in B} f(B\setminus\{a\}),
\]
with the second term zero for \(t=0\). For \(i\notin B\) this coefficient
is respectively \(c_B=1,\ 2\mathbf1_{j\in B},\ 2(t+1)\).
At \(B\cup\{i\}\) it equals \(-c_B(s-1)/(t+1)\) in each case.
Pairing the terms therefore gives
\[
 24r^{n-2}\sum_B f(B)w_B
 =\sum_{\substack{i\notin B\\s\ge2}}
 c_B\,t!(s-1)!\bigl(R_B-R_{B\cup\{i\}}\bigr)\ge0 .
\]
This proves all three inequalities.
\end{proof}

\begin{proof}[Proof of Theorem~\ref{thm:ell-balance}]
For \(d_0=1\) there is no transfer before appending a unit, and after
the first addition we have a quadratic. Hence take \(d_0=2\) and let
\(t\) be the number of added markings. We prove the stronger comparison
by induction on \(t\), starting with Corollary~\ref{cor:quad-balance}.

If an added marking outside the pair has exponent zero, the string
equation gives the two adjacent terms \(B_{j-1}+B_j\) of a shorter
sequence, plus one term for each positive exponent outside the pair
that can be lowered. The adjacent terms satisfy the comparison by the
same argument as in Theorem~\ref{thm:extremes}. Each other term satisfies
it by induction. An added marking of exponent one outside the pair can
be removed by the dilaton equation with a common positive factor.
We may therefore assume that all added markings outside the pair have
exponent at least two.

If both markings are original and \(t>0\), the total degree \(t+2\)
is too small for a transfer, since \(2t+2>t+2\).
If both are added, their labels agree, and Theorem~\ref{thm:append}
gives the assertion by symmetry and log-concavity. It remains to compare
one original marking \(i\) with one added marking \(*\). We have
\(2(t-1)+2\le t+2\), so \(t=1\) or \(2\).

For \(t=1\), list the values in order of increasing exponent at \(i\).
If the pair has degree two, a different original marking \(j\) carries
the remaining unit. If the pair has degree three, all others are primary.
For \(t=2\), the other new marking must have exponent two. The string
and dilaton equations and the pushforward formulas give
\[
\begin{array}{ccl}
 t & \text{degree of the pair} & \text{successive values}\\ \hline
 1&2& P_j,\quad nH_{ij},\quad H_{ij}+H_{ii}\\
 1&3& U,\quad P_i,\quad nH_{ii},\quad H_{ii}\\
 2&2& Q+U,\quad(n+1)P_i,\quad P_i+nH_{ii}.
\end{array}
\]
For instance the first entry of the last row uses the pushforward of
two squared cotangent classes, and its last entry follows by forgetting
the primary unit. By Proposition~\ref{quad},
\(P_i\ge U\), \(P_i\ge H_{ii}\) and \(H_{ij}\ge H_{ii}\).
Together with \(n\ge2\) and Lemma~\ref{lem:cut-order} these inequalities
show in every row that each interior term dominates both endpoints.
This completes the induction.
\end{proof}

\subsection*{A transfer bound for arbitrary descendant insertions}

\begin{theorem}\label{thm:ell-transfer}
In genus one, for every \(r\) and every list of other insertions,
Conjecture~\ref{conj:balance} holds if \(q\ge p+3\), or if
\(q=p+2\) and \(a\le b\).
For \(q=p+2\) the following cases also hold.
\begin{enumerate}
\item If all other insertions are primary, one may take \(a-b\le2\)
for any \(p\), and arbitrary labels for \(p=0\).
\item For \(p\ge1\), one may take \(a-b\le2\) with one other positive
exponent, or \(a-b\le1\) with two other positive exponents.
\end{enumerate}
\end{theorem}

The genus-one recursion has a term in which both specified markings
remain on a genus-one component. Controlling that term is the main
point of the proof. We use a matrix of genus-one second derivatives
and compare it with two matrices built from the genus-zero product.

\paragraph{Series with descendants.}
Use indices \(1,\ldots,N=r-1\) and let \(D_{m,u}\) differentiate in
the variable for \(\tau_{m,u-1}\). Write \(D_u=D_{0,u}\).
Let \(\mathcal F_g\) be the generating series of stable correlators
with the usual factorials for repeated insertions. We now include
\emph{all} descendant variables. All identities are coefficientwise, since
a given coefficient uses only finitely many variables. Equivalently,
after taking the indicated derivatives we can set all unused variables
to zero and work to any fixed total degree. Set
\[
 S_0=I,\qquad S_m=0\ (m<0),\qquad
 (S_m)_{uv}=D_{m-1,u}D_{r-v}\mathcal F_0\quad(m\ge1).
\]
Put \(C_u=D_u S_1\), \(Z=\operatorname{diag}(1,\ldots,N)\),
\(K=rS_1+[Z,S_1]\), with \([A,B]=AB-BA\).
In particular \(K_{uv}=(r+u-v)(S_1)_{uv}\).
For a column \(x\), put \(C_x=\sum_i x_i C_i\) and
\(D_x=\sum_i x_i D_i\). In \(D_x A\) the derivatives act on the
entries of \(A\), even when \(x\) itself depends on the variables.
We use the following identities
\begin{equation}\label{eq:full-trr}
 D_u S_m=S_{m-1}C_u,\qquad
 (S_{m-1}K)_{uv}=(rm+u-v)(S_m)_{uv}\quad(m\ge0).
\end{equation}
Indeed, the first identity follows by genus-zero recursion as
in~\eqref{eq:Srec}. For \(h\ge1\) the vector field
\[
 \mathcal V=\mathcal V_{h,a'}=D_{h,a'}-\sum_i(S_h)_{a'i}D_i
\]
annihilates each \(S_m\), by separating the new marking from the
two displayed ones. Give the variable for \(\tau_{h,i-1}\) weight
\(r+1-i-rh\). The dimension constraint gives weight \(rm+u-v\)
to \((S_m)_{uv}\). Acting by the weighted Euler field on the \(S_m\)
therefore gives the second identity, since its action on \(S_1\)
is \(K\). This also expresses \(K\) as a linear combination of the
\(C_i\) over the series ring. Its entries are nonnegative even though
some variables have negative weight.

Commuting primary derivatives of \(S_2\) gives \(C_u C_v=C_v C_u\).
The entries \((C_u)_{vi}\) are symmetric in \(u,v\). Thus they
define an associative commutative product with multiplication
matrices \(C_u\). In particular \(C_u C_v=\sum_i(C_u)_{vi}C_i\).
For a column \(f\) write
\[
 M(f)_{uv}=(C_u f)_v,\qquad (\nabla f)_{uv}=D_u f_v.
\]
Then \(M(f)\) is symmetric and \(C_x M(f)=M(f)C_x^{\mathsf T}\).

Set
\[
 h_u'=24D_u\mathcal F_1,\qquad d_u'=\operatorname{tr} C_u,\qquad
 G=\nabla h',\qquad B=\nabla d'+M(h'),\qquad
 R=M(d').
\]
All three matrices are symmetric and coefficientwise nonnegative.
Indeed \(R_{uv}=\operatorname{tr}(C_u C_v)\), and \(d'\) is the
gradient of \(\operatorname{tr} S_1\). Nonnegativity follows from
genus-zero recursion and~\eqref{TRR}, since the genus-one primary
numbers vanish. That same recursion gives, for \(m\ge0\),
\begin{equation}\label{eq:ell-full}
 24D_{m,u}\mathcal F_1=(S_m h'+S_{m-1}d')_u,\qquad
 D_{m,u} h'_v=(S_mG+S_{m-1}B+S_{m-2}R)_{uv}.
\end{equation}
In the first formula the two terms correspond to the separating
divisors and the normalization of the nonseparating node. For the
second, differentiate in \(D_v\) and apply~\eqref{eq:full-trr}.

\paragraph{A coefficient inequality.}
For any matrix \(A\) define
\[
 \mathcal L(A)=KA-AK^{\mathsf T},\qquad
 \mathcal J(A)=AZ-ZA.
\]
We have
\begin{equation}\label{eq:comm-ell}
 \mathcal L(R)=0,\qquad \mathcal L(B)=\mathcal J(R).
\end{equation}
The first follows from the invariance of \(M(d')\), and the
\(M(h')\) part of \(B\) is invariant as well. Differentiate
\((K d')_u=\operatorname{tr}(K C_u)\) by \(D_v\) and subtract the
identity with \(u,v\) exchanged. The trace terms cancel by
\(D_v C_u=D_u C_v\), \(D_vK=r C_v+[Z,C_v]\) and commutativity.
The difference of the two terms differentiating \(K\) on the left
is \((u-v)R_{uv}\), proving the second assertion.

\begin{lemma}\label{lem:ell-positive}
The matrix
\[
 U=rB+\mathcal L(G)-\mathcal J(B)
\]
is coefficientwise nonnegative. For a monomial involving exactly
\(k=0,1,2\) variables of positive descendant degree, counted with
multiplicity, its coefficient in \(U\) is at least \(2^{2-k}\)
times its coefficient in \(B\).
\end{lemma}

\begin{proof}
With the positive descendant variables set to zero, \(h'=0\) and
\(G=0\). Thus \(U_{uv}=(r+u-v)B_{uv}\). A primary term of \(B_{uv}\)
requires \(u+v\ge r+2\) by the dimension constraint, since the two
labels in the trace sum to \(r-2\). Hence \(u,v\ge3\) and
\(r+u-v\ge4\).

To pass to arbitrary insertions use \(\mathcal V\) above, and let
\(x,y,z\) be the transposes of row \(a'\) of \(S_{h-1},S_{h-2},S_{h-3}\),
respectively. Write \(X=C_x,\ Y=C_y\). Then
\[
 [\mathcal V,D_u]=\sum_i X_{ui}D_i,\quad
 \mathcal V C_u=X C_u,\quad \mathcal V d'=R x,\quad
 \mathcal V h'=B x+R y .
\]
Here we used~\eqref{eq:full-trr}, \(\mathcal V S_1=0\)
and~\eqref{eq:ell-full}. The product rule gives
\begin{align}
 \mathcal V B&=X B+B X^{\mathsf T}+D_x R+2Y R,\label{eq:VB}\\
 \mathcal V G&=X G+G X^{\mathsf T}+D_x B
      +Y B+B Y^{\mathsf T}+D_y R+M(f),\label{eq:VG}
\end{align}
where \(M(f)\) denotes an invariant term. For the calculation write
\(A=\nabla d'+M(h')\) or \(M(d')\), and put \(H=G\) or
\(\nabla d'\), respectively. Symmetry of the primary derivatives
of \(C_v\), and of the third derivatives of \(\operatorname{tr}S_1\),
gives
\[
 D_u A_{vj}-D_j A_{uv}
 =\sum_i\bigl((C_v)_{ji}H_{ui}-(C_u)_{vi}H_{ji}\bigr).
\]
Multiply by \(x_j\) and sum over \(j\). Since \(D_u x_j=Y_{uj}\),
the product rule gives
\[
 \nabla(Ax)=D_x A+H X^{\mathsf T}-M(Hx)+Y A .
\]
For \(A=R\) one can replace \(\nabla d'\) by \(B\), since
\(M(h')X^{\mathsf T}=M(M(h')x)\) by associativity. The same identity
holds with \(x,y\) shifted to \(y,z\). Applying it to \(\nabla(Rx)\)
and \(\nabla(Bx+Ry)\), using \(M(Ry)=YR\) and the commutator with
\(D_u\), gives~\eqref{eq:VB}--\eqref{eq:VG}, with
\(M(f)=C_zR-M(Gx+By)\).

Put \(V=\mathcal L(G)-\mathcal J(B)\). Since \(\mathcal V K=0\),
equations~\eqref{eq:comm-ell}--\eqref{eq:VG} give
\begin{equation}\label{eq:VV}
 \mathcal V V=XV+VX^{\mathsf T}-r(XB-BX^{\mathsf T}).
\end{equation}
For clarity, the terms from differentiating a commutator satisfy
\[
 \mathcal L(D_x A)=D_x\mathcal L(A)
 -(rX+[Z,X])A+A(rX+[Z,X])^{\mathsf T}.
\]
The terms with \([Z,X]\) for \(A=B\) cancel against
\(X\mathcal J(B)+\mathcal J(B)X^{\mathsf T}
-\mathcal J(XB+BX^{\mathsf T})\).
The same cancellation with \(Y,R\) uses \(YR=RY^{\mathsf T}\).
The remaining \(D_x\mathcal J(R)\) cancels \(\mathcal J(D_x R)\).

Finally put \(T_{uv}=\operatorname{tr}((D_x C_u)C_v)\ge0\).
Then
\[
 D_x R=T+T^{\mathsf T},\qquad XB-BX^{\mathsf T}=T^{\mathsf T}-T .
\]
For the second identity, differentiate
\(\operatorname{tr}(C_i C_u)=\sum_l(C_i)_{ul}d'_l\) by \(D_v\),
subtract the equation interchanging \(u,v\), and sum with weights
\(x_i\). The terms differentiating the structure constants on the
right cancel, and \(M(h')\) is invariant. Thus~\eqref{eq:VB}
and~\eqref{eq:VV} become
\[
 \mathcal V B=2XB+2T+2YR,\qquad
 \mathcal V U=XU+UX^{\mathsf T}+2r(T+YR).
\]
Every term in the last expression has nonnegative coefficients
once this is known for \(U\) at lower numbers of positive exponents.
Indeed, to recover \(D_{h,a'}\) add back
\(\sum_i(S_h)_{a'i}D_i\), whose derivatives are primary. A coefficient
with \(k\) positive exponents on the left before differentiation
uses at most \(k-1\) on the right. Induction proves \(U\ge0\).
For \(k=1,2\), the bound for \(U\) at the preceding step bounds \(XU\) below by
\(2^{2-k}\) times \(2XB\), and \(r\ge 2^{2-k}\) handles the other
two terms in \(\mathcal V B\). This gives the stated refinements.
\end{proof}

\begin{proof}[Proof of Theorem~\ref{thm:ell-transfer}]
Let \(\alpha=a+1,\ \beta=b+1\). For any matrix \(A\) abbreviate
\[
 [A]_{i,j}=(S_i A S_j^{\mathsf T})_{\alpha,\beta}.
\]
Thus a bracket with a negative index is zero. Let \(\Delta\) be the
series for the right side of~\eqref{eq:individual} minus its left
side, with all other insertions summed. We claim that
\begin{align}
 24\Delta={}&[G]_{p+1,q-1}-[G]_{p,q}\notag\\
 &+[B]_{p+1,q-2}-[B]_{p-1,q}\label{eq:delta-ell}\\
 &+[R]_{p+1,q-3}-[R]_{p-2,q}.\notag
\end{align}
Apply~\eqref{TRR} at the first marking after the transfer and at the
second marking before it. In each case the remaining two exponents
are \(p,q-1\). The nonseparating terms and the tails containing both
markings cancel. For the other tails use the second formula
of~\eqref{eq:ell-full} on the genus-one component. This gives precisely
\eqref{eq:delta-ell}. In particular, with all other insertions primary
we have \(G=0\), so the assertion for \(p=0\) follows at once.

Put \(P_0=rp+\alpha,\ Q_0=r(q-1)+\beta,\ w=Q_0-P_0\).
In all remaining cases under consideration \(w\ge r-2\).
For \(1\le i,j\le N\),
\[
 P_0+r-i\le P_0+r-1\le Q_0+r-j .
\]
Expanding \(S_{p+1}\) in every positive term of~\eqref{eq:delta-ell}
and \(S_q\) in every negative term by~\eqref{eq:full-trr} gives
\begin{align*}
 24(P_0+r-1)\Delta\ \ge\ &
 [\mathcal L(G)]_{p,q-1}
 +[KB]_{p,q-2}-[BK^{\mathsf T}]_{p-1,q-1}\\
 &+[KR]_{p,q-3}-[RK^{\mathsf T}]_{p-2,q-1}.
\end{align*}
To move \(K\) to the other side of \(B\), apply~\eqref{eq:comm-ell}.
The two \(B\)-terms become
\[
 [w B-\mathcal J(B)]_{p,q-1}
 +[\mathcal J(R)]_{p,q-2}+[\mathcal J(R)]_{p-1,q-1}.
\]
Here and for the last two brackets use the identity
\[
 [\mathcal J(A)]_{i,j}
 =(r(j-i)+\beta-\alpha)[A]_{i,j}
 +[K A]_{i-1,j}-[A K^{\mathsf T}]_{i,j-1},
\]
which follows from~\eqref{eq:full-trr}, including at index zero.
Since \(KR=RK^{\mathsf T}\), all terms containing \(KR\) cancel.
We obtain
\begin{equation}\label{eq:ell-bound}
\begin{aligned}
 24(P_0+r-1)\Delta\ \ge\ &
 [U+(w-r)B]_{p,q-1}\\
 &+(w-r)[R]_{p,q-2}+(w+r)[R]_{p-1,q-1}.
\end{aligned}
\end{equation}
If \(q\ge p+3\) or \(q=p+2,\ a\le b\), then \(w\ge r\), and
Lemma~\ref{lem:ell-positive} proves the assertion.

Otherwise let \(p\ge1,\ q=p+2\) and \(t=a-b=r-w\in\{1,2\}\).
For the stated numbers of positive exponents the first bracket
in~\eqref{eq:ell-bound} is nonnegative by Lemma~\ref{lem:ell-positive},
since multiplication by the \(S\)-factors cannot decrease that number.
Finally,
\[
 (P_0-N)[R]_{p,q-2}
 \le [KR]_{p-1,q-2}
 =[RK^{\mathsf T}]_{p-1,q-2}
 \le (Q_0-1)[R]_{p-1,q-1}.
\]
As \(P_0\ge r+t+1\), we have
\((2r-t)(P_0-N)-t(Q_0-1)\ge4r-t^2-2t\ge0\).
Thus the last two terms of~\eqref{eq:ell-bound} have nonnegative
sum, as required.
\end{proof}

\subsection*{All genus-one transfers for \(r\le4\)}

\begin{theorem}\label{thm:ell-small}
For \(2\le r\le4\), Conjecture~\ref{conj:balance} holds in genus one
for arbitrary labels and descendant degrees.
\end{theorem}

\begin{proof}
By Theorem~\ref{thm:ell-transfer} we need only \(q=p+2\) and
\(1\le t=a-b\le r-2\) for \(r=3,4\). The last comparison in its proof
handles the \(R\)-terms for \(p\ge1\). By~\eqref{eq:ell-bound} it
therefore suffices to prove
\begin{equation}\label{eq:two-tests}
 U-tB\ge0,\qquad
 \bigl((U-tB) S_1^{\mathsf T}-tR\bigr)_{ij}\ge0\quad(i-j=t).
\end{equation}
The second inequality treats \(p=0\). We reduce the infinitely many
coefficients to a finite calculation with matrices of size two or three.

\paragraph{Reduction to primary variables.}
Write \(t_{h,u}\) for the variable of \(D_{h,u}\). Start at an arbitrary
point in the space of formal variables and form the row vectors
\[
 v^{\mathsf T}=\frac1r e_1^{\mathsf T}S_1,\qquad
 x^{\mathsf T}=\sum_{h\ge1}t_h^{\mathsf T}S_{h-1},\qquad
 y^{\mathsf T}=\sum_{h\ge1}t_h^{\mathsf T}S_{h-2},
 \qquad t_h=(t_{h,u})_{u=1}^N.
\]
Here \(e_1\) is the first coordinate vector. These series have
nonnegative coefficients and zero constant term. Move on the line
\[
 t_h(s)=s t_h\ (h\ge1),\qquad
 t_0(s)=t_0+(1-s)\sum_{h\ge1}S_h^{\mathsf T}t_h,\qquad 0\le s\le1.
\]
All \(S_m\) are constant on this line. Indeed, the vector field
\(\sum_{h\ge1,u}t_{h,u}\mathcal V_{h,u}\), with the displayed
\(t_{h,u}\) held fixed as parameters, annihilates every \(S_m\).
Its components are therefore constant along its integral curve,
which gives the stated line through the starting point at \(s=1\).
These formal differential equations have unique solutions degree by
degree, since the fixed parameters \(t_{h,u}\) have positive total
degree. At \(s=0\) all descendants are absent, so the unit axiom
gives \((S_1)_{1i}=t_{0,i}(0)\), that is, \(t_0(0)=rv\).

Use a superscript \(0\) for evaluation at \(s=0\). Set
\[
 S=S_1/r,\quad P_i=C_i^0=\partial_{v_i} S,\quad
 A=\sum_i x_i P_i,\quad Y_0=\sum_i y_i P_i,\quad
 E_s=(I-sA)^{-1},\quad E=E_1 .
\]
Also put
\[
 \begin{aligned}
 \rho_{ij}&=\operatorname{tr}(P_i P_j),&
 b_{ij}&=\operatorname{tr}(\partial_{v_i}P_j),&
 L_{ij}&=\operatorname{tr}((\partial_{v_i}A)P_j),\\
 H_{ij}&=(r+i-j-t)b_{ij},&
 W_s&=r(U-tB)\big|_{s}.
 \end{aligned}
\]
Here \(x,y\) are treated as independent parameters in the primary
derivatives. We claim
\begin{equation}\label{eq:resolvent}
 \begin{aligned}
 R\big|_{s=1}&=E\rho E^{\mathsf T},\\
 W_1&=E\bigl(H+(2r-t)L E^{\mathsf T}-t E L^{\mathsf T}
                +2r(r-t)E Y_0\rho\bigr)E^{\mathsf T}.
 \end{aligned}
\end{equation}

To verify these formulas, a dot denotes differentiation along the
line. As in Lemma~\ref{lem:ell-positive}, put \(X=C_x,\ Y=C_y\),
and \(T_{ij}=\operatorname{tr}((D_x C_i)C_j)\) along the line.
The vectors \(x,y\) are constant along this line. Hence
\(\dot C_i=XC_i,\ \dot X=X^2,\ \dot Y=XY\), giving
\(C_i=E_sP_i,\ X=E_sA,\ Y=E_sY_0\).
Consequently \(R=E_s\rho E_s^{\mathsf T}\), by the invariance of
\(\rho\) under multiplication by the \(P_i\).
For the primary derivatives before evaluation on the line, use
\(D_i x_j=Y_{ij}\), with \(x\) defined by the fixed parameters
\(t_{h,u}\) and the varying \(S_{h-1}\). Thus
\(Z_i'=D_x C_i=D_i X-Y C_i\). Writing \(\mathcal W\) for
the vector field of the line, we have
\([\mathcal W,D_i]=\sum_j X_{ij}D_j\). Differentiation gives
\[
 \dot Z_i'=Z_i'X+X Z_i'+\sum_j X_{ij} Z_j'+X Y C_i,\qquad
 \dot T=XT+3TX^{\mathsf T}+XYR .
\]
In the first identity use
\(\mathcal W(D_iX)=D_i(X^2)+\sum_j X_{ij}D_jX\). In the trace
use \(XC_j=\sum_l X_{jl}C_l\). At \(s=0\) we have
\(Z_i'=(\partial_{v_i}A)/r\) with \(x\) held fixed, so \(T^0=L/r\).
Because \(A\rho=\rho A^{\mathsf T}\) and \(A\) commutes with \(Y_0\),
we have \(YR=E_s^3Y_0\rho\). Differentiating
\(E_s^{-1}T(E_s^{-3})^{\mathsf T}\) now gives the constant \(AY_0\rho\).
It follows that
\[
 T=E_s(L/r)(E_s^3)^{\mathsf T}+sE_s^4AY_0\rho,\qquad
 T+YR=E_s(L/r)(E_s^3)^{\mathsf T}+E_s^4Y_0\rho .
\]
Now \(W_0=H\), and
Lemma~\ref{lem:ell-positive} gives
\[
 \dot W_s=XW_s+W_s X^{\mathsf T}
 +r\bigl((2r-t)(T+YR)-t(T+YR)^{\mathsf T}\bigr).
\]
Differentiating \(E_s^{-1} W_s E_s^{-\mathsf T}\) removes the first
two terms. Integration gives~\eqref{eq:resolvent}, using
\(\int_0^1 E_s^2\,ds=E\), which follows by differentiating \(sE_s\).

\paragraph{A finite induction.}
We may drop the last, nonnegative, term in the parentheses
of~\eqref{eq:resolvent}. Since \(P_1=I\), the substitution
\(x_i\mapsto x_i/(1-x_1)\) for \(i>1\), followed by multiplication
by \((1-x_1)^{-2}\), recovers both resulting matrices from their
values at \(x_1=0\). Indeed \(L\) is linear in the other \(x_i\).
Thus set \(x_1=0\). Define
\[
 \begin{gathered}
 J_0=0,\quad J_k=\sum_{j=0}^{k-1}A^j L(A^{k-1-j})^{\mathsf T},\\
 D_k'=A^k H+(2r-t)J_k-tk A^{k-1}L^{\mathsf T},\qquad
 Z_k=\sum_{j=0}^k D_j'(A^{k-j})^{\mathsf T},
 \end{gathered}
\]
omitting the last term of \(D_0'\). Thus \(Z_k\) is the term of
degree \(k\) in \(x\) of the lower bound for \(W_1\), and the term
of degree \(k\) in \(R\) is \((k+1)A^k\rho\). Since \(S_1=rS\),
it suffices for~\eqref{eq:two-tests} to have
\begin{equation}\label{eq:finite-target}
 D_k'\ge0,\qquad
 (Z_k S^{\mathsf T}-t(k+1)A^k\rho)_{ij}\ge0
       \quad(i-j=t).
\end{equation}

Fix a positive integer \(m\) and set
\[
 Q(V)=(2r-t)J_m V^{\mathsf T}-tm V A^{m-1} L^{\mathsf T}.
\]
We check the following four polynomial inequalities. In the last two,
only entries \(i-j=t\) are required.
\begin{align}
 D_k'&\ge0 &&(0\le k<m),\label{eq:E1}\\
 Q(P_u)&\ge0 &&(1\le u\le N),\label{eq:E2}\\
 Z_k S^{\mathsf T}&\ge t(k+1) A^k\rho &&(0\le k<3m-1),\label{eq:E3}\\
 Q(P_u)P_v^{\mathsf T}S^{\mathsf T}
 &\ge\tfrac32 t P_u A^m\rho P_v^{\mathsf T} &&(1\le u,v\le N).\label{eq:E4}
\end{align}
These suffice because every \(A^k\), including the identity, is
a nonnegative polynomial combination of the \(P_u\), by associativity
and the unit. Splitting \(J_{k+m}\) into two sums gives
\[
 D_{k+m}'=A^m D_k'+Q(A^k).
\]
Hence~\eqref{eq:E1}--\eqref{eq:E2} prove the first inequality
of~\eqref{eq:finite-target} for every \(k\). For \(k\ge3m-1\)
retain in \(Z_k\) just the terms with \(m\le j\le k\), replacing
\(D_j'\) by its lower bound \(Q(A^{j-m})\).
By~\eqref{eq:E4} with \(P_u,P_v\) replaced by \(A^{j-m},A^{k-j}\),
each such term after multiplication by \(S^{\mathsf T}\) contributes
at least \(\tfrac32 t A^k\rho\) in the required entries.
Since \(\tfrac32(k-m+1)\ge k+1\), this proves the second inequality.
The remaining degrees are precisely~\eqref{eq:E3}.

\paragraph{Verification of the four inequalities.}
The primary formula~\cite[Theorem~2]{PPZ} gives, for \(r=3,4\),
respectively,
\[
 S=\begin{pmatrix}v_1&v_2\\ v_2^2/2&v_1\end{pmatrix},\qquad
 S=\begin{pmatrix}
 v_1&v_2&v_3\\ v_2v_3&v_1+v_3^2/2&v_2\\
 v_2^2/2+v_3^3/3&v_2v_3&v_1
 \end{pmatrix}.
\]
For reproducibility the complete integer calculation is provided
in \texttt{verify\_elliptic.py}. Starting from \(6S\), take the
derivatives and divide by six to get \(P_i\). Form the traces
\(b,L,\rho\) and compute the powers of \(A\) by successive
multiplication. Use \(J_{k+1}=A J_k+L(A^k)^{\mathsf T}\)
and \(Z_k=D_k'+Z_{k-1}A^{\mathsf T}\), starting with \(Z_{-1}=0\).
For each \(t=1,\ldots,r-2\) subtract the right side from the left
in~\eqref{eq:E1}--\eqref{eq:E4}, multiplying the last two differences
by six. The table counts the positive coefficients after collecting
monomials, separately for each matrix entry and each test.
All other coefficients in the indicated entries are zero.
\[
 \begin{array}{cc|rrrr}
 r&m&\eqref{eq:E1}&\eqref{eq:E2}&\eqref{eq:E3}&\eqref{eq:E4}\\ \hline
 3&3&3&4&6&4\\
 4&17&7576&4374&65642&4860
 \end{array}
\]
This proves~\eqref{eq:two-tests}, and hence the theorem.
\end{proof}

\section{Strict inequalities in large genus}\label{sec:large}

We now fix the spin order and the number of markings. The leading
large-genus asymptotic gives an approximation by a product. Its relative
error is of order \(1/g\), which is also the size of the predicted
improvement in a transfer near the middle of a long sequence. We show that the
first correction cancels in precisely the comparisons where this matters.

\begin{theorem}\label{thm:large}
Fix \(r,n,s\). For all sufficiently large \(g\), uniformly over all
admissible labels and indices, the following statements hold.
\begin{enumerate}
\item The polynomial \(F_{g,\mathbf a;s,0}^{(r)}\) is strictly Lorentzian.
\item A transfer as in Conjecture~\ref{conj:balance} strictly increases
the intersection number. This remains true with any fixed insertions
\(\prod_{u=1}^s\kappa_{k_u}\) on both sides, where the indices may depend
on \(g\) and the total degree is \(d\).
\end{enumerate}
\end{theorem}

Here and below, admissibility includes the dimension constraint.
The theorem gives no explicit threshold for \(g\).

\begin{lemma}\label{lem:large-pure}
For \(0\le a\le r-2\), write
\[
 w_a(h)=\prod_{j=0}^h(rj+a+1),\qquad
 \mathcal N_g(\mathbf e)=
 \left\langle\prod_i\tau_{e_i,a_i}\right\rangle_g\prod_i w_{a_i}(e_i).
\]
For fixed \(r,n,\mathbf a\), there is a positive factor
\(L_{g,n,\mathbf a}\) independent of \(\mathbf e\) such that, uniformly,
\begin{equation}\label{eq:two-terms}
 \frac{\mathcal N_g(\mathbf e)}{L_{g,n,\mathbf a}}
 =1+\frac{B_g(\mathbf e)}g+O(g^{-2}).
\end{equation}
The functions \(B_g\) are uniformly bounded. There is an integer \(b\)
depending only on \(r,n\) such that \(B_g(\mathbf e)=B_g(\mathbf e')\)
whenever the two vectors have the same sum and in every coordinate
they either agree or are both at least \(b\).
For \(j\) fixed, adjoining \(j\) labels zero gives
\begin{equation}\label{eq:large-constant}
 \frac{L_{g,n+j,(\mathbf a,0^j)}}{L_{g,n,\mathbf a}}
 =(r+1)^j\prod_{i=0}^{j-1}(2g-2+n+i).
\end{equation}
\end{lemma}

\begin{proof}
Suppose \(r>2\). In the conventions of Eynard, Garcia-Failde, Giacchetto,
Gregori and Lewa\'nski~\cite{EGGGL}, the primary labels are \(a_i+1\).
By their equation (5.30), writing \(D=2g-2+n\) and
\(A=\frac{2r}{r+1}\sin(\pi/r)\), take
\[
 L_{g,n,\mathbf a}
 =\frac{2^n\Gamma(D)\prod_i\sin(\pi(a_i+1)/r)}
 {2\pi\sin(\pi/r)\,r^{g-1-d}A^D}.
\]
Adding a unit raises both \(d\) and \(D\) by one, giving
\eqref{eq:large-constant}.

For \(n=1\) the dimension constraint leaves at most one exponent.
Taking \(B_g=g(\mathcal N_g/L_{g,1,\mathbf a}-1)\) then suffices,
since the leading estimate~\cite[(5.30)]{EGGGL} makes it bounded.

Let \(n\ge2\). We use the uniform remainder in the expansion
of~\cite[Theorem~5.9]{EGGGL} with \(K=1\). For \(2\le\alpha\le
\lfloor r/2\rfloor\), \(\sin(\pi\alpha/r)>\sin(\pi/r)\), so the
corresponding terms are exponentially smaller. To see how the first
correction depends on the exponents, put \(\mu_i=re_i+a_i+1\).
By~\cite[(5.19), (5.28) and
(5.36)]{EGGGL}, its dependence at \(\alpha=1\), up to factors independent
of \(\mathbf e\) at fixed total degree, is a finite linear combination of
\begin{equation}\label{eq:sine}
 \prod_{i=1}^n
 \mathbf1_{\mu_i\ge\nu_i}
 \sin\!\left(\frac{\pi(\mu_i-\nu_i)}{r}\right).
\end{equation}
Indeed, expand the bounded-degree polynomials
\(\bar R_{1,n}^{(1,j)}\) into monomials \(\mathbf u^{\boldsymbol\nu}\)
and extract the remaining coefficient from \(h^{(r,1)}_{(r+1)D-j}\).
Their degree bound in~\cite[(5.36)]{EGGGL} gives \(|\boldsymbol\nu|\le2r\).
This also bounds the corresponding coefficients for the other, exponentially
smaller terms, with the sine arguments multiplied by \(\alpha\).

For \(e_i\ge2\) the indicator is one, and the sine equals
\((-1)^{e_i}\sin(\pi(a_i+1-\nu_i)/r)\). Hence changing only exponents
at least two and preserving their sum leaves every product unchanged.
The leading sine product has absolute value bounded away from zero for
fixed \(r,n\). Dividing by it and using \(1/(D-1)=1/(2g)+O(g^{-2})\)
proves~\eqref{eq:two-terms} with \(b=2\).

For \(r=2\), only the term \(\alpha=r/2\) in~\cite[(5.29)]{EGGGL}
occurs, with a factor of \(1/2\). Take half the displayed leading
constant, which leaves~\eqref{eq:large-constant} unchanged.
The first correction in~\cite[Theorem~3.13]{EGGGL} depends only on
\(n\) and the number of zero exponents. Thus \(b=2\) works here too.
\end{proof}

\begin{proof}[Proof of Theorem~\ref{thm:large}]
Set \(L=L_{g,n+s,(\mathbf a,0^s)}\) and
\[
 J(\mathbf e,\mathbf k)=\frac{I(\mathbf e,\mathbf k,\varnothing)}L
       \prod_i w_{a_i}(e_i)\prod_u w_0(k_u+1).
\]
We first establish the uniform estimates
\begin{align}
 J(\alpha)&=1+O(g^{-1}),\label{eq:J1}\\
 J(\alpha)-J(\alpha')&=O(g^{-2})
 \quad\text{if only marking exponents at least \(b\) change.}
 \label{eq:J2}
\end{align}
In the second line both vectors have total degree \(d\) and the
\(\kappa\)-indices agree.

\paragraph{The contribution of coincident markings.}
For a partition \(\pi\) of \(\{1,\ldots,s\}\), put \(k_B=\sum_{u\in B}k_u\).
The forgetful formula is
\[
 I(\mathbf e,\mathbf k,\varnothing)
 =\sum_\pi(-1)^{s-|\pi|}
   \left\langle\prod_i\tau_{e_i,a_i}
                 \prod_{B\in\pi}\tau_{k_B+1,0}\right\rangle_g .
\]
Indeed, push forward one additional unit at a time. For the map \(f\) forgetting \(*\),
use \(\psi_*^{k_1+1}\) for the first factor and write each remaining
pullback as \(f^*\kappa_h=\kappa_h-\psi_*^h\). The positive power of
\(\psi_*\) allows us to use the unmodified cotangent classes at all
old markings. The factors contributing a negative term form, with the first
factor, the first block of the partition. Induction on the remaining
factors gives the formula, including indices zero.

By~\eqref{eq:large-constant} the leading factor for a partition with
\(s-j\) blocks divided by \(L\) is \(O(g^{-j})\).
Moreover \(w_0(h+1)/w_0(h)\) is increasing, so
\[
 \frac{\prod_{u\in B}w_0(k_u+1)}{w_0(k_B+1)}
 \le w_0(1)^{|B|-1}.
\]
This follows by merging two indices at a time, since
\(w_0(a+b+1)/w_0(a+1)\ge w_0(b+1)/w_0(1)\).
The discrete partition gives~\eqref{eq:J1} with leading term one.
For~\eqref{eq:J2} apply Lemma~\ref{lem:large-pure} to each partition.
All factors outside the normalized pure numbers are unchanged.
There are only finitely many label lists and partitions for fixed
\(r,n,s\), so the bounds are uniform.

\paragraph{Transfers at the markings.}
All coefficients are positive for \(g\) sufficiently large by
\eqref{eq:J1}. For a transfer from \(q\) to \(p\), the ratio of the
new intersection number to the old one is
\[
 \frac{rq+b'+1}{r(p+1)+a+1}
 \begin{cases}
 1+O(g^{-1}),&p<b,\\
 1+O(g^{-2}),&p\ge b ,
 \end{cases}
\]
where \(a,b'\) are the labels of the receiving and donating markings.
The numerator of the fraction exceeds its denominator by at least two
because \(q-p\ge2\). For \(p<b\) the denominator is bounded, and otherwise
it is \(O(g)\) since \(p\le d\). In both cases the ratio exceeds one
uniformly for large \(g\).

\paragraph{Hessians.}
Put \(m=n+s\), and write the individual weight functions as
\(W_i(h)=w_{a_i}(h)\) for markings and \(W_{n+u}(h)=w_0(h+1)\)
for the extra coordinates. For \(|\beta|=d-2\), set
\(l_i=W_i(\beta_i+1)/W_i(\beta_i)\).
After a positive scalar multiplication and a congruence by
\(\operatorname{diag}(l_i)\), the Hessian has entries
\[
 M_{ij}=J(\beta+\varepsilon_i+\varepsilon_j)\quad(i\ne j),
 \qquad M_{ii}=\frac{l_i}{l_i+r}\,J(\beta+2\varepsilon_i).
\]
For the signature we also need to control changes of large
\(\kappa\)-indices. In the partition formula a term joining two indices
\(a,b'\) has relative factor
\(w_0(a+1)w_0(b'+1)/w_0(a+b'+1)\). Increasing \(a\) by one multiplies
this factor by
\[
 \frac{r(a+2)+1}{r(a+b'+2)+1}.
\]
If \(b'=0\) the change is zero. Otherwise the absolute change is
\(O((a+1)^{-1})\), uniformly in \(b'\), since the factor itself is
decreasing in \(b'\) and at \(b'=1\) is \(O((a+1)^{-1})\).
The same bound holds for a larger block by first merging its other
indices. Such a block already costs \(O(g^{-1})\) in the leading factor.
Thus if \(\beta_i,\beta_j\ge b\), the estimates above give
\begin{equation}\label{eq:Jbound}
 |J(\beta+\varepsilon_i+\varepsilon_j)-J(\beta+2\varepsilon_h)|
 \le C\left(\frac1{g^2}+
 \frac{1}{g(\beta_i+1)}+\frac{1}{g(\beta_j+1)}\right)
\end{equation}
where \(\beta_h=\max_l\beta_l\). Indeed \(\beta_h\) grows linearly
with \(g\), all affected pure exponents are at least \(b\), and the
first corrections cancel in each partition. For smaller \(\beta_i\)
or \(\beta_j\) the same estimate follows from~\eqref{eq:J1} after
enlarging \(C\).

Let \(\delta_i=r/(l_i+r)\) and \(\rho=J(\beta+2\varepsilon_h)\).
We have \(\delta_i\asymp1/(\beta_i+1)\), with
\(c_1/g\le\delta_i\le1\) for a constant \(c_1>0\).
By~\eqref{eq:Jbound},
\[
 M=\rho\bigl(\mathbf1\mathbf1^{\mathsf T}
                  -\operatorname{diag}(\delta_i)\bigr)+E,\qquad
 |E_{ij}|\le C'\frac{\delta_i+\delta_j}{g}.
\]
Put \(D_\delta=\operatorname{diag}(\delta_i)\).
The entries of \(D_\delta^{-1/2}ED_\delta^{-1/2}\) are
\(O(g^{-1/2})\), so its operator norm tends to zero in fixed dimension.
For \(x\perp\mathbf1\) we obtain
\[
 x^{\mathsf T}Mx\le
 \bigl(-\rho+\|D_\delta^{-1/2}ED_\delta^{-1/2}\|_{\rm op}\bigr)
 x^{\mathsf T}D_\delta x .
\]
Since \(\rho\to1\), this is strictly negative for \(x\ne0\) and
all sufficiently large \(g\). The entries of \(M\) are positive,
giving one positive eigenvalue. Full support and the strict Hessian
criterion prove the theorem.
\end{proof}

\section{Higher codimension and the role of the labels}\label{sec:labels}
\paragraph{An obstruction to the bundle argument.}
Even in genus zero, the natural dual cohomology bundle need not be nef. Write
\(L^r=\omega(-\sum_i a_i p_i)\) on smooth fibers, and use the compactification by
\(r\)-stable curves of Chiodo~\cite{Ch}. Take \(r=6\) with four labels equal to \(4\).
The logarithmic marking weights are \(a_i+1=5\). On every
two-against-two split the node weight is \(-1-4-4\equiv3\pmod6\)
on both branches. On a smooth fiber the root has degree \(-3\).
On each component of the normalized nodal fiber the induced line
bundle on the coarse curve has degree \((1-5-5-3)/6=-2\).
Thus \(H^0\) vanishes on every fiber and Riemann--Roch gives
a rank-two bundle \(E=(R^1\pi_*L)^\vee\).

Write \(B_2(t)=t^2-t+1/6\). The degree-one part of
\cite[Theorem~1.1.1]{Ch} computes
\(c_1(E)=\operatorname{ch}_1(R^\bullet\pi_*L)\).
The log canonical term has degree one on
\(\overline{\mathcal M}_{0,4}\), as does each cotangent class. There are three
boundary points. The two branch orderings cancel the factor \(1/2\) in the boundary
pushforward, and the factor \(r\) accounts for the ramification over each boundary
point. Thus, after dividing by the degree of the spin projection,
\[
 \deg c_1(E)=\frac{B_2(1/6)-4B_2(5/6)+3B_2(1/2)}{2}
 =-\frac16 .
\]
This also occurs for a genuine quadratic descendant problem. For \(r=6\) and labels
\((4,4,4,1,1,1,1)\), one has \(c=d=2\). On the \(F\)-curve with blocks
\(4\mid4\mid4\mid(1,1,1,1)\), the moving spine has labels \((4,4,4,4)\).
The node has weights \(5\) on the spine and \(1\) on the tail.
On the fixed smooth tail the coarse root has degree
\((3-4\cdot2-1)/6=-1\), so both cohomology groups vanish. The
fiber of the root at the node has no invariant vector because its
character is nontrivial. The normalization exact sequence therefore
identifies the cohomology with that of the spine, giving the same
negative determinant degree up to a positive factor.
This obstructs a proof based on nefness of \(E\). It gives no counterexample to
Lorentzianity of~\eqref{P}.

\paragraph{A different polynomial obtained by varying the labels.}
Cavalieri, Kelly and Silversmith~\cite{CKS} gave a piecewise polynomial
formula for the genus-zero primary numbers
\(C(\mathbf a)=\langle\prod_i\tau_{0,a_i}\rangle_0\) as functions of
\(r\) and the spin labels. To study Lorentzianity as the labels vary,
we use the representation-theoretic formula of
Pandharipande, Pixton and Zvonkine~\cite[Theorem~2]{PPZ}.
Let \(3\le n\le r+1\), \(k=r+1-n\), \(b_i=r-2-a_i\). The dimension condition
is \(\sum b_i=2k\). The formula and the Cauchy identity give
\[
 \frac{r^{n-3}}{(n-3)!}C(\mathbf a)
 =\dim\left(\bigotimes_i\operatorname{Sym}^{b_i}\mathbb C^2\right)^{SL_2}
 =[\mathbf x^{\mathbf b}]s_{(k,k)}(\mathbf x).
\]
Indeed the only irreducible polynomial \(GL_2\) representation of degree \(2k\) contributing invariants
is \(\det^k\). Every exponent of \(s_{(k,k)}\) is at most \(k\le r-2\). Taking the
complement inside the rectangle with \(n\) rows of length \(r-2\) gives
\[
 \sum_{\mathbf a}C(\mathbf a)\mathbf x^{\mathbf a}
 =\frac{(n-3)!}{r^{n-3}}(x_1\cdots x_n)^{r-2}s_{(k,k)}(\mathbf x^{-1})
 =\frac{(n-3)!}{r^{n-3}}s_{((r-2)^{n-2},(n-3)^2)}(\mathbf x).
\]
Dividing each coefficient by \(\mathbf a!\) now gives a Lorentzian polynomial
by~\cite[Theorem 3]{HMM}. This result concerns variation of the primary labels.
In~\eqref{P} the labels are fixed throughout.

\section{Numerical checks}\label{sec:checks}

We tested both conjectures for pure descendants, taking \(s=\ell=0\)
throughout. We included all stable data in the indicated ranges and
every admissible choice of spin labels and descendant degrees. All
checks passed in exact arithmetic.
\begin{center}
\small
\setlength{\tabcolsep}{10pt}
\renewcommand{\arraystretch}{1.15}
\begin{tabular}{@{}lcccr@{}}
\hline
Conjecture & \(g\) & \(n\) & \(r\) & Checks\\
\hline
\ref{conj:lor} & \(0\)--\(4\) & \(1\)--\(6\) & \(2\)--\(10\) &
\(641\,793\) Hessians\\
\ref{conj:balance} & \(0\)--\(4\) & \(2\)--\(6\) & \(2\)--\(10\) &
\(8\,514\,227\) transfers\\
\hline
\end{tabular}
\end{center}
We count up to permutations of the marked insertions. For
Conjecture~\ref{conj:lor}, we checked \(1\,469\,117\) coefficients
of \(6\,715\) polynomials. Of these polynomials, \(152\) were identically
zero and the remaining \(6\,563\) had full support.
For Conjecture~\ref{conj:balance}, we count each pair of insertion
types once per multiset.
Of the \(8\,514\,227\) transfers, \(7\,382\,432\) involved unequal labels,
including \(2\,784\,532\) with \(q=p+2\). Equality held in \(1\,750\)
transfers overall, including \(207\) with both sides zero. In the tested
range every transfer in genus at least two was strict.

\paragraph{Selected three-point tests.}
We also tested Conjecture~\ref{conj:balance} for unequal labels at \(q=p+2\)
outside the table. For \((g,r)=(16,16\,003),(21,21\,003),(28,849)\)
we compared \((g-1,g+1,0)\) with \((g,g,0)\) at fixed labels
\((r-1-h,b-1,2g+h-b)\) for every \(1\le h,b\le g\).
All \(16^2+21^2+28^2=1\,481\) inequalities were strict.

\paragraph{Intersection numbers.}
Let \(Z(\mathbf T;\hbar)\) be the partition function of the generalized
Kontsevich model with potential \(z^{r+1}/(r(r+1))\). Set \(k_i=re_i+a_i+1\),
so that \(\sum_i k_i=(r+1)(2g-2+n)\). We computed pure descendants using
the time normalization of~\cite[Sections~2 and~4]{GJYZ}, for which
\[
 [\hbar^{2g-2+n}]
 \left.\frac{\partial^n\log Z}{\partial T_{k_1}\cdots\partial T_{k_n}}
       \right|_{\mathbf T=0}
 =(-r)^c\left(\prod_{i=1}^n\prod_{v=0}^{e_i}(k_i-rv)\right)
 \left\langle\prod_i\tau_{e_i,a_i}\right\rangle_g .
\]
Topological recursion independently reproduced all \(46\,643\) pure values
in genera zero and one in the table, and the Gelfand--Dikii
hierarchy~\cite{LVX} reproduced all \(462\) two-point values in genera
one through four.

\paragraph{A comparison at fixed weight.}
Ding, Li and Meng's Schur expansion~\cite{DLM} places both sides of a transfer
in the same weight. Write \(C_g(\mathbf k)\) for the coefficient of the
derivative of \(\log Z\) displayed above. Put \(u=rp+a+1\), \(v=rq+b+1\)
and let \(\mathbf k'\) replace \(u,v\) in \(\mathbf k\) by \(u+r,v-r\).
The product of the normalization factors changes by \((u+r)/v\), so
\eqref{eq:individual} is equivalent to
\[
 (-1)^c\bigl(vC_g(\mathbf k')-(u+r)C_g(\mathbf k)\bigr)\ge0.
\]
In the Schur expansion of \(Z\), differentiation in the KP times gives
symmetric group characters at the corresponding cycle types, with
power sums \(p_j=jT_j\). These characters can have either sign, and
passing to \(\log Z\) entails further cancellations.

\paragraph{Support and signature.}
For each label multiset we checked that the descendant integrals were
either all zero or all positive. In the latter case the support is
\(\{\mathbf e\in\mathbb Z_{\ge0}^n:|\mathbf e|=d\}\), which is
\(M\)-convex by the exchange rule in Section~\ref{subsec:lorentzian}.
This suffices in degrees zero and one. For \(d\ge2\) and every
\(\beta\in\mathbb Z_{\ge0}^n\) with \(|\beta|=d-2\), we tested the
\(n\times n\) Hessian
\[
 H_{ij}=\int_{\overline{\mathcal M}_{g,n}}
 W\,\psi_i\psi_j\prod_{k=1}^n\psi_k^{\beta_k}.
\]
The factorials in \(F_{g,\mathbf a}^{(r)}\) make this the Hessian of
\(\partial^\beta F_{g,\mathbf a}^{(r)}\). To work with integers, we
cleared denominators by a positive scalar and a positive diagonal
congruence, which preserve the numbers of positive and negative
eigenvalues. For each nonzero matrix \(H\) so obtained we verified
by exact elimination that
\[
 (H\mathbf1)(H\mathbf1)^{\mathsf T}
       -(\mathbf1^{\mathsf T}H\mathbf1)H\succeq0 .
\]
Since \(\mathbf1^{\mathsf T}H\mathbf1>0\), this is equivalent to the
required signature condition, as in Section~\ref{sec:orders}. The matrix
on the left annihilates \(\mathbf1\), so its last row and column may be
deleted before testing positive semidefiniteness.

Run \texttt{verify\_r\_spin.py} with \texttt{pure} to reproduce both
rows of the table, \texttt{validate} for the independent recursions
and \texttt{selected} for the additional three-point tests.

\clearpage
\phantomsection

\medskip
\noindent\begin{minipage}{\linewidth}
\centering\small
\textsc{Chongqing University of Technology}\par
\smallskip
\begin{tabular*}{\linewidth}{@{\extracolsep{\fill}}ccc@{}}
Kefeng Liu & Kaige Wei & Hao Xu\\
\href{mailto:kefengliu@cqut.edu.cn}{\texttt{kefengliu@cqut.edu.cn}} &
\href{mailto:1431429365@qq.com}{\texttt{1431429365@qq.com}} &
\href{mailto:haoxu@cqut.edu.cn}{\texttt{haoxu@cqut.edu.cn}}
\end{tabular*}
\end{minipage}\par
\end{document}